\documentclass[a4paper,12pt]{article}
\ifdefined\pdfminorversion\pdfminorversion=5\fi

\usepackage{verbatim}
\usepackage{amsmath}
\usepackage{amssymb}
\usepackage{amsthm}
\usepackage{xcolor}
\definecolor{LinkBlue}{rgb}{0.10,0.22,0.34}
\usepackage{enumerate}
\usepackage{enumitem}
\setlist[enumerate,1]{label={\normalfont(\roman*)}}
\usepackage{mathrsfs}
\usepackage{graphicx}
\usepackage{float}
\usepackage{wrapfig}
\usepackage{layout}
\usepackage{cite}
\usepackage{braket}
\usepackage
[draft=false, setpagesize=false, pdfstartview=FitH,
colorlinks=true, linkcolor=LinkBlue, citecolor=LinkBlue, urlcolor=LinkBlue, pagebackref=true, bookmarks=true]
{hyperref}
\usepackage{lineno}
\newcommand*\patchAmsMathEnvironmentForLineno[1]{
	\expandafter\let\csname old#1\expandafter\endcsname\csname #1\endcsname
	\expandafter\let\csname oldend#1\expandafter\endcsname\csname end#1\endcsname
	\renewenvironment{#1}
	{\linenomath\csname old#1\endcsname}
	{\csname oldend#1\endcsname\endlinenomath}}
\newcommand*\patchBothAmsMathEnvironmentsForLineno[1]{
	\patchAmsMathEnvironmentForLineno{#1}
	\patchAmsMathEnvironmentForLineno{#1*}}
\AtBeginDocument{
	\patchBothAmsMathEnvironmentsForLineno{equation}
	\patchBothAmsMathEnvironmentsForLineno{align}
	\patchBothAmsMathEnvironmentsForLineno{flalign}
	\patchBothAmsMathEnvironmentsForLineno{alignat}
	\patchBothAmsMathEnvironmentsForLineno{gather}
	\patchBothAmsMathEnvironmentsForLineno{multline}
}

\usepackage{newtxtext,newtxmath}
\DeclareMathSymbol{v}{\mathalpha}{lettersA}{190}
\usepackage{microtype}

\newcommand{\R}{\mathbb R}

\newcommand{\dd}{\,\mathrm d}

\theoremstyle{definition}
\newtheorem{definition}{Definition}[section]
\theoremstyle{plain}
\newtheorem{theorem}[definition]{Theorem}
\newtheorem{corollary}[definition]{Corollary}
\newtheorem{lemma}[definition]{Lemma}
\newtheorem{proposition}[definition]{Proposition}
\theoremstyle{definition}
\newtheorem{remark}[definition]{Remark}

\usepackage[a4paper,left=22mm,right=22mm,top=24mm,bottom=24mm]{geometry}
\allowdisplaybreaks[1]
\usepackage{authblk}

\newcommand{\Ker}{\operatorname{ker}}

\newcommand{\Cov}{\mathop{\mathrm{Co}\text{v}}\nolimits}
\usepackage{needspace}
\title{\bf Uniqueness and nondegeneracy of extremals\\ for the Trudinger--Moser inequality in the plane}

\author[1]{Daniele Cassani\thanks{\textit{Corresponding author}: daniele.cassani@uninsubria.it}}
\author[2]{Xu Zhang\thanks{zhangxu0725@csu.edu.cn, darkblue1121@163.com}}
\author[2]{Rui Zhu\thanks{zr5531658@163.com}}
\affil[1]{\footnotesize Dipartimento di Scienza e Alta Tecnologia,
	Universit\`{a} degli Studi dell'Insubria and RISM-Riemann International\protect\\
	School of Mathematics, Villa Toeplitz, Via G.B. Vico, 46 - 21100 Varese, Italy}
\affil[2]{\footnotesize School of Mathematics and Statistics, HNP-LAMA,
	Central South University, Changsha 410083, P. R. China}
\date{}
\hypersetup{
	pdftitle={Uniqueness and nondegeneracy of extremals for the Trudinger--Moser inequality in the plane},
	pdfauthor={Daniele Cassani, Xu Zhang, Rui Zhu},
	pdfsubject={Uniqueness and nondegeneracy of Trudinger--Moser extremals},
	pdfkeywords={Trudinger--Moser inequality, best constant, ground state, uniqueness, nondegeneracy, exponential growth},
	hypertexnames=false
}
\newif\ifincludeanalyticrefinements
\includeanalyticrefinementsfalse

\begin{document}
	\maketitle
	\vspace{-5mm}
	\begin{abstract}
		In this paper, we study extremals for the Trudinger--Moser inequality on $\R^2$,
		\[
		\int_{\R^2}(e^{u^2}-1)\dd x
		\le D(\alpha)\int_{\R^2}u^2\dd x,
		\qquad u\in H^1(\R^2),\quad
		\int_{\R^2}|\nabla u|^2\dd x\le\alpha,
		\]
		where $D(\alpha)$ is the best constant for $0<\alpha<4\pi$.
		For each such $\alpha$, the extremal is unique up to sign, translation
		and spatial dilation. At each extremal, the two translation directions
		and the dilation direction span the kernel of the second variation
		under the Dirichlet energy constraint.
		These conclusions follow from the variational correspondence with
		ground states of $-\Delta Q+Q=\lambda Qe^{Q^2}$, which we prove are
		nondegenerate and unique up to sign and translation for every $0<\lambda<1$.
		Explicit integral bounds derived from the radial equation yield radial
		nondegeneracy for the larger class of positive radial solutions with
		Morse index one and Dirichlet energy below $4\pi$. The proof is purely
		analytic for $0<\alpha\le2\pi$ and uses rigorous interval arithmetic
		to cover the full range $0<\alpha<4\pi$. Uniqueness follows by continuation
		towards $\lambda=1$ and local uniqueness of the rescaled solutions near
		the ground state of $-\Delta W+W=W^3$ in $\R^2$.
		The positive radial ground state $Q_\lambda$ depends real-analytically
		on $\lambda$. For the best constant, we derive formulas for $D'(\alpha)$
		and a second-order expansion of $D(\alpha)$ as $\alpha\to0^+$.
		A separate argument shows that every positive radial decaying solution
		of the exponential equation is a positive superposition of Gaussians.
		
		
	\end{abstract}
	
	\Needspace{8\baselineskip}
	\section{Introduction}
	
	\noindent\textbf{The inequality and its extremals.}\ We study uniqueness and
	nondegeneracy of extremals for the Trudinger--Moser inequality on $\R^2$
	under a Dirichlet energy constraint. For $0<\alpha<4\pi$, let $D(\alpha)$
	be the best constant in the inequality of Adachi and Tanaka
	\cite{AdachiTanaka2000},
	\begin{equation}\label{eq:tm-inequality}
		\int_{\R^2}(e^{u^2}-1)\dd x
		\le D(\alpha)\int_{\R^2}u^2\dd x,
		\qquad u\in H^1(\R^2),\quad
		\int_{\R^2}|\nabla u|^2\dd x\le\alpha.
	\end{equation}
	Once the best constant is attained, two questions arise. For a fixed
	$\alpha$, do all extremals have the same shape, up to sign, translation
	and spatial dilation? At fixed Dirichlet energy, does the quotient
	decrease to second order in every direction other than those generated
	by these symmetries? The first question concerns uniqueness. The
	second asks whether the infinitesimal translations and dilation span
	the kernel of the constrained second variation.
	
	The exponential in \eqref{eq:tm-inequality} arises at the endpoint of
	the Sobolev embedding in dimension two. On a bounded planar domain
	$\Omega$, a bound on the Dirichlet integral of $u\in H^1_0(\Omega)$
	controls every finite $L^p$ norm, but gives no uniform bound on
	$\|u\|_{L^\infty(\Omega)}$. Early work on related questions includes
	Yudovich's estimates for integral operators and elliptic equations
	\cite{Yudovich1961}, Stampacchia's limiting $L^p$ estimates
	\cite{Stampacchia1963}, and Berger's use of Orlicz spaces in nonlinear
	elliptic eigenvalue problems \cite{Berger1965}. Pohozaev's 1965
	embedding theorem \cite{Pohozaev1965} and Trudinger's 1967 embedding
	into Orlicz spaces \cite{Trudinger1967} give, in dimension two, a
	uniform bound on $\int_\Omega e^{\beta u^2}\dd x$ for some $\beta>0$
	when $\|\nabla u\|_{L^2(\Omega)}\le1$. In 1971, Moser \cite{Moser1971}
	identified the largest admissible coefficient and proved the sharp inequality
	\[
	\sup_{\substack{u\in H^1_0(\Omega)\\
			\int_\Omega|\nabla u|^2\dd x\le1}}
	\int_\Omega e^{4\pi u^2}\dd x<\infty.
	\]
	Replacing $4\pi$ by any larger coefficient makes the supremum infinite.
	
	On the whole plane, the constant term of the exponential has infinite
	integral, so the integrand in \eqref{eq:tm-inequality} is $e^{u^2}-1$.
	The factor $\|u\|_2^2$ on the right is explained by spatial dilation.
	Indeed, if $u_t(x)=u(tx)$ for $t>0$, then a change of variables gives
	\[
	\|\nabla u_t\|_2^2=\|\nabla u\|_2^2,\qquad
	\|u_t\|_2^2=t^{-2}\|u\|_2^2,\qquad
	\int_{\R^2}(e^{u_t^2}-1)\dd x
	=t^{-2}\int_{\R^2}(e^{u^2}-1)\dd x.
	\]
	Thus the exponential integral can be arbitrarily large at fixed
	Dirichlet energy, whereas its quotient by $\|u\|_2^2$ is invariant
	under dilation. Adachi and Tanaka \cite{AdachiTanaka2000} established
	the subcritical inequality and its sharp threshold. Together with
	the attainment results in \cite[Corollary~1.4]{IshiwataNakamuraWadade2014}
	and \cite[Theorem~1.1]{CassaniSaniTarsi2014}, this gives
	\[
	\begin{cases}
		1<D(\alpha)<\infty,\quad\text{with a nonzero extremal},
		&0<\alpha<4\pi,\\
		\text{no finite constant exists}, &\alpha\ge4\pi.
	\end{cases}
	\]
	Every nonzero extremal uses the full Dirichlet energy $\alpha$.
	Indeed, for $a>1$ strict convexity gives
	$e^{a^2u^2}-1>a^2(e^{u^2}-1)$ wherever $u\ne0$. If an extremal had
	energy strictly below $\alpha$, a small increase in its amplitude
	would therefore give a larger quotient within the same constraint.
	
	Ruf \cite{Ruf2005} retained the critical coefficient $4\pi$ on $\R^2$
	by imposing the full norm constraint
	$\|\nabla u\|_2^2+\|u\|_2^2\le1$, under which the supremum of
	$\int_{\R^2}(e^{4\pi u^2}-1)\dd x$ is finite and attained.
	To compare the two normalizations, setting $u=\sqrt{\beta}\,w$ in
	\eqref{eq:tm-inequality} gives the sharp bound
	\[
	\int_{\R^2}(e^{\beta w^2}-1)\dd x
	\le\beta D(\beta a^2)\|w\|_2^2,
	\qquad \|\nabla w\|_2\le a,\quad 0<\beta a^2<4\pi.
	\]
	Cassani, Sani and Tarsi \cite{CassaniSaniTarsi2014} related the
	growth of the subcritical constants to Ruf's critical inequality.
	In the normalization of \eqref{eq:tm-inequality}, $D(\alpha)$ grows
	like $(4\pi-\alpha)^{-1}$ up to positive multiplicative constants
	as $\alpha\uparrow4\pi$ \cite{CassaniSaniTarsi2014,LamLuZhang2017}.
	For related results on attainment and compactness on the whole plane,
	see \cite{Ishiwata2011,DoOSaniTarsi2018,LamLuZhang2019}, and for
	sharp growth conditions on the nonlinearity, see
	\cite{IbrahimMasmoudiNakanishi2015,IbrahimMasmoudiNakanishiSani2020}.
	
	\noindent\textbf{Symmetries and the normalized equation.}\ Sign change,
	translation and spatial dilation preserve both the constraint and the
	quotient in \eqref{eq:tm-inequality}. Thus every extremal $u$ gives a
	family of extremals at the same energy,
	\[
	x\longmapsto\pm u\bigl(t(x-a)\bigr),
	\qquad t>0,\quad a\in\R^2.
	\]
	To determine whether this family exhausts the nonzero equality cases, we
	choose the sign and center so that the extremal is positive, radial
	and strictly decreasing in the radius. A suitable spatial dilation
	then puts its Euler--Lagrange equation in the form
	\begin{equation}\label{eq:nds-pde}
		-\Delta Q+Q=\lambda Qe^{Q^2}\quad\text{in }\R^2,
		\qquad Q\in H^1(\R^2),\quad 0<\lambda<1.
	\end{equation}
	A ground state of \eqref{eq:nds-pde} is a nonzero solution minimizing
	the action
	\[
	I_\lambda(u)=\frac12\int_{\R^2}(|\nabla u|^2+u^2)\dd x
	-\frac{\lambda}{2}\int_{\R^2}(e^{u^2}-1)\dd x
	\]
	among all nonzero solutions. Ruf and Sani \cite{RufSani2013} proved
	that a ground state exists for every $0<\lambda<1$.
	By the variational correspondence of Hashizume
	\cite[Theorems~3--4]{Hashizume2024}, every extremal at energy $\alpha$
	is, after a spatial dilation, a ground state at $\lambda=1/D(\alpha)$.
	Conversely, every ground state $Q$ at $\lambda$ attains the best
	constant at its own Dirichlet energy. Writing
	$A(Q)=\int_{\R^2}|\nabla Q|^2\dd x$, the correspondence and the
	Pohozaev identity give
	\[
	0<\alpha=A(Q)<4\pi,\qquad D(\alpha)=\frac1\lambda,\qquad
	I_\lambda(Q)=\frac12A(Q).
	\]
	In particular, to compare two extremals at the same energy, it suffices
	to compare ground states of the same equation at the same parameter.
	
	\noindent\textbf{Main results.}\ For a solution $Q$ of \eqref{eq:nds-pde},
	the linearized operator is
	\[
	L_Q=-\Delta+1-\lambda(1+2Q^2)e^{Q^2}.
	\]
	Translation invariance gives $L_Q\partial_jQ=0$ for $j=1,2$.
	Nondegeneracy of the ground state means that these two derivatives
	span the kernel of $L_Q$ in $H^1(\R^2)$. This is a local property
	at a given ground state. Uniqueness also requires showing that two
	positive ground states centered at the origin coincide for each fixed
	$\lambda$. Our first theorem establishes both conclusions.
	
	\begin{theorem}\label{thm:full-nondegeneracy}
		For each $0<\lambda<1$ there is a positive radial ground state
		$Q_\lambda$ of \eqref{eq:nds-pde}, centered at the origin, such that
		every ground state is $\pm Q_\lambda(\,\cdot-a)$ for some $a\in\R^2$.
		Moreover,
		\[
		\Ker_{H^1(\R^2)}L_{Q_\lambda}
		=\operatorname{span}\{\partial_1Q_\lambda,\partial_2Q_\lambda\}.
		\]
	\end{theorem}
	
	The term $+Q$ in \eqref{eq:nds-pde} fixes the spatial scale of the
	ground state. In the inequality, however, $Q_\lambda(t\,\cdot)$
	attains the same best constant for every $t>0$. Differentiating this
	family at $t=1$ gives the additional direction $x\cdot\nabla Q_\lambda$
	in the kernel of the constrained second variation. In the following
	corollary, $\langle L_{Q_\lambda}\phi,\phi\rangle$ denotes the
	quadratic form of the linearized operator.
	
	\begin{corollary}\label{cor:tm-extremals}
		Let $0<\alpha<4\pi$, set $\lambda=D(\alpha)^{-1}$, and let $Q_\lambda$
		be as in Theorem~\ref{thm:full-nondegeneracy}. All extremals of
		\eqref{eq:tm-inequality} are
		$\pm Q_\lambda(t(\,\cdot-a))$, with $t>0$ and $a\in\R^2$.
		For every $\phi\in H^1(\R^2)$ satisfying
		$\int_{\R^2}\nabla Q_\lambda\cdot\nabla\phi\dd x=0$,
		\[
		\langle L_{Q_\lambda}\phi,\phi\rangle=0
		\quad\Longleftrightarrow\quad
		\phi\in\operatorname{span}
		\{\partial_1Q_\lambda,\partial_2Q_\lambda,x\cdot\nabla Q_\lambda\}.
		\]
		If also $\int_{\R^2}Q_\lambda\phi\dd x=0$,
		the zero directions are precisely the linear combinations of
		$\partial_1Q_\lambda$ and $\partial_2Q_\lambda$.
	\end{corollary}
	
	The first orthogonality condition in Corollary~\ref{cor:tm-extremals}
	is tangency to the Dirichlet constraint. The second fixes the $L^2$
	norm to first order. Indeed, translation preserves this norm, while
	$\|Q_\lambda(t\,\cdot)\|_2^2=t^{-2}\|Q_\lambda\|_2^2$.
	Differentiating with respect to each translation parameter and to
	$t$ at the identity gives
	\[
	\int_{\R^2}Q_\lambda\,\partial_jQ_\lambda\dd x=0\quad(j=1,2),
	\qquad
	\int_{\R^2}Q_\lambda(x\cdot\nabla Q_\lambda)\dd x
	=-\|Q_\lambda\|_2^2.
	\]
	Thus fixing the $L^2$ norm removes exactly the dilation direction.
	On the tangent space to both constraints, Proposition~\ref{prop:review-coercivity} gives
	$\langle L_{Q_\lambda}\phi,\phi\rangle\ge c_\lambda\|\phi\|_{H^1}^2$
	for some $c_\lambda>0$ whenever $\phi$ is also $L^2$-orthogonal to
	$\partial_1Q_\lambda$ and $\partial_2Q_\lambda$.
	
	For $0<\alpha\le2\pi$, both uniqueness and nondegeneracy in
	Corollary~\ref{cor:tm-extremals} follow by a purely analytic argument.
	For the full interval $0<\alpha<4\pi$, one step of the radial
	nondegeneracy proof uses rigorous interval arithmetic. The estimates in Sections~\ref{v5:sec-interface} and~\ref{ir:verification}
	reduce the verification to two cases. In one parameter range we bound
	the maximum of a quadratic polynomial, and in the other we estimate
	two fixed integrals. Appendix~\ref{app:terminal-verification} gives
	the bounds in both cases.
	
	The extremal family also determines how the best constant varies with
	the energy. Section~\ref{sec:structural-consequences} shows that the
	centered ground state depends real analytically on $\lambda$ and that
	$D$ is real analytic and strictly convex on $(0,4\pi)$. Writing
	$B(Q)=\int_{\R^2}Q^2\dd x$, we have, for $\alpha=A(Q_\lambda)$,
	\[
	\frac{\dd}{\dd\lambda}A(Q_\lambda)
	=-\frac{B(Q_\lambda)}{\lambda}<0,\qquad
	D'(\alpha)=\frac{1}{\lambda B(Q_\lambda)}>0.
	\]
	We also obtain the second-order expansion of $D(\alpha)$ as
	$\alpha\downarrow0$. Every positive radial decaying solution of
	\eqref{eq:nds-pde} has a profile that is completely monotone as a
	function of $r^2$ and hence is a positive superposition of Gaussians.
	
	\noindent\textbf{Related uniqueness questions.}\ On bounded planar domains,
	Carleson and Chang \cite{CarlesonChang1986} proved attainment of the
	sharp inequality on a disk, and Flucher \cite{Flucher1992} extended
	the result to general bounded domains. On the unit disk, Chen, Lu,
	Xue and Zhu \cite[Theorem~1.1]{ChenLuXueZhu2026} showed that for each
	fixed $\mu>0$ the equation $-\Delta v=\mu v e^{v^2}$ has at most one
	positive solution with zero boundary values. To deduce uniqueness of
	constrained extremals from such a result, one must also identify their
	multipliers. For the critical inequality on a disk, Li and Sun
	\cite[Theorem~C]{LiSun2026} proved uniqueness up to sign and showed
	that the negative of the constrained Hessian of the Moser functional
	is coercive on the tangent space at the extremal. For related results on exponential
	Dirichlet problems and energy estimates on the disk, see
	\cite{Adimurthi1998,AdimurthiKarthikGiacomoni2016,ManciniMartinazzi2017}.
	
	For the whole-plane equation \eqref{eq:nds-pde}, Majdoub
	\cite{Majdoub2026} studied radial bound states and conjectured that
	for each $0<\lambda<1$ the positive solution is unique up to translation
	and nondegenerate. Theorem~\ref{thm:full-nondegeneracy} proves these
	assertions for ground states. For the passage from the disk to the
	plane, two features of the problem are important. Spatial dilation
	is a symmetry of the quotient, and the solution of the normalized
	equation has a decaying exterior profile in place of a prescribed
	boundary value at a finite radius.
	
	\noindent\textbf{Strategy of the proof.}\ The variational characterization
	gives every ground state Morse index one. We prove radial nondegeneracy
	in the larger class of positive radial solutions of Morse index one
	with $A(Q)<4\pi$. Working in this class allows us to continue a solution
	in $\lambda$ before we know whether it remains a ground state.
	In the nonradial angular modes, the kernel of the linearized operator
	is spanned by the two translation derivatives. Since the Morse index is
	one, a nonzero radial kernel element would have exactly one change of
	sign by radial oscillation theory.
	
	To exclude such an element, we use the change
	of sign of $f(s)=s(\lambda e^{s^2}-1)$ at
	$b=\sqrt{\log(1/\lambda)}$. The radial flux $-rQ'(r)$ increases
	up to the radius $R$ at which $Q(R)=b$ and decreases thereafter.
	A change of unknown turns the sign-changing kernel element into a
	positive function. Comparison on $(R,\infty)$ gives a strict
	inequality between its value and derivative at $R$. In the interior,
	we test the transformed equation against a comparison function chosen
	to give the same boundary expression at $R$. Monotonicity of a ratio
	of flux integrals bounds its value at each interior radius by its
	value at $R$. Under the condition in Proposition~\ref{prop:new-terminal},
	integration by parts then gives the opposite sign for the boundary
	expression. This contradiction excludes the radial kernel element.
	
		For $A(Q)\le2\pi$, a direct energy estimate verifies this condition.
	For $A(Q)<4\pi$, the remaining estimates depend on the peak $M=Q(0)$,
	the parameter $\Lambda=\log(1/\lambda)$ and the flux $P=-RQ'(R)$.
	The equation, the energy bound and an exterior comparison with a
	modified Bessel function restrict the admissible values of $P$ for
	each pair $(M,\Lambda)$.
	Lemma~\ref{sp:sign-region} verifies the criterion directly in two cases.
	For the remaining parameters, we use the bounds in
	Lemma~\ref{lem:parameter-bounds} and distinguish two cases according
	to $M$ and $\Lambda$. When $M\ge9$ and $\Lambda\ge81/25$, uniform
	estimates reduce the comparison to two fixed integrals with explicit
	tail bounds. When $M<9$ or $\Lambda<81/25$, the admissible pairs
	$(M,b)$, with $b=\sqrt{\Lambda}$, lie in a bounded region.
	In this case we bound the normalized flux $-rQ'(r)/P$ above and
	below by explicit functions of $Q(r)$ for $0\le r\le R$. The resulting integral
	estimates, together with the bounds on $P$, reduce the sufficient
	condition to showing that the maximum of a quadratic polynomial
	on an explicit interval is less than $1/2$. We verify this bound
	by interval arithmetic on rectangles covering the admissible
	pairs $(M,b)$.
	Together these estimates exclude a radial kernel throughout the
	subcritical energy range.
	
	Radial nondegeneracy gives local continuation in $\lambda$. The
	Dirichlet energy decreases along each branch, and the peak and tail
	estimates permit continuation to every larger $\lambda<1$. As
	$\lambda\uparrow1$, each rescaled profile converges to the unique
	positive radial solution $W\in H^1(\R^2)$ of
	\[
	-\Delta W+W=W^3\quad\text{in }\R^2.
	\]
	By uniqueness of the cubic ground state \cite{Kwong}, two branches
	starting at the same parameter approach the same $W$ after rescaling.
	Radial nondegeneracy of $W$ \cite{ChangGustafsonNakanishiTsai2007}
	gives local uniqueness for the rescaled equation near this limit.
	The two branches therefore agree for $\lambda$ sufficiently close
	to one. Local uniqueness along the branches extends their equality
	back to the parameter at which they started.
	
	\noindent\textbf{Overview.}\ Section~\ref{sec:full-variational}
	gives the variational and spectral preliminaries and the radial identities.
	In Section~\ref{v5:sec-interface} we derive the condition for radial
	nondegeneracy and verify it at low energy. Section~\ref{ir:verification}
	treats the remaining range using the bounds in Appendix~\ref{app:terminal-verification}.
	The proofs of the main results are completed in Section~\ref{sec:full-conclusion}.
	Section~\ref{sec:structural-consequences} studies the best constant and
	establishes the Gaussian representation.
	
	\Needspace{5\baselineskip}
	\noindent\textbf{Notation.}\ All functions are real valued, and
	unspecified function spaces are over $\R^2$. The subscript
	$\mathrm{rad}$ denotes functions radial about the origin. We use
	the same letter for a radial function and its profile, with $r=|x|$.
	We write $\|\cdot\|_2$, $\|\cdot\|_\infty$ and $\|\cdot\|_{H^k}$
	for the usual norms, $\langle\cdot,\cdot\rangle_{L^2}$ for the $L^2$
	inner product, and $\langle L\phi,\psi\rangle$ for the bilinear form
	of a linearized operator. For $a\in\R$, we set $a_\pm=\max\{\pm a,0\}$
	and $[a]_+=a_+$. For functions these operations are applied pointwise.
	
	\section{Variational and radial preliminaries}
	\label{sec:full-variational}\label{sec:full-common}
	
	The variational correspondence between extremals of
	\eqref{eq:tm-inequality} and ground states of \eqref{eq:nds-pde}
	shows that each ground state has Morse index one. A Fourier expansion
	in the angular variable then reduces the proof of nondegeneracy to
	showing that the radial kernel of the linearized operator is trivial.
	In the second subsection, we assume that a radial zero mode exists
	and use the mode and its derivative to construct a positive function.
	For the comparison in Section~\ref{v5:sec-interface}, we derive a
	boundary inequality relating this positive function to its radial
	derivative.
	
	\subsection{Variational and spectral properties}
	
	For a nonzero function $u\in H^1(\R^2)$, we write
	\begin{equation}\label{eq:tm-quotient-definitions}
		\begin{alignedat}{2}
			&A(u)=\int_{\R^2}|\nabla u|^2,
			&&\qquad B(u)=\int_{\R^2}u^2,\\
			&J(u)=\frac{\int_{\R^2}(e^{u^2}-1)}{B(u)},
			&&\qquad D(\alpha)=\sup_{A(u)=\alpha}J(u).
		\end{alignedat}
	\end{equation}
	If $0<A(u)<\alpha$, set $t=\sqrt{\alpha/A(u)}>1$.
	Then $u^2=t^{-2}(t^2u^2)+(1-t^{-2})\,0$.
	At every point where $u\ne0$, strict convexity of $s\mapsto e^s-1$ gives
	\[
	t^2(e^{u^2}-1)
	<t^2\bigl[t^{-2}(e^{t^2u^2}-1)+(1-t^{-2})(e^0-1)\bigr]
	=e^{t^2u^2}-1.
	\]
	Since $A(tu)=\alpha$ and $B(tu)=t^2B(u)$, we have $J(tu)>J(u)$.
	Thus $D(\alpha)$ is the best constant in \eqref{eq:tm-inequality},
	and every nonzero extremal satisfies $A(u)=\alpha$.
	For $0<\lambda<1$, set
	\[
	\Lambda=\log(1/\lambda),\qquad
	f(s)=s(e^{s^2-\Lambda}-1),\qquad
	F(s)=\frac{e^{-\Lambda}(e^{s^2}-1)-s^2}{2}.
	\]
	Then $F$ is the primitive of $f$ satisfying $F(0)=0$, and
	equation \eqref{eq:nds-pde} can be written as
	\[
	-\Delta Q=f(Q)\quad\text{in }\R^2,\qquad Q\in H^1(\R^2).
	\]
	
	Hashizume~\cite[Theorems~3 and~4]{Hashizume2024} showed that each
	ground state $Q$ of \eqref{eq:nds-pde} attains $D(A(Q))$ and that,
	conversely, every extremal of \eqref{eq:tm-inequality} is a ground
	state after a spatial dilation. Since $|Q|$ also attains $D(A(Q))$,
	a dilation of $|Q|$ is a nonnegative ground state. The strong maximum
	principle then gives $|Q|>0$, so $Q$ has constant sign. We thus obtain the following lemma.
	\begin{lemma}\label{lem:full-variational}
		For every $0<\lambda<1$, equation \eqref{eq:nds-pde} admits a
		ground state, and every ground state has constant sign.
		If $Q$ is such a ground state and $\alpha=A(Q)$, then
		\begin{equation}\label{eq:full-variational-input}
			0<\alpha=A(Q)<4\pi,\qquad J(Q)=D(\alpha)=\lambda^{-1}.
		\end{equation}
		Conversely, let $0<\alpha<4\pi$ and let $u$ attain $D(\alpha)$.
		There exists $t>0$ such that $Q(x)=u(tx)$ is a ground state of
		\eqref{eq:nds-pde} with parameter
		$\lambda=D(\alpha)^{-1}\in(0,1)$.
	\end{lemma}
	\begin{proof}
		By \cite[Theorem~2.1]{RufSani2013}, equation \eqref{eq:nds-pde}
		admits a ground state for every $0<\lambda<1$. The change
		$Q=\sqrt{4\pi}\,u$ transforms the equation in that theorem into
		\eqref{eq:nds-pde} and multiplies the action by $4\pi$, so it
		preserves ground states.
		By \cite{AdachiTanaka2000}, the best constant $D(\alpha)$ in
		\eqref{eq:tm-inequality} is finite for $0<\alpha<4\pi$ and
		infinite for $\alpha\ge4\pi$. Moreover, $D(\alpha)$ is attained
		for every $0<\alpha<4\pi$ by \cite[Theorem~1.1]{CassaniSaniTarsi2014}.
		The function $s\mapsto e^s-1$ is smooth and strictly convex,
		vanishes at zero, satisfies $\lim_{s\downarrow0}(e^s-1)/s=1$,
		and is bounded above by $e^s$ for $s>0$.
		These properties and attainment whenever $D(\alpha)<\infty$
		verify the hypotheses of \cite[Theorem~4]{Hashizume2024}.
		Thus every ground state
		$Q$ of \eqref{eq:nds-pde} attains $D(A(Q))$ and satisfies
		$J(Q)=D(A(Q))=\lambda^{-1}$. Since $Q\ne0$ and $D(A(Q))$ is finite,
		we have $0<A(Q)<4\pi$, proving \eqref{eq:full-variational-input}.
		
		Conversely, let $u$ attain $D(\alpha)$ for $0<\alpha<4\pi$.
		Since $e^{u^2}-1>u^2$ wherever $u\ne0$, we have
		$D(\alpha)=J(u)>1$. By \cite[Theorem~3]{Hashizume2024},
		there exists $t>0$ such that $u(t\,\cdot)$ is a ground state
		of \eqref{eq:nds-pde} with $\lambda=D(\alpha)^{-1}\in(0,1)$.
		Finally, let $Q$ be a ground state and set $\alpha=A(Q)$.
		Since $A(|Q|)=A(Q)$ and $J(|Q|)=J(Q)=D(\alpha)$,
		$|Q|$ also attains $D(\alpha)$. By the converse just proved,
		$|Q|(t\,\cdot)$ is a nonzero, nonnegative solution of
		\eqref{eq:nds-pde} for some $t>0$. The strong maximum principle
		gives $|Q|>0$ on $\R^2$. Since $Q$ is continuous by elliptic
		regularity, it has constant sign.
	\end{proof}

	Lemma~\ref{lem:full-variational} shows that every ground state has
	constant sign, so it suffices to consider positive ground states. We next establish regularity, exponential decay and radial
	symmetry for all positive $H^1$ solutions of \eqref{eq:nds-pde} and
	derive the energy identities from the radial equation.
	\begin{lemma}\label{lem:full-regularity}
		Every positive $H^1$ solution of \eqref{eq:nds-pde} is smooth, bounded,
		and, after a translation, radial and strictly decreasing. The solution
		and its derivatives decay exponentially at infinity. Moreover,
		\begin{equation}\label{eq:full-pohozaev}
			B(Q)=\lambda\int(e^{Q^2}-1),\qquad
			A(Q)+B(Q)=\lambda\int Q^2e^{Q^2},\qquad
			I_\lambda(Q)=\tfrac12A(Q).
		\end{equation}
		For a positive radial solution $Q$, set
		\begin{equation}\label{eq:full-radial-energy}
			E:=\int_0^\infty rQ'(r)^2\dd r=\frac{A(Q)}{2\pi}.
		\end{equation}
		In particular, $E<2$ for a ground state.
	\end{lemma}
	\begin{proof}
		
		\par\smallskip\Needspace{3\baselineskip}\noindent\emph{Regularity and decay.}
		For a fixed $u\in H^1$ and $c>0$, approximate $u$ in $H^1$ by a bounded
		compactly supported function $v$ and write $u=v+w$. Choose the
		approximation so that $\|\nabla w\|_2$ is sufficiently small. The
		inequality $(v+w)^2\le2v^2+2w^2$ and the planar Trudinger--Moser
		inequality imply $e^{cu^2}-1\in L^1$. Increasing $c$ and applying
		H\"older's inequality yield $ue^{u^2}\in L^p$ for every
		$2\le p<\infty$. If $u$ solves \eqref{eq:nds-pde}, then
		$\lambda ue^{u^2}\in L^p(\R^2)$, so the whole-space estimates
		for $-\Delta+1$ give $u\in W^{2,p}(\R^2)$.
		Sobolev embedding gives boundedness, continuity and decay to zero
		at infinity. Local elliptic regularity gives smoothness.
		We also need a decay argument for the linearized equation.
		If $a$ is bounded and $a(x)\to1-\lambda>0$, the same
		elliptic estimates make every $H^1$ solution of $-\Delta u+au=0$
		bounded and vanishing at infinity. Kato's inequality gives
		$(-\Delta+(1-\lambda)/2)|u|\le0$ outside a large ball. Comparison
		with $Ce^{-cr}$, $0<c<\sqrt{(1-\lambda)/2}$, proves exponential decay.
		Apply this with $a=1-\lambda e^{Q^2}$; local elliptic estimates give
		the same decay for the derivatives of $Q$.
		
		\par\smallskip\Needspace{3\baselineskip}\noindent\emph{Radial symmetry.}
		We rewrite \eqref{eq:nds-pde} as
		$
		-\Delta Q+(1-\lambda)Q=\lambda Q(e^{Q^2}-1).
		$
		Here $1-\lambda>0$, and the function
		$s\mapsto\lambda s(e^{s^2}-1)$ is smooth and nondecreasing on
		$[0,\infty)$, with $\lambda s(e^{s^2}-1)=O(s^3)$ as $s\to0$.
		Since $Q$ is positive, belongs to $C^2(\R^2)$, and tends to zero
		at infinity, the symmetry theorem of Gidas, Ni and Nirenberg
		\cite[Theorem~2]{GidasNiNirenberg1981} applies.
		Consequently, after a translation, $Q=Q(r)$ and $Q'(r)<0$
		for every $r>0$.

		\par\smallskip\Needspace{3\baselineskip}\noindent\emph{Energy identities.}
		The radial equation
		$
		Q''+\frac1rQ'+f(Q)=0
		$
		and the relation $F'=f$ give
		\[
		\left(\frac{Q'^2}{2}+F(Q)\right)'
		=-\frac{Q'^2}{r},
		\qquad
		\left[r^2\left(\frac{Q'^2}{2}+F(Q)\right)\right]'
		=2rF(Q).
		\]
		At the origin, $Q(0)=M$ and $Q'(r)=O(r)$. At infinity,
		$Q$ and $Q'$ decay exponentially, and $F(Q)=O(Q^2)$.
		Consequently, integrating the two differential identities yields
		\begin{equation}\label{eq:radial-mechanical-energy}
			F(M)=\int_0^\infty\frac{Q'(r)^2}{r}\dd r>0,
			\qquad
			\int_{\R^2}F(Q)\dd x
			=2\pi\int_0^\infty rF(Q(r))\dd r=0.
		\end{equation}
		The strict inequality follows because $Q$ is nonconstant.
		Since $2F(s)=\lambda(e^{s^2}-1)-s^2$, the second identity gives
		\[
		B(Q)=\lambda\int_{\R^2}(e^{Q^2}-1)\dd x.
		\]
		Testing \eqref{eq:nds-pde} with $Q$ gives
		\[
		A(Q)+B(Q)=\lambda\int_{\R^2}Q^2e^{Q^2}\dd x.
		\]
		Moreover, by the definition of the action and
		\eqref{eq:radial-mechanical-energy},
		\[
		I_\lambda(Q)
		=\frac12A(Q)-\int_{\R^2}F(Q)\dd x
		=\frac12A(Q).
		\]
		This proves \eqref{eq:full-pohozaev}; polar coordinates give
		\eqref{eq:full-radial-energy}.
		If $Q$ is a ground state, Lemma~\ref{lem:full-variational}
		gives $A(Q)<4\pi$ and hence $E<2$.
	\end{proof}
	
	For $\phi,\psi\in H^1(\R^2)$, and a nonzero  solution
	$Q\in H^1(\R^2)$ of \eqref{eq:nds-pde}, we write
	\[
	L=-\Delta-f'(Q)=-\Delta+1-\lambda(1+2Q^2)e^{Q^2},\qquad
	\langle L\phi,\psi\rangle
	:=\int_{\R^2}
	\bigl(\nabla\phi\cdot\nabla\psi-f'(Q)\phi\psi\bigr)\dd x.
	\]
	The Morse index of $Q$ is the maximal dimension of a subspace
	on which $\phi\mapsto\langle L\phi,\phi\rangle$ is negative definite.
	
	In the following proposition, we determine the Morse index of a ground
	state $Q$ using its variational characterization in
	Lemma~\ref{lem:full-variational} and the sign of $\langle LQ,Q\rangle$.
	For positive radial solutions, we then use Sturm's oscillation theorem
	to study the zeros of radial kernel functions and a Fourier expansion
	in the polar angle to describe the nonradial part of $\ker L$.
	\begin{proposition}\label{prop:full-spectral}
		Let $0<\lambda<1$. Then the following statements hold.
		\begin{enumerate}
			\item[(i)]
			Every ground state of \eqref{eq:nds-pde} has Morse index one.
			
			\item[(ii)]
			Let $Q$ be a positive radial solution of \eqref{eq:nds-pde}
			with Morse index one. If its radial kernel is nontrivial,
			then this kernel is one-dimensional and is spanned by a function
			$z$ normalized by $z(0)=1$. There exists a unique $r_*>0$ such that
			$
			z(r)>0,\ 0\le r<r_*;\
			z(r_*)=0;\ 
			z(r)<0,\ r>r_*.
			$
			
			\item[(iii)]
			For every positive radial solution $Q$ of \eqref{eq:nds-pde},
			every eigenfunction of $L$ associated with a negative eigenvalue
			is radial. Moreover,
			$
			\ker L
			=
			\bigl(\ker L\cap H^1_{\mathrm{rad}}(\R^2)\bigr)
			\oplus
			\operatorname{span}\{\partial_1Q,\partial_2Q\}.
			$
		\end{enumerate}
	\end{proposition}
	\begin{proof}
		
		\emph{(i)}
		Set $\alpha=A(Q)$. By Lemma~\ref{lem:full-variational},
		$
		J(Q)=D(\alpha)=\lambda^{-1}.
		$
		Since $D(\alpha)$ is the supremum of $J$ over
		$\{u\in H^1(\R^2):A(u)=\alpha\}$ and $A(Q)=\alpha$,
		the function $Q$ attains this constrained maximum.
		The tangent space to this constraint at $Q$ is
		\[
		T=\{\phi\in H^1(\R^2):A'(Q)[\phi]=0\}
		=\left\{\phi\in H^1(\R^2):
		\int_{\R^2}f(Q)\phi\dd x=0\right\}.
		\]
		Since $A'(Q)[Q]=2A(Q)>0$, the space $T$ has codimension one.
		Differentiating the quotient defining $J$, we obtain
		\[
		J'(Q)[\phi]
		=\frac{2}{B(Q)}
		\int_{\R^2}Q\bigl(e^{Q^2}-\lambda^{-1}\bigr)\phi\dd x
		=\frac{1}{\lambda B(Q)}A'(Q)[\phi].
		\]
		Put $\nu=(\lambda B(Q))^{-1}$.
		For $\phi,\psi\in T$, we have
		$J'(Q)[\phi]=J'(Q)[\psi]=0$.
		The mixed terms in the second derivative of the quotient
		therefore vanish, and
		\[
		J''(Q)[\phi,\psi]
		=\frac{2}{B(Q)}
		\int_{\R^2}
		\bigl((1+2Q^2)e^{Q^2}-\lambda^{-1}\bigr)\phi\psi\dd x.
		\]
		Subtracting
		$\,\nu A''(Q)[\phi,\psi]
		=2\nu\int_{\R^2}\nabla\phi\cdot\nabla\psi\dd x$
		gives
		\begin{equation}\label{eq:nds-constrained-hessian}
			(J-\nu A)''(Q)[\phi,\psi]
			=-\frac{2}{\lambda B(Q)}
			\langle L\phi,\psi\rangle,
			\qquad \phi,\psi\in T.
		\end{equation}
		
		To apply constrained maximality, fix $\phi\in T$ and consider
		\[
		u_t=\left(\frac{\alpha}{A(Q+t\phi)}\right)^{1/2}
		(Q+t\phi).
		\]
		For $t\in\mathbb R$, this curve satisfies
		$A(u_t)=\alpha$, $u_0=Q$, and
		$\left.\frac{\dd u_t}{\dd t}\right|_{t=0}=\phi$.
		Since $J'(Q)=\nu A'(Q)$, differentiating along this curve yields
		\[
		0\ge
		\left.\frac{\dd^2}{\dd t^2}J(u_t)\right|_{t=0}
		=(J-\nu A)''(Q)[\phi,\phi].
		\]
		Hence \eqref{eq:nds-constrained-hessian} implies
		$\langle L\phi,\phi\rangle\ge0$ for every $\phi\in T$.
		Since $T$ has codimension one,
		every two-dimensional subspace of $H^1(\R^2)$ contains
		a nonzero vector in $T$. Hence the quadratic form
		$\phi\mapsto\langle L\phi,\phi\rangle$ cannot be negative
		definite on any two-dimensional subspace.
		The Morse index of $Q$ is therefore at most one.	
		On the other hand, the equation gives
		\[
		LQ=-2\lambda Q^3e^{Q^2},
		\qquad
		\langle LQ,Q\rangle
		=-2\lambda\int_{\R^2}Q^4e^{Q^2}\dd x<0.
		\]
		The Morse index is therefore exactly one.
		
		\emph{(ii)}
		Let $Q$ now be any positive radial solution with Morse index one,
		and suppose that its radial kernel is nontrivial.
		The radial restriction of $L$ is self-adjoint on
		$L^2_{\mathrm{rad}}(\R^2)$ with domain $H^2_{\mathrm{rad}}(\R^2)$,
		since $-f'(Q)$ is bounded. The multiplier
		$-f'(Q)-(1-\lambda)$ tends to zero at infinity and is compact
		from $H^2_{\mathrm{rad}}$ to $L^2_{\mathrm{rad}}$ by local
		Rellich compactness. Thus Weyl's theorem gives discrete spectrum
		below $1-\lambda$. Every $z\in H^1(\R^2)$ satisfying $Lz=0$ is smooth
		and decays exponentially, together with its derivatives,
		by elliptic regularity and the exterior comparison
		in Lemma~\ref{lem:full-regularity}.  
		Let $z\in\ker L\cap H^1_{\mathrm{rad}}(\R^2)$ be nonzero.
		By regularity, $z$ satisfies
		\[
		z''+\frac1r z'+f'(Q)z=0\quad(r>0),
		\qquad z'(0)=0.
		\]
		Uniqueness for the regular radial initial-value problem implies
		that $z$ is uniquely determined by $z(0)$.
		In particular, $z(0)\ne0$, since otherwise $z\equiv0$.
		We may therefore normalize $z$ by $z(0)=1$.
		Any two radial elements of the kernel with this normalization
		solve the same initial-value problem and hence coincide.
		Thus the radial kernel is one-dimensional.
		
		Since $Q\in H^1_{\mathrm{rad}}(\R^2)$ and
		$
		\langle LQ,Q\rangle
		<0,
		$
		the radial restriction of $L$ has at least one negative
		eigenvalue. The Morse-index-one assumption implies that it has
		exactly one. Since its kernel is nontrivial, zero is its second
		eigenvalue.
		By Sturm's oscillation theorem \cite[Theorem~2.1]{GesztesySimonTeschl1996}, $z$ has exactly one zero
		$r_*>0$. This zero is simple: otherwise
		$z(r_*)=z'(r_*)=0$, and uniqueness for the ordinary differential
		equation would give $z\equiv0$.
		Since $z(0)=1$, it follows that
		$
		z(r)>0,\ 0\le r<r_*;\ 
		z(r)<0, r>r_*.
		$
		
		\emph{(iii)}
		By Lemma~\ref{lem:full-regularity}, $Q$ is smooth,
		strictly radially decreasing, and exponentially decaying,
		together with its derivatives. Moreover, $f'(0)=\lambda-1<0$.
		The standard angular decomposition argument in
		\cite[proof of Theorem~5.4 (4)]{BatesShi2002}
		therefore applies. It excludes negative eigenvalues in the
		nonradial modes and shows that the first angular components of
		an element of $\ker L$ are multiples of $Q'(r)\cos\theta$ and
		$Q'(r)\sin\theta$, while all higher angular components vanish.
		Since
		$
		Q'(r)\cos\theta=\partial_1Q,\ 
		Q'(r)\sin\theta=\partial_2Q,
		$
		we obtain the conclusion
		$
		\ker L
		=
		\bigl(\ker L\cap H^1_{\mathrm{rad}}(\R^2)\bigr)
		\oplus
		\operatorname{span}\{\partial_1Q,\partial_2Q\}.
		$
	\end{proof}
	
	\subsection{Radial identities and coefficient estimates}
	We first locate the radius where the nonlinearity changes sign.
	Fix $0<\lambda<1$ and a positive radial $H^1(\R^2)$ solution
	$Q$ of \eqref{eq:nds-pde}. By Lemma~\ref{lem:full-regularity},
	$Q$ is smooth and strictly decreasing to zero. Set
	\[
	M=Q(0),\qquad b=\sqrt{\Lambda},\qquad \Lambda=\log(1/\lambda).
	\]
	Since $F(0)=0$ and
	$F'(s)=f(s)=s(e^{s^2-\Lambda}-1)<0$ for $0<s<b$,
	we have $F(s)<0$ for $0<s\le b$.
	On the other hand, \eqref{eq:radial-mechanical-energy}
	gives $F(M)>0$. Hence $M>b$.
	
	\par\smallskip\Needspace{3\baselineskip}\noindent\emph{Radial flux.}
	We define the radial flux $p$ and its logarithmic growth rate $v$ by
	\begin{equation}\label{eq:nds-phase-variables}
		p(r)=-rQ'(r)>0,\qquad
		v(r)=\frac{rp'(r)}{p(r)},\qquad r>0.
	\end{equation}
	The radial equation gives
	\begin{equation}\label{eq:nds-phase-input}
		p'=-Q'-rQ''=rf(Q),\qquad pv=rp'=r^2f(Q),\qquad Q'=-p/r.
	\end{equation}
	Let $R>0$ be the unique radius satisfying $Q(R)=b$.
	The sign of $f$ gives
	\begin{equation}\label{eq:nds-v-sign}
		v>0\quad(0<r<R),\qquad v(R)=0,\qquad v<0\quad(r>R).
	\end{equation}
	Define $\ell_\Lambda(s)=f'(s)/f(s)$ for $s>0$, $s\ne b$, and put
	\begin{equation}\label{eq:nds-phase-coefficients}
		k(r)=\frac{2-v(r)}{p(r)},\qquad
		q(r)=v(r)\bigl[\ell_\Lambda(Q(r))-2k(r)\bigr].
	\end{equation}
	Differentiating $pv=r^2f(Q)$ and using \eqref{eq:nds-phase-input},
	we obtain
	\[
	p'v+pv'=2rf(Q)+r^2f'(Q)Q'
	=\frac{2pv}{r}-\frac{p^2v}{r}\ell_\Lambda(Q).
	\]
	Using $p'=pv/r$ and $2-v=pk$, we obtain
	\begin{equation}\label{eq:nds-phase-ode}
		\begin{aligned}
			v'=\frac{2v}{r}-\frac{pv}{r}\ell_\Lambda(Q)-\frac{p'v}{p}
			=\frac vr\bigl[2-v-p\ell_\Lambda(Q)\bigr]
			=\frac{pv}{r}\bigl[k-\ell_\Lambda(Q)\bigr]=p'[k-\ell_\Lambda(Q)].
		\end{aligned}
	\end{equation}
	Consequently,
	\begin{equation}\label{eq:nds-phase-flux}
		\begin{aligned}
			&(p^2k)'
			=[p(2-v)]'
			=p'(2-v)-pv'
			=pp'k-pp'[k-\ell_\Lambda(Q)]
			=pp'\ell_\Lambda(Q),\\
			&k'
			=\frac{-pv'-(2-v)p'}{p^2}
			=\frac{-pp'[k-\ell_\Lambda(Q)]-pkp'}{p^2}
			=\frac vr[\ell_\Lambda(Q)-2k]
			=\frac qr.
		\end{aligned}
	\end{equation}
	By this and $Q'=-p/r$,
	\begin{equation}\label{eq:nds-phase-balance}
		\begin{aligned}
			\{p^2[\ell_\Lambda(Q)-2k]\}'
			&=[p^2\ell_\Lambda(Q)]'-2(p^2k)'\\
			&=2pp'\ell_\Lambda(Q)+p^2\ell_\Lambda'(Q)Q'
			-2pp'\ell_\Lambda(Q)
			=-\frac{p^3}{r}\ell_\Lambda'(Q).
		\end{aligned}
	\end{equation}
	These identities hold for $r>0$, $r\ne R$.
	
	\par\smallskip\Needspace{3\baselineskip}\noindent
	\emph{Estimates for $p$, $v$, $k$, and $q$ near $r=0$.}
	Since $Q$ is smooth and radial,  $Q'(0)=Q'''(0)=0$.
	Since $Q'(r)/r\to Q''(0)$, passing to the limit in
	$Q''+r^{-1}Q'+f(Q)=0$ yields $Q''(0)=-f(M)/2$.
	Taylor's formula and the definitions of $p$ and $v$, with $f(M)>0$, give
	\begin{equation}\label{eq:nds-phase-center}
		M-Q(r)=\frac{f(M)}4r^2+O(r^4),\qquad
		p(r)=\frac{f(M)}2r^2+O(r^4),\qquad
		v(r)=2+O(r^2).
	\end{equation}
	For $0<r<R$, set
	\begin{equation}\label{eq di}
		I_\ell(r)=\int_0^r\frac{p(t)^3}{t}\ell_\Lambda'(Q(t))\dd t.
	\end{equation}
	Since $p^2k=p(2-v)\to0$ and $p^2\ell_\Lambda(Q)\to0$ as $r\to0$,
	integrating \eqref{eq:nds-phase-flux} and then integrating by parts,
	using $Q'=-p/r$, gives
	\begin{equation}\label{eq:unconditional-flux-average}
		\begin{aligned}
			p(r)^2k(r)
			&=\int_0^r\ell_\Lambda(Q(t))p(t)p'(t)\dd t\\
			&=\frac{\ell_\Lambda(Q(r))p(r)^2}{2}
			-\frac12\int_0^r\ell_\Lambda'(Q(t))Q'(t)p(t)^2\dd t
			=\frac{\ell_\Lambda(Q(r))p(r)^2+I_\ell(r)}2.
		\end{aligned}
	\end{equation}
	The first equality in \eqref{eq:unconditional-flux-average}
	extends to $r=R$, since $\ell_\Lambda(Q)pp'=rp f'(Q)$
	extends continuously there. For $0<r<R$,
	\eqref{eq:unconditional-flux-average} gives
	\begin{equation}\label{eq18}
		2k=\ell_\Lambda(Q)+\frac{I_\ell}{p^2},\qquad
		q=v[\ell_\Lambda(Q)-2k]=-\frac{vI_\ell}{p^2},
		\qquad
		k'=\frac qr=-\frac{vI_\ell}{rp^2}.
	\end{equation}
	Since $f(M)>0$, $\ell_\Lambda=f'/f$ is smooth near $M$.
	Thus $Q(t)\to M$ implies
	$\ell_\Lambda'(Q(t))\to\ell_\Lambda'(M)$ as $t\to0$.
	Together with $p(t)=f(M)t^2/2+O(t^4)$, this gives
	\[
	I_\ell(r)=\int_0^r O(t^5)\dd t=O(r^6).
	\]
	Hence
	$I_\ell(r)/p(r)^2=O(r^2)$. Using this in \eqref{eq18}, together with
	$v(r)=2+O(r^2)$ from \eqref{eq:nds-phase-center}, we obtain, as $r\to0$, 
	\begin{equation}\label{eq:nds-kq-center}
		\begin{aligned}
			k(r)
			=\frac{\ell_\Lambda(Q(r))}{2}
			+\frac{I_\ell(r)}{2p(r)^2}
			\to k_0:=\frac{\ell_\Lambda(M)}2,\qquad
			q(r)
			=-\frac{v(r)I_\ell(r)}{p(r)^2}
			=O(r^2).
		\end{aligned}
	\end{equation}
	
	\par\smallskip\Needspace{3\baselineskip}\noindent
	\emph{Continuous extension of $q$ to $r=R$.}
	By the definitions of $q$ and $\ell_\Lambda$, together with
	$pv=r^2f(Q)$ and $pk=2-v$, we obtain, for $r>0$, $r\ne R$,
	\begin{equation}\label{eq:nds-interface-regular}
		q=v\left[\frac{f'(Q)}{f(Q)}-2k\right]
		=\frac{r^2f'(Q)-2v(2-v)}p
		=\frac{r^2f'(Q)+2v^2-4v}p.
	\end{equation}
	Set $P=p(R)=-RQ'(R)>0$. Since $v(R)=0$ and $f'(b)=2b^2$,
	the last expression extends continuously across $R$ and gives
	$
	q(R)= R^2f'(b)/P= 2b^2R^2/P>0.
	$
	Thus $q$ extends continuously to $[0,\infty)$, with $q(0)=0$.
	
	\par\smallskip\Needspace{3\baselineskip}\noindent
	\emph{Derivatives of $\ell_\Lambda$ for $s>b$.}
	For $s>b=\sqrt{\Lambda}$, the definition $\ell_\Lambda=f'/f$ gives
	\begin{equation}\label{v5:eq:certificate-ell}
		\begin{aligned}
			\ell_\Lambda(s)
			&=(\log f(s))'
			=\frac1s+\frac{2s}{1-e^{\Lambda-s^2}},\qquad
			\ell_\Lambda'(s)
			=-\frac1{s^2}+\frac2{1-e^{\Lambda-s^2}}
			-\frac{4s^2e^{\Lambda-s^2}}{(1-e^{\Lambda-s^2})^2}.
		\end{aligned}
	\end{equation}
	Then the inequality $0<1-e^{-x}<x$
	for $x>0$ gives
	$0<1-e^{\Lambda-s^2}<s^2-\Lambda<s^2$.
	Rewriting $\ell_\Lambda'(s)$ and differentiating with respect
	to $\Lambda$ at fixed $s$, we obtain
	\begin{equation}\label{eq:slope-basic}
		\begin{aligned}
			&\ell_\Lambda'(s)
			=2-\frac1{s^2}
			+\frac{2e^{\Lambda-s^2}[1-e^{\Lambda-s^2}-2s^2]}
			{(1-e^{\Lambda-s^2})^2}
			<2-\frac1{s^2},\\
			&\partial_\Lambda\ell_\Lambda(s)
			=\frac{2se^{\Lambda-s^2}}{(1-e^{\Lambda-s^2})^2}>0,
			\qquad
			\partial_\Lambda\ell_\Lambda'(s)
			=\frac{2e^{\Lambda-s^2}
				[1-e^{\Lambda-s^2}-2s^2(1+e^{\Lambda-s^2})]}
			{(1-e^{\Lambda-s^2})^3}<0.
		\end{aligned}
	\end{equation}
	Moreover, $\ell_\Lambda$ is strictly convex on $(b,\infty)$.
	Differentiating \eqref{v5:eq:certificate-ell}, we obtain
	\begin{equation}\label{eq:nds-ell-convex}
		\begin{aligned}
			\ell_\Lambda''(s)
			&=\frac2{s^3}
			-\frac{12se^{\Lambda-s^2}}{(1-e^{\Lambda-s^2})^2}
			+\frac{8s^3e^{\Lambda-s^2}(1+e^{\Lambda-s^2})}
			{(1-e^{\Lambda-s^2})^3}\\
			&=\frac2{s^3}
			+\frac{4se^{\Lambda-s^2}}{(1-e^{\Lambda-s^2})^3}
			\bigl[2s^2(1+e^{\Lambda-s^2})
			-3(1-e^{\Lambda-s^2})\bigr].
		\end{aligned}
	\end{equation}
	The function $2s^2(1+e^{-s^2})-3(1-e^{-s^2})$ vanishes at $s=0$
	and has derivative $2se^{-s^2}(2e^{s^2}-2s^2-1)>0$ for $s>0$,
	since $e^{s^2}>1+s^2$.
	As $\Lambda>0$, we obtain
	$
	2s^2(1+e^{\Lambda-s^2})-3(1-e^{\Lambda-s^2})
	>2s^2(1+e^{-s^2})-3(1-e^{-s^2})>0.
	$
	Thus $\ell_\Lambda''(s)>0$ for $s>b$.

	\par\smallskip\Needspace{3\baselineskip}\noindent
	\emph{Constructing a positive function from a sign-changing solution.}
	Suppose now that $Q$ has Morse index one and that the linearized
	operator $L$ has a nontrivial radial kernel. By Proposition~\ref{prop:full-spectral}, choose
	$z\in H^1_{\mathrm{rad}}(\R^2)$ with $Lz=0$ and $z(0)=1$.
	The function $z$ has exactly one zero $r_*>0$, with
	$z(r)>0$ for $0\le r<r_*$ and $z(r)<0$ for $r>r_*$.
	Define
	\begin{equation}\label{eq:nds-transform}
		U(r)=-rz'(r)+(v(r)-1)z(r).
	\end{equation}
	By $pv=r^2f(Q)$ in \eqref{eq:nds-phase-input}, $\ell_\Lambda(s)=f'(s)/f(s)$ and \eqref{eq:nds-phase-ode}, we have
	\[
	r^2f'(Q)+rv'
	=pv\ell_\Lambda(Q)+pv[k-\ell_\Lambda(Q)]
	=pvk=v(2-v).
	\]
	Using this identity, $(rz')'=-rf'(Q)z$ and
	$rz'=(v-1)z-U$, differentiation of $U$ yields
	\begin{equation}\label{eq:nds-U}
		\begin{aligned}
			rU'
			=-r(rz')'+rv'z+(v-1)rz'
			=v(2-v)z+(v-1)[(v-1)z-U]
			=z+(1-v)U.
		\end{aligned}
	\end{equation}
	By \eqref{eq:nds-transform} and \eqref{eq:nds-U}, we have
	$rz'=(v-1)z-U$ and $rU'=z+(1-v)U$.
	Using also the preceding identity $rv'=v(2-v)-r^2f'(Q)$
	and $pq=r^2f'(Q)+2v^2-4v$ from
	\eqref{eq:nds-interface-regular}, differentiation of
	\eqref{eq:nds-U} gives
	\begin{equation}\label{eq:nds-U-equation}
		\begin{aligned}
			(rU')'
			&=z'-v'U+(1-v)U' =\frac{(v-1)z-U+(1-v)[z+(1-v)U]}r-v'U\\
			&=\frac{v(v-2)-rv'}r\,U
			=\frac{r^2f'(Q)+2v^2-4v}r\,U
			=\frac{pq}{r}U.
		\end{aligned}
	\end{equation}
	The identities extend across $R$ by continuity.
	Since $rz'\to0$, $z\to1$ and $v\to2$ at zero,
	\begin{equation}\label{eq:nds-U-center}
		U(0)=1.
	\end{equation}
	To prove $U>0$, note that $p=-rQ'$ gives $p'=-Q'-rQ''$.
	Using $v=rp'/p$ and $Q'=-p/r$, we obtain
	\[
	(v-1)Q'
	=\left(\frac{rp'}p-1\right)\left(-\frac pr\right)
	=-p'+\frac pr
	=Q'+rQ''-Q'
	=rQ''.
	\]
	Therefore
	\[
	\mathscr W(r):=r(Q'z'-Q''z)
	=Q'[rz'-(v-1)z]=-Q'U.
	\]
	Differentiating $Q''+r^{-1}Q'+f(Q)=0$ and multiplying by $r$ gives
	$(rQ'')'=-rf'(Q)Q'+Q'/r$.
	Together with $(rz')'=-rf'(Q)z$, this yields
	\[
	\begin{aligned}
		\mathscr W'
		&=Q''(rz')+Q'(rz')'-z'(rQ'')-z(rQ'')'\\
		&=Q'(rz')'-z(rQ'')' =-rf'(Q)Q'z+rf'(Q)Q'z-\frac{Q'z}{r}
		=-\frac{Q'z}{r}.
	\end{aligned}
	\]
	Since $\mathscr W(r)=r(Q'z'-Q''z)$, regularity at zero and
	the exponential decay of $Q',Q'',z,z'$ at infinity, established
	in Lemma~\ref{lem:full-regularity} and the proof of
	Proposition~\ref{prop:full-spectral} (ii), give
	$\mathscr W(0)=\lim_{r\to\infty}\mathscr W(r)=0$.
	Since $-Q'>0$, the derivative $\mathscr W'$ has the sign of $z$.
	Thus $\mathscr W$ strictly increases from zero up to the node of $z$
	and then strictly decreases to zero. Hence $\mathscr W(r)>0$ for $r>0$,
	and
	\begin{equation}\label{eq:nds-U-positive}
		U(r)=- \mathscr W(r)/Q'(r)>0,\qquad r>0.
	\end{equation}

	We next consider $r>R$, where $f(Q(r))<0$. To estimate the exterior
	energy and derive an inequality relating $U(R)$ and $U'(R)$, we study
	the monotonicity and limits at infinity of $p^2+r^2Qf(Q)$ and
	$rQU'+pU$.
	\begin{lemma}\label{lem:exterior-geometry}\label{lem:nds-exterior}
		Let $Q\in H^1(\R^2)$ be a positive radial decreasing solution of
		\eqref{eq:nds-pde}, with $Q(R)=b$ and $P=p(R)$. Then both $p/Q$ and $\log r+Q/p$ are strictly increasing on $(R,\infty)$,
		and $p/Q\to\infty$ as $r\to\infty$. Moreover, 
		\begin{equation}\label{eq:shared-exterior-energy}
			E_{\rm out}:=\int_R^\infty rQ'^2\dd r
			\ge\max\{bP/2,\ bP-P^2/2\}.
		\end{equation}
		If $Q$ has Morse index one and a nontrivial radial kernel, then
		$bR U'(R)+P U(R)<0$, with $U$ as in \eqref{eq:nds-transform}.
	\end{lemma}
	\begin{proof}
		For $r>R$, we have $0<Q(r)<b$, so
		$p'=rf(Q)<0$ by \eqref{eq:nds-phase-input}.
		Using $p'=rf(Q)$, $Q'=-p/r$ from \eqref{eq:nds-phase-input}, and
		$f(s)-sf'(s)=-2\lambda s^3e^{s^2}$, we obtain
		\begin{equation}\label{eq30}
			\begin{aligned}
				\bigl[p^2+r^2Qf(Q)\bigr]'
				&=2pp'+2rQf(Q)+r^2Q'[f(Q)+Qf'(Q)]\\
				&=2rQf(Q)+rp[f(Q)-Qf'(Q)] =2rQf(Q)-2\lambda rpQ^3e^{Q^2}<0,
			\end{aligned}
		\end{equation}
		where the last inequality uses $f(Q)<0$ and $p,Q>0$ on $r>R$.
		Since $p=-rQ'$ and $Q,Q'$ decay exponentially, we have
		$p^2+r^2Qf(Q) \to0$
		as $r\to\infty$.
		Integration therefore gives
		\begin{equation}\label{eq:exterior-flux-energy}
			p(r)^2+r^2Q(r)f(Q(r))
			=-\int_r^\infty
			\frac{\dd}{\dd t}\bigl[p(t)^2+t^2Q(t)f(Q(t))\bigr]\dd t>0,
			\qquad r>R.
		\end{equation}
		In particular, $p/Q>r\sqrt{-f(Q)/Q}$. 
		Since $-f(Q)/Q\to1-\lambda>0$, the bound implies
		$
		p(r)/Q(r)\to\infty\ \text{as }r\to\infty.	
		$
		Moreover, direct differentiation gives
		\begin{equation}\label{eq:exterior-log-mass}
			\begin{aligned}
				&r\left(\frac pQ\right)'
				=\frac{rp'}Q-\frac{rpQ'}{Q^2}
				=\frac{p^2+r^2Qf(Q)}{Q^2}>0,\\
				&r\left(\log r+\frac Qp\right)'
				=1+\frac{rQ'}p-\frac{rQp'}{p^2}
				=-\frac{rQp'}{p^2}>0.
			\end{aligned}
		\end{equation}
		Thus both $p/Q$ and $\log r+Q/p$ are strictly increasing on $(R,\infty)$,
		and $p/Q\to\infty$ as $r\to\infty$. 
		
		Use $p'=rf(Q)$ and $Q'=-p/r$ to write
		$(pQ)'=rQf(Q)-rQ'^2$. Since $p(R)Q(R)=bP$ and $pQ\to0$
		at infinity, integration gives
		\[
		bP=p(R)Q(R)=-\int_R^\infty(pQ)'\dd r
		=E_{\rm out}-\int_R^\infty rQf(Q)\dd r.
		\]
		By \eqref{eq:exterior-flux-energy},
		$-rQf(Q)<p^2/r=rQ'^2$, and hence
		$bP  <2E_{\rm out}$.
		Since $f(b)=0$, similarly to \eqref{eq:exterior-flux-energy}, we have by \eqref{eq30} that
		\[
		\begin{aligned}
			P^2
			&=-\int_R^\infty\bigl[p^2+r^2Qf(Q)\bigr]'\dd r\\
			&=-2\int_R^\infty rQf(Q)\dd r
			+2\lambda\int_R^\infty rpQ^3e^{Q^2}\dd r
			>-2\int_R^\infty rQf(Q)\dd r.
		\end{aligned}
		\]
		Thus $bP<E_{\rm out}+P^2/2$. Combining this with $bP  <2E_{\rm out}$, we get  \eqref{eq:shared-exterior-energy}.
		
		Assume now that $Q$ has Morse index one and a nontrivial radial kernel,
		and let $U$ be defined by \eqref{eq:nds-transform}.
		To prove the boundary inequality, note that $Q'<0$ and
		$\lambda e^{Q^2}<1$ on $r>R$. By the definitions of $f$ and $\ell_\Lambda$,
		\[
		\begin{aligned}
			&Q\ell_\Lambda(Q)
			=\frac{Qf'(Q)}{f(Q)}
			=1-\frac{2\lambda Q^2e^{Q^2}}{1-\lambda e^{Q^2}},\\
			&[Q\ell_\Lambda(Q)]'
			=-2\lambda\left(\frac{Q^2e^{Q^2}}{1-\lambda e^{Q^2}}\right)'
			=-\frac{4\lambda Qe^{Q^2}(1+Q^2-\lambda e^{Q^2})Q'}
			{(1-\lambda e^{Q^2})^2}>0.
		\end{aligned}
		\]
		Using $(p^2k)'=pp'\ell_\Lambda(Q)$ from
		\eqref{eq:nds-phase-flux}, together with $Q'=-p/r$,
		$p'=pv/r$, and $pk=2-v$ from \eqref{eq:nds-phase-coefficients}, we obtain
		\[
		\begin{aligned}
			\left\{\frac{p^2}{2}[1+Q(\ell_\Lambda(Q)-2k)]\right\}'
			&=\left\{\frac{p^2}{2}[1+Q\ell_\Lambda(Q)]\right\}'
			-(Qp^2k)'\\
			&=pp'[1+Q\ell_\Lambda(Q)]
			+\frac{p^2}{2}[Q\ell_\Lambda(Q)]'
			-Q'p^2k-Q(p^2k)'\\
			&=pp'+\frac{p^3k}{r}
			+\frac{p^2}{2}[Q\ell_\Lambda(Q)]'
			=p^2\left(\frac2r+\frac12[Q\ell_\Lambda(Q)]'\right)>0.
		\end{aligned}
		\]
		On $r>R$, we have
		$0<-f(Q)/Q=1-\lambda e^{Q^2}<1-\lambda$.
		Using $pv=r^2f(Q)$ from \eqref{eq:nds-phase-input} and
		$p/Q>r\sqrt{-f(Q)/Q}$ from \eqref{eq:exterior-flux-energy}, we obtain
		\[
		0<-v=\frac{r^2[-f(Q)/Q]}{p/Q}
		<r\sqrt{ -f(Q)/Q}
		<r\sqrt{1-\lambda}.
		\]
		Hence $v=O(r)$ as $r\to\infty$.
		Since $Q\to0$ and $1-\lambda>0$, the preceding formula for
		$Q\ell_\Lambda(Q)$ gives $Q\ell_\Lambda(Q)\to1$.
		Together with $v=O(r)$ and the exponential decay of $Q,Q'$,
		the identities $pk=2-v$ and $p=-rQ'$ yield as $r\to\infty$,
		\[
		\begin{aligned}
			\frac{p^2}{2}[1+Q(\ell_\Lambda(Q)-2k)]
			&=\frac{p^2}{2}[1+Q\ell_\Lambda(Q)]-Qp(2-v)\\
			&=\frac{r^2Q'^2}{2}[1+Q\ell_\Lambda(Q)]
			+rQQ'(2-v)\to0.
		\end{aligned}
		\]
		The left-hand side is strictly increasing by the derivative
		calculation above, so it is strictly negative on $(R,\infty)$.
		Dividing by $p^2/2>0$ gives
		\begin{equation}\label{eq:exterior-phase-sign}
			1+Q[\ell_\Lambda(Q)-2k]<0,\qquad r>R.
		\end{equation}
		By \eqref{eq:nds-transform} and \eqref{eq:nds-U},
		$U=-rz'+(v-1)z$ and $rU'=z+(1-v)U$.
		The estimate $v=O(r)$ and the exponential decay of $z,z'$
		therefore give $U,rU'\to0$ at infinity.
		At zero, $z\to1$, $v\to2$, and $U\to1$ give $rU'\to0$.
		On $r>R$, we have $p>0$, $v<0$ and $U>0$ by
		\eqref{eq:nds-phase-variables}, \eqref{eq:nds-v-sign}
		and \eqref{eq:nds-U-positive}.
		Using $Q'=-p/r$, $p'=pv/r$,
		$(rU')'=pqU/r$ from \eqref{eq:nds-U-equation},
		$q=v[\ell_\Lambda(Q)-2k]$ and \eqref{eq:exterior-phase-sign},
		we obtain
		\begin{equation}\label{eq:nds-exterior-boundary}
			\begin{aligned}
				(QrU'+pU)'
				&=Q'rU'+Q(rU')'+p'U+pU'\\
				&=-pU'+\frac{Qpq}{r}U+\frac{pv}{r}U+pU'\\
				&=\frac{pv}{r}[1+Q(\ell_\Lambda(Q)-2k)]U>0,
				\qquad r>R.
			\end{aligned}
		\end{equation}
		Since $QrU'+pU\to0$ at infinity, this function is strictly negative
		on $[R,\infty)$. Evaluating at $R$ gives
		$bRU'(R)+PU(R)<0$.
	\end{proof}
	
	To estimate $P=-RQ'(R)$ in Lemma~\ref{lem:exterior-geometry},
	we first compare $-Q'(R)$ with $(Q(0)-Q(R))/R$. For $\Lambda\ge 1/2$, we also
	seek an upper bound for the ratio $P/Q(R)$.
	\begin{lemma}\label{lem:unconditional-flux}
		For every positive radial solution $Q$ of \eqref{eq:nds-pde},
		one has $P=p(R)<2(M-b)$, and
		\begin{equation}\label{eq:common-interface-flux}
			P<\frac{4b}{2\Lambda+1}\quad\text{if }\Lambda\ge\frac12,
			\qquad
			P<b\quad\text{if }\Lambda>\frac32.
		\end{equation}
	\end{lemma}
	\begin{proof}
		The weighted average \eqref{eq:unconditional-flux-average}
		gives $k>0$ for $0<r<R$.
		Since $p'=(-Q')(2-kp)$ and $k,p,-Q'>0$ on $(0,R)$,
		we have $p'<2(-Q')$. Integrating from $0$ to $R$,
		using $p(0)=0$, $Q(0)=M$, and $Q(R)=b$, gives
		\[
		P=\int_0^R p'(r)\dd r
		<2\int_0^R(-Q'(r))\dd r
		=2(M-b).
		\]
		If $\Lambda\ge1/2$, the function $2s+1/s$ increases on $(b,\infty)$,
		so by \eqref{v5:eq:certificate-ell}, $\ell_\Lambda(s)>2s+1/s>2b+1/b$ there. Since $v(R)=0$ and $p(R)=P$, we have
		$p(R)^2k(R)=p(R)[2-v(R)]=2P$.
		Also, $p'=rf(Q)$ gives $\ell_\Lambda(Q)pp'=rp f'(Q)$,
		which extends continuously to $R$.
		Taking $r\to R^-$ in the first equality of
		\eqref{eq:unconditional-flux-average}, we obtain
		\[
		2P=\int_0^R\ell_\Lambda(Q)pp'\dd r
		>(2b+1/b)\int_0^Rpp'\dd r
		=\frac{2b+1/b}{2}P^2.
		\]
		This proves the first bound in \eqref{eq:common-interface-flux};
		the second follows because $4/(2\Lambda+1)<1$ when $\Lambda>3/2$.
	\end{proof}

	Next we obtain integral formulas for $r^2$ and $v(r)$ by integrating
	the derivatives of $\log\bigl(r^2/(M-Q(r))\bigr)$ and
	$\log\bigl(r^2/p(r)\bigr)$.
	By $Q'=-p/r$ in \eqref{eq:nds-phase-input},
	\[
	\left(\log\frac{r^2}{M-Q(r)}\right)'
	=\frac2r+\frac{Q'}{M-Q}
	=\frac2r-\frac{p}{r(M-Q)}.
	\]
	The expansions in \eqref{eq:nds-phase-center} give
	$r^2/(M-Q(r))\to4/f(M)$ and
	$2/r-p/[r(M-Q(r))]=O(r)$ as $r\to0$.
	Integrating the preceding identity from $\varepsilon$ to $r$
	and letting $\varepsilon\to0$, using the limit above, gives
	\[
	\log\frac{r^2}{M-Q(r)}-\log\frac4{f(M)}
	=\int_0^r
	\left[\frac2t-\frac{p(t)}{t(M-Q(t))}\right]\dd t.
	\]
	Exponentiating and solving for $r^2$, we obtain  
	\begin{equation}\label{eq:common-radius}
		r^2=\frac{4(M-Q(r))}{f(M)}
		\exp\left(\int_0^r
		\left[\frac2t-\frac{p(t)}{t(M-Q(t))}\right]\dd t\right).
	\end{equation}
	
	Let $Q$ be a positive radial solution of \eqref{eq:nds-pde}.
	For $0<r\le R$, the definitions of $v$ and $k$ in
	\eqref{eq:nds-phase-variables} and \eqref{eq:nds-phase-coefficients} give
	\[
	\left(\log\frac{r^2}{p(r)}\right)'
	=\frac2r-\frac{p'}p=\frac{2-v}{r}=\frac{kp}{r}.
	\]
	By \eqref{eq:nds-phase-center}, $r^2/p(r)\to2/f(M)$ and
	$kp/r=(2-v)/r=O(r)$ as $r\to0$. Integrating the logarithmic
	derivative from zero to $r$ gives
	\begin{equation}\label{eq:nds-radius-over-flux}
		\frac{r^2}{p(r)}=\frac2{f(M)}
		\exp\left(\int_0^r\frac{k(t)p(t)}t\dd t\right),
		\qquad 0<r\le R.
	\end{equation}
	Using $v(r)=f(Q(r))r^2/p(r)$ from \eqref{eq:nds-phase-input}
	and substituting \eqref{eq:nds-radius-over-flux}, we obtain
	\begin{equation}\label{eq:phase}
		v(r)=\frac{2f(Q(r))}{f(M)}
		\exp\left(\int_0^r\frac{k(t)p(t)}t\dd t\right),
		\qquad 0<r\le R.
	\end{equation}
	For $0<r\le R$, substituting \eqref{eq:nds-radius-over-flux}
	with $t$ in place of $r$ into the factor $t^2/p(t)$ gives
	\begin{equation}\label{eq:radius}
		\begin{aligned}
			r^2
			&=2\int_0^r t\dd t
			=2\int_0^r\frac{t^2}{p(t)}\frac{p(t)}t\dd t =\frac4{f(M)}\int_0^r
			\exp\left(\int_0^t\frac{k(u)p(u)}u\dd u\right)
			\frac{p(t)}t\dd t.
		\end{aligned}
	\end{equation}
	
	\section{Radial nondegeneracy: an interior--exterior comparison}
	\label{v5:sec-interface}
	
	Throughout this section, $Q\in H^1(\R^2)$ is a positive radial solution
	of \eqref{eq:nds-pde} with Morse index one. We estimate the radial
	coefficients and the flux on $(0,R)$, and sharpen the exterior boundary
	inequality of Lemma~\ref{lem:nds-exterior} by comparison on $(R,\infty)$.
	The monotonicity of a ratio formed from integrals of the flux allows
	an estimate at $R$ to control the comparison throughout $(0,R)$.
	Combining the interior and exterior estimates gives a sufficient
	condition for radial nondegeneracy, which we verify directly when
	$A(Q)\le2\pi$.
	
	Recall the following notation for the radial solution $Q$ and its flux $p$.
	\begin{center}
		\begin{tabular}{@{}p{.35\linewidth}p{.60\linewidth}@{}}
			$M=Q(0)$ & Maximum value of $Q$.\\[2pt]
			$\Lambda=\log(1/\lambda),\quad b=\sqrt\Lambda$
			& Parameter $\Lambda$ and positive zero $b$ of $f$.\\[2pt]
			$Q(R)=b$ & Radius $R$ at which $f(Q(r))$ changes sign.\\[2pt]
			$p(r)=-rQ'(r),\quad P=p(R)$ & Radial flux $p$ and its maximum $P$.\\[2pt]
			$I(r)=\int_0^r p(t)^2\,dt/t$
			& Dirichlet energy of $Q$ in the disk $|x|<r$, divided by $2\pi$.
		\end{tabular}
	\end{center}
	\subsection{Interior coefficient and flux estimates}

	To study the sign of $q$ and the monotonicity of $k$ on $(0,R)$,
	we use the identities $q=-vI_\ell/p^2$ and $k'=q/r$ in \eqref{eq18}.
	Since the weighted integral $I_\ell$ vanishes at $r=0$, we first
	examine the sign of its derivative.
	\begin{lemma}\label{ir:phase-shape}
		On $(0,R)$, $q$ changes sign at most once, from negative to positive,
		and $k$ has no interior local maximum.
	\end{lemma}
	\begin{proof}
		By \eqref{eq:nds-ell-convex}, $Q'<0$ and the definition of $I_\ell$ in \eqref{eq di},
		\[
		(\ell_\Lambda'(Q))'=\ell_\Lambda''(Q)Q'<0,
		\qquad
		I_\ell'=\frac{p^3}{r}\ell_\Lambda'(Q),
		\qquad I_\ell(0)=0.
		\]
		Thus $I_\ell'$ can change sign only from positive to negative.
		Starting at zero, $I_\ell$ is either negative throughout, or is initially
		positive and can cross zero at most once, from positive to negative.
		Since $v,p>0$ on $(0,R)$, \eqref{eq18} gives
		$q=-vI_\ell/p^2$ and $k'=q/r$.
		Hence $q$ and $k'$ can change sign only from negative to positive,
		which also excludes an interior local maximum of $k$.
	\end{proof}
	
	To estimate $v$ through \eqref{eq:phase}, set, for $s>b$,
	\[
	\eta(s)=\ell_\Lambda(s)-2s
	=\frac1s+\frac{2s}{e^{s^2-\Lambda}-1}.
	\]
	Thus $\eta>0$, and \eqref{eq:slope-basic} gives
	$\eta'(s)<-s^{-2}<0$.
	For $0<r<R$ and $0\le t\le r$, we have
	$Q(r)\le Q(t)\le M$ and
	$\eta(M)\le\eta(Q(t))\le\eta(Q(r))$.
	Substituting $\ell_\Lambda(Q(t))=2Q(t)+\eta(Q(t))$ into
	the first equality in \eqref{eq:unconditional-flux-average},
	and using $p(t)p'(t)>0$ for $0<t<r$ and
	$\int_0^r p(t)p'(t)\dd t=p(r)^2/2$, we obtain
	\begin{equation}\label{eq:new-k-density}
		Q(r)+\frac{\eta(M)}2
		\le k(r)\le M+\frac{\eta(Q(r))}2.
	\end{equation}
	For $0<r<R$, multiply \eqref{eq:new-k-density} at $t$ by
	$p(t)/t=-Q'(t)>0$ and integrate from $0$ to $r$.
	With $s=Q(t)$ and
	$\bigl(\log[s(1-e^{\Lambda-s^2})]\bigr)'=\eta(s)$, we obtain
	\[
	\begin{aligned}
		\frac{M^2-Q(r)^2}{2}+\frac{\eta(M)}2(M-Q(r))
		\le \int_0^r\frac{k(t)p(t)}t\dd t
		\le M(M-Q(r))
		+\frac12\log
		\frac{M(1-e^{\Lambda-M^2})}
		{Q(r)(1-e^{\Lambda-Q(r)^2})}.
	\end{aligned}
	\]
	By \eqref{eq:phase} and
	$f(s)=s(1-e^{\Lambda-s^2})e^{s^2-\Lambda}$,
	\[
	v(r)=
	\frac{2Q(r)(1-e^{\Lambda-Q(r)^2})}
	{M(1-e^{\Lambda-M^2})}
	\exp\left(Q(r)^2-M^2+
	\int_0^r\frac{k(t)p(t)}t\dd t\right).
	\]
	Inserting the preceding lower and upper integral bounds gives,
	respectively,
	\[
	\begin{aligned}
		v(r)
		&\ge
		\frac{2Q(r)(1-e^{\Lambda-Q(r)^2})}
		{M(1-e^{\Lambda-M^2})}
		e^{-(M^2-Q(r)^2)/2+\eta(M)(M-Q(r))/2},\\
		v(r)
		&\le
		\frac{2Q(r)(1-e^{\Lambda-Q(r)^2})}
		{M(1-e^{\Lambda-M^2})}
		e^{-Q(r)(M-Q(r))}
		\sqrt{\frac{M(1-e^{\Lambda-M^2})}
			{Q(r)(1-e^{\Lambda-Q(r)^2})}}.
	\end{aligned}
	\]
	Since $k_0=\ell_\Lambda(M)/2=M+\eta(M)/2$, these bounds can be written as follows,
	with $h_0$ defined for $b\le s\le M$:
	\begin{equation}\label{eq:new-complete-densities}
		\begin{aligned}
			&h_0(s)=2\frac{f(s)}{f(M)}
			e^{k_0(M-s)-(M-s)^2/2},\\
			&h_0(Q(r))\le v(r)\le
			2\sqrt{\frac{Q(r)(1-e^{\Lambda-Q(r)^2})}
				{M(1-e^{\Lambda-M^2})}}
			e^{-Q(r)(M-Q(r))}.
		\end{aligned}
	\end{equation}
	Since $Q(R)^2=\Lambda$ and $v(R)=0$, both bounds extend
	continuously by zero at $R$.
	
	Using $k_0=M+\eta(M)/2$ in \eqref{eq:new-complete-densities},
	we write the lower bound for $v$ as
	\[
	h_0(s)=\frac{2s(1-e^{\Lambda-s^2})}{M(1-e^{\Lambda-M^2})}
	e^{(s^2-M^2)/2+\eta(M)(M-s)/2},
	\qquad b\le s\le M.
	\]
	For $0<r\le R$, we integrate $p'=v(-Q')$ with $p(0)=0$ and
	use $s=Q(t)$ in the integral of $h_0(Q(t))(-Q'(t))$.
	Since $\eta(M)>0$, the factor $e^{\eta(M)(M-s)/2}$ is strictly
	greater than one for $Q(r)<s<M$. Dropping this factor gives
	\begin{equation}\label{eq:new-base-primitive}
		\begin{aligned}
			p(r)
			=\int_0^r v(t)(-Q'(t))\dd t
			&\ge\int_{Q(r)}^M h_0(s)\dd s\\
			&>\frac{2}{M(1-e^{\Lambda-M^2})}
			\int_{Q(r)}^M s
			\left[e^{(s^2-M^2)/2}-e^{\Lambda-(s^2+M^2)/2}\right]\dd s\\
			&=\frac{2\left[e^{(s^2-M^2)/2}
				+e^{\Lambda-(s^2+M^2)/2}\right]_{Q(r)}^M}
			{M(1-e^{\Lambda-M^2})}\\
			&=\frac{2(1-e^{(Q(r)^2-M^2)/2})
				(1-e^{\Lambda-(Q(r)^2+M^2)/2})}
			{M(1-e^{\Lambda-M^2})}.
		\end{aligned}
	\end{equation}
	
	For the subsequent integral estimates, define
	\begin{equation}\label{eq:core-integral-definitions}
		J_1(r)=\int_0^r\frac{p(t)^3}{t}\dd t,\qquad
		I(r)=\int_0^r\frac{p(t)^2}{t}\dd t,\qquad
		G(r)=I(r)-\frac{J_1(r)}{p(r)}.
	\end{equation}
	By \eqref{eq:nds-phase-center}, $J_1(r)=O(r^6)$ and
	$I(r),G(r)=O(r^4)$ as $r\to0$; hence all three functions
	extend continuously by zero at $0$.
	
	\subsection{Exterior comparison}
	After normalizing the positive weight, we can write the ratio of integrals
	as a weighted average. We then use covariance to determine how this
	average changes when the weight is multiplied by a positive monotone factor.
	For a probability measure $\mu$, we write
	\begin{equation}\label{eq:expectation-covariance-def}
		\mathbb E_\mu\phi=\int\phi\,\dd\mu,\qquad
		\Cov_\mu(\phi,\psi)
		=\mathbb E_\mu(\phi\psi)
		-\mathbb E_\mu\phi\,\mathbb E_\mu\psi,
	\end{equation}
	whenever these integrals are finite.
	
	\begin{lemma}\label{lem:common-covariance}
		Let $\mu$ be a probability measure on an interval of $\R$.
		If $\phi,\psi,\phi\psi\in L^1(\mu)$, then
		\[
		2\Cov_\mu(\phi,\psi)
		=\iint(\phi(x)-\phi(t))(\psi(x)-\psi(t))
		\,\dd\mu(x)\dd\mu(t).
		\]
		Hence the covariance is nonnegative when the functions are
		monotone in the same direction, and nonpositive when they are
		monotone in opposite directions. These inequalities are strict
		if the integrand is nonzero on a set of positive product measure.
	\end{lemma}
	
	\begin{proof}
		
		Since $\int\dd\mu=1$, expansion and Fubini's theorem give
		\[
		\begin{aligned}
			&\iint(\phi(x)-\phi(t))(\psi(x)-\psi(t))
			\,\dd\mu(x)\dd\mu(t)\\
			&\quad=\iint[\phi(x)\psi(x)+\phi(t)\psi(t)]
			\,\dd\mu(x)\dd\mu(t)
			-\iint[\phi(x)\psi(t)+\phi(t)\psi(x)]
			\,\dd\mu(x)\dd\mu(t)\\
			&\quad=2\int\phi\psi\,\dd\mu
			-2\left(\int\phi\,\dd\mu\right)
			\left(\int\psi\,\dd\mu\right)
			=2\Cov_\mu(\phi,\psi).
		\end{aligned}
		\]
		When the functions are monotone in the same direction, the two differences in the double integral have the same sign. When they are monotone in opposite directions, their signs are opposite. This proves the sign assertions, including strictness.
	\end{proof}
	
	We normalize finite positive measures before applying the lemma.
	For $\Lambda,\xi>0$ and $j=0,1,\ldots$, define
	\begin{equation}\label{uc:exterior-ratio}
		N_j(\Lambda,\xi)=\int_0^1t^je^{-\xi t}
		(1-e^{-\Lambda(1-t^2)})\dd t,
		\qquad Z(\Lambda,\xi)=\int_0^1t^4e^{-\xi t-\Lambda(1-t^2)}\dd t.
	\end{equation}
	Set
	\begin{equation}\label{eq:new-exact-exterior}
		D_0=\min\left\{
		\frac bP,\,
		\frac12+\frac bP\left[1-\frac{N_3(\Lambda,2b/P)}
		{N_2(\Lambda,2b/P)}\right]
		\right\}>0.
	\end{equation}
	
	We use Wronskian identities to express the boundary ratio
	$-U(R)/(RU'(R))$ in terms of a weighted average on $(R,\infty)$. We then apply the covariance inequality in Lemma~\ref{lem:common-covariance}
	to bound this ratio by a quantity that depends only on $b$ and $P$.
	\begin{lemma}\label{v5:lem:exterior-interface}
		Let $Q\in H^1(\R^2)$ be a positive radial solution of
		\eqref{eq:nds-pde} with Morse index one.
		Suppose that $z\in H^1_{\mathrm{rad}}(\R^2)$ satisfies
		$Lz=0$ and $z(0)=1$, and let $U$ be defined by
		\eqref{eq:nds-transform}. Then
		\[
		U(R)+D_0RU'(R)<0.
		\]
	\end{lemma}
	\begin{proof}

		By \eqref{eq:nds-U-positive} and
		Lemma~\ref{lem:exterior-geometry},
		$U(R)>0$ and $-bRU'(R)>PU(R)>0$.
		Thus $U'(R)<0$, and we may divide the latter inequality
		by $-PRU'(R)>0$.
		Moreover, $v(R)=0$ and \eqref{eq:nds-U} give
		$z(R)=RU'(R)-U(R)<0$.
		Since $z(0)=1$, the unique simple zero of $z$ given by
		Proposition~\ref{prop:full-spectral} (ii) lies in $(0,R)$;
		hence $z$ remains negative afterwards. We have therefore shown
		\begin{equation}\label{eq:exterior-boundary-signs}
			U'(R)<0,\qquad
			-\frac{U(R)}{RU'(R)}<\frac bP,\qquad
			z(r)<0\quad\text{for }r\ge R.
		\end{equation}
		The radial equations and \eqref{eq:nds-phase-input} give
		\[
		\begin{aligned}
			(rQ')'&=-rf(Q),\qquad (rz')'=-rf'(Q)z,\\
			(rp')'&=2rf(Q)+r^2f'(Q)Q'
			=2rf(Q)-rpf'(Q).
		\end{aligned}
		\]
		Using these identities and
		$f(Q)-Qf'(Q)=-2Q^3e^{Q^2-\Lambda}$, the product rule gives
		\[
		\begin{aligned}
			&[r(Qz'-Q'z)]'
			=Q(rz')'-z(rQ')'
			=-2rQ^3e^{Q^2-\Lambda}z,\\
			&[r(pz'-p'z)]'
			=p(rz')'-z(rp')'
			=-2rf(Q)z.
		\end{aligned}
		\]
		By Lemma~\ref{lem:full-regularity} and
		Proposition~\ref{prop:full-spectral} (ii), exponential decay and
		$p=-rQ'$ make both differentiated expressions vanish at infinity.
		Integration from $r$ to infinity yields, for $r\ge R$,
		\begin{equation}\label{eq:exterior-wronskian-identities}
			\begin{aligned}
				r(Qz'-Q'z)
				&=-2\int_r^\infty
				t[-z(t)]Q(t)^3e^{Q(t)^2-\Lambda}\dd t<0,\\
				r(pz'-p'z)
				&=2\int_r^\infty
				t[-z(t)][-f(Q(t))]\dd t>0.
			\end{aligned}
		\end{equation}
		The signs follow from \eqref{eq:exterior-boundary-signs}
		and $f(Q)<0$ on $(R,\infty)$.
		At $R$, we have $Q=b$, $Q'=-P/R$, $p=P$ and
		$p'=Rf(b)=0$; the second identity in
		\eqref{eq:exterior-wronskian-identities} therefore gives
		$RPz'(R)>0$.
		Also, $v(R)=0$, \eqref{eq:nds-transform} and
		\eqref{eq:nds-U} give
		$U(R)=-Rz'(R)-z(R)$ and
		$RU'(R)=z(R)+U(R)=-Rz'(R)$.
		Evaluating both identities in
		\eqref{eq:exterior-wronskian-identities} at $R$, we obtain
		\begin{equation}\label{eq:exterior-boundary-ratio}
			\begin{aligned}
				-\frac{U(R)}{RU'(R)}
				&=-1-\frac{z(R)}{Rz'(R)}
				=\frac bP-1-\frac{bRz'(R)+Pz(R)}{RPz'(R)} =\frac bP-1+
				\frac{\displaystyle\int_R^\infty
					r(-z)Q^3e^{Q^2-\Lambda}\dd r}
				{\displaystyle\int_R^\infty
					r(-z)[-f(Q)]\dd r}.
			\end{aligned}
		\end{equation}
		
		We now estimate the integral ratio in
		\eqref{eq:exterior-boundary-ratio}.
		For $r>R$, define
		\[
		\omega(r)=\frac{-r^2z(r)}{p(r)Q(r)}e^{2Q(r)/P}>0,\qquad a_1(r)=(e^{\Lambda-Q(r)^2}-1)/Q(r)^2.
		\]
		Dividing the first identity in
		\eqref{eq:exterior-wronskian-identities} by $Qz<0$
		and using $Q'=-p/r$ gives $z'/z+p/(rQ)>0$.
		Since also $p'=rf(Q)<0$ and $p(r)<p(R)=P$, we obtain
		\[
		\begin{aligned}
			(\log\omega)'
			&=\frac2r+\frac{z'}z-\frac{p'}p
			-\frac{Q'}Q+\frac{2Q'}P =\frac2r\left(1-\frac pP\right)-\frac{p'}p
			+\left(\frac{z'}z+\frac{p}{rQ}\right)>0.
		\end{aligned}
		\]
		The function $a_1(r)=(e^{\Lambda-Q(r)^2}-1)/Q(r)^2$
		is also strictly increasing: since $Q^2<\Lambda$ and $Q'<0$,
		$a_1'=-2[e^{\Lambda-Q^2}(Q^2+1)-1]Q'/Q^3>0$.
		Consider the positive measure
		\[
		\dd\mu=e^{-2Q/P}Q^4e^{Q^2-\Lambda}(-Q')\dd r
		\quad\text{on }(R,\infty).
		\]
		Using $-Q'=p/r$ and $f(Q)=Q(e^{Q^2-\Lambda}-1)$, we have
		\begin{equation}\label{eq54}
			\omega\,\dd\mu=r(-z)Q^3e^{Q^2-\Lambda}\dd r,\qquad
			a_1\omega\,\dd\mu=r(-z)[-f(Q)]\dd r.
		\end{equation}
		Both masses are finite by exponential decay. Set $\xi=2b/P$.
		With $t=Q(r)/b$, $Q(R)=b$, $Q(r)\to0$ as $r\to\infty$ and
		$b^2=\Lambda$, \eqref{uc:exterior-ratio} gives
		\begin{equation}\label{eq55}
			\begin{aligned}
				\int_R^\infty a_1\,\dd\mu
				&=b^3\int_0^1t^2e^{-\xi t}
				(1-e^{-\Lambda(1-t^2)})\dd t
				=b^3N_2(\Lambda,\xi),\quad
				\int_R^\infty\dd\mu
				=b^5Z(\Lambda,\xi).
			\end{aligned}
		\end{equation}
		The functions $\omega,a_1,\omega a_1$ are integrable for $\mu$.
		The strict increase of $\omega,a_1$ and positive density of $\mu$
		on $(R,\infty)$ let us apply Lemma~\ref{lem:common-covariance}
		to $\dd\mu/\int_R^\infty\dd\mu$.
		Positive covariance, expanded using \eqref{eq:expectation-covariance-def}, gives
		\[
		\left(\int_R^\infty a_1\omega\,\dd\mu\right) 
		\left(\int_R^\infty\dd\mu\right)^{-1}
		>
		\left(\int_R^\infty a_1\,\dd\mu\right)
		\left(\int_R^\infty\omega\,\dd\mu\right) 
		\left(\int_R^\infty\dd\mu\right)^{-2}.
		\]
		Dividing by the positive quantity
		$(\int_R^\infty\omega\,\dd\mu)/(\int_R^\infty\dd\mu)$
		and using \eqref{eq54}, \eqref{eq55} and $b^2=\Lambda$ gives
		\begin{equation}\label{v5:eq:exterior-weighted-ratio}
			\frac{\displaystyle\int_R^\infty r(-z)[-f(Q)]\dd r}
			{\displaystyle\int_R^\infty r(-z)Q^3e^{Q^2-\Lambda}\dd r}
			=\frac{\int_R^\infty a_1\omega\,\dd\mu}
			{\int_R^\infty\omega\,\dd\mu}
			>\frac{\int_R^\infty a_1\,\dd\mu}
			{\int_R^\infty\dd\mu}
			=\frac{N_2(\Lambda,\xi)}{\Lambda Z(\Lambda,\xi)}>0.
		\end{equation}

		Integration by parts eliminates the remaining auxiliary integral.
		For all $\Lambda,\xi>0$, the function
		$t^3e^{-\xi t}(1-e^{-\Lambda(1-t^2)})$ vanishes at $t=0$ and $t=1$.
		Integrating its derivative gives
		\begin{equation}\label{eq:exterior-moment-identity}
			\begin{aligned}
				0
				&=\int_0^1
				[t^3e^{-\xi t}(1-e^{-\Lambda(1-t^2)})]'\dd t =3N_2-\xi N_3
				-2\Lambda Z(\Lambda,\xi).
			\end{aligned}
		\end{equation}
		All quantities in \eqref{v5:eq:exterior-weighted-ratio}
		are positive. Taking reciprocals and substituting into
		\eqref{eq:exterior-boundary-ratio}, then using
		\eqref{eq:exterior-moment-identity} and $\xi=2b/P$, yields
		\begin{equation}\label{v5:eq:exterior-m-threshold}
			-\frac{U(R)}{RU'(R)}
			<\frac bP-1+\frac{\Lambda Z(\Lambda,\xi)}{N_2(\Lambda,\xi)}
			=\frac{\xi}{2}-1+\frac{3-\xi N_3/N_2}{2}
			=\frac{1+\xi[1-N_3/N_2]}2.
		\end{equation}
		Combining \eqref{eq:exterior-boundary-signs},
		\eqref{v5:eq:exterior-m-threshold} and the definition
		\eqref{eq:new-exact-exterior}, we obtain
		$-U(R)/(RU'(R))<D_0$.
		Since $-RU'(R)>0$ by \eqref{eq:exterior-boundary-signs},
		multiplication gives $U(R)+D_0RU'(R)<0$.
		Finally, $0<N_3<N_2$ because the defining weight is positive
		and $0<t<1$; hence $D_0>0$.
	\end{proof}
	
	For $\xi>0$, define
	\begin{equation}\label{eq:D}
		D_1(\xi)=\frac{\xi-3+\sqrt{(\xi-1)^2+24}}4.
	\end{equation}
	Set
	\begin{equation}\label{eq:exterior-loss-definitions}
		d_0(\Lambda,P)=\frac bP-D_0.
	\end{equation}
	By \eqref{eq:new-exact-exterior}, and using
	\eqref{eq:exterior-moment-identity} with $\xi=2b/P$, we obtain
	\begin{equation}\label{new:d-formula}
		\begin{aligned}
			d_0(\Lambda,P)
			&=\left[\frac{\xi N_3(\Lambda,\xi)}{2N_2(\Lambda,\xi)}
			-\frac12\right]_+=\left[
			\frac{3N_2(\Lambda,\xi)-2\Lambda Z(\Lambda,\xi)}
			{2N_2(\Lambda,\xi)}-\frac12
			\right]_+
			=\left[1-\frac{\Lambda Z(\Lambda,\xi)}
			{N_2(\Lambda,\xi)}\right]_+.
		\end{aligned}
	\end{equation}
	Since both integrals in the last quotient are positive,
	we have $0\le d_0(\Lambda,P)<1$.

	To estimate the coefficient $D_0$ in Lemma~\ref{v5:lem:exterior-interface},
	we compare $N_3/N_2$ with a simpler weighted average of $t$ on $(0,1)$.
	We then use integration by parts and the fact that $t$ has positive
	variance to obtain a lower bound for this average.
	\begin{lemma}\label{lem:exterior-consequences}
		For every $\Lambda,P>0$, with $b=\sqrt{\Lambda}$ and $D_0$
		given by \eqref{eq:new-exact-exterior}, one has $D_0<D_1(2b/P)$.
	\end{lemma}
	\begin{proof}
		Put $\xi=2b/P$ and define the probability measure
		\[
		\dd\mu(t)=
		\frac{t^2(1-t)e^{-\xi t}}
		{\int_0^1s^2(1-s)e^{-\xi s}\dd s}\,\dd t
		\quad\text{on }(0,1).
		\]
		For $0<t<1$, we have
		\[
		\frac{1-e^{-\Lambda(1-t^2)}}{1-t}
		=\Lambda(1+t)\int_0^1e^{-\Lambda u(1-t^2)}\dd u.
		\]
		The integral on the right is positive and nondecreasing in $t$.
		Since $1+t$ is strictly increasing,   the function
		$t\mapsto(1-e^{-\Lambda(1-t^2)})/(1-t)$
		is strictly increasing on $(0,1)$.
		Thus Lemma~\ref{lem:common-covariance}, together with
		the positive density of $\mu$, gives
		$\Cov_\mu(t,(1-e^{-\Lambda(1-t^2)})/(1-t))>0$.
		By \eqref{uc:exterior-ratio}, the definition of $\mu$
		and \eqref{eq:expectation-covariance-def}, we therefore obtain
		\[
		\begin{aligned}
			\frac{N_3(\Lambda,\xi)}{N_2(\Lambda,\xi)}
			&=\frac{
				\mathbb E_\mu\left[t\frac{1-e^{-\Lambda(1-t^2)}}{1-t}\right]}
			{\mathbb E_\mu\left[\frac{1-e^{-\Lambda(1-t^2)}}{1-t}\right]} =\mathbb E_\mu t+
			\frac{\Cov_\mu\left(t,\frac{1-e^{-\Lambda(1-t^2)}}{1-t}\right)}
			{\mathbb E_\mu\left[\frac{1-e^{-\Lambda(1-t^2)}}{1-t}\right]}
			>\mathbb E_\mu t.
		\end{aligned}
		\]

		The function $t^3(1-t)^2e^{-\xi t}$ vanishes at both endpoints.
		Integrating its derivative gives
		\[
		\begin{aligned}
			0
			&=\int_0^1[t^3(1-t)^2e^{-\xi t}]'\dd t=\int_0^1t^2(1-t)e^{-\xi t}
			[3-(5+\xi)t+\xi t^2]\dd t.
		\end{aligned}
		\]
		Dividing by the normalizing integral in $\mu$, we obtain
		$3-(5+\xi)\mathbb E_\mu t+\xi\mathbb E_\mu(t^2)=0$.
		The positive density of $\mu$ on $(0,1)$ and the single zero of
		$(t-\mathbb E_\mu t)^2$ give $\mathbb E_\mu[(t-\mathbb E_\mu t)^2]>0$.
		\[
		\xi(\mathbb E_\mu t)^2-(5+\xi)\mathbb E_\mu t+3
		=\xi\bigl[(\mathbb E_\mu t)^2-\mathbb E_\mu(t^2)\bigr]
		=-\xi\mathbb E_\mu[(t-\mathbb E_\mu t)^2]<0.
		\]
		Thus $\mathbb E_\mu t$ lies between the two roots of this quadratic,
		and in particular
		\[
		\mathbb E_\mu t>
		\frac{\xi+5-\sqrt{(\xi-1)^2+24}}{2\xi}.
		\]
		Using $N_3/N_2>\mathbb E_\mu t$, $\xi=2b/P$ and
		\eqref{eq:new-exact-exterior},
		we conclude that
		\[
		D_0
		\le\frac{1+\xi(1-N_3/N_2)}2
		<\frac{1+\xi(1-\mathbb E_\mu t)}2
		<\frac{\xi-3+\sqrt{(\xi-1)^2+24}}4
		=D_1(\xi).
		\]
	\end{proof}
	
	Lemma~\ref{lem:exterior-consequences} gives an upper bound for $D_0$.
	To study how $d_0=b/P-D_0$ varies with $\Lambda$ and $P$, we
	differentiate the ratio $N_2/(\Lambda Z)$ and apply the covariance inequality.
	\begin{lemma}\label{new:d-monotonicity}
		For $\Lambda,P>0$, $d_0(\Lambda,P)$ is nondecreasing
		in $\Lambda$ and nonincreasing in $P$.
	\end{lemma}
	
	\begin{proof}
		By \eqref{new:d-formula},
		\[
		d_0(\Lambda,P)
		=\Big[
		1-\frac{\Lambda Z(\Lambda,2\sqrt{\Lambda}/P)}
		{N_2(\Lambda,2\sqrt{\Lambda}/P)}
		\Big]_+.
		\]
		For $\Lambda,\xi>0$, define
		$\Phi(\Lambda,\xi)=N_2(\Lambda,\xi)/[\Lambda Z(\Lambda,\xi)]>0$.
		We show $\Phi(\Lambda,\xi)$ is nondecreasing in $\xi$ at fixed $\Lambda$
		and in $\Lambda$ at fixed $\xi$. First fix $\Lambda>0$.
		The definition of $\Phi$ and \eqref{uc:exterior-ratio} give
		\[
		\Phi(\Lambda,\xi)
		=\frac{1}{Z(\Lambda,\xi)}
		\int_0^1
		\frac{e^{\Lambda(1-t^2)}-1}{\Lambda t^2}
		\,t^4e^{-\xi t-\Lambda(1-t^2)}\dd t.
		\]
		The function
		$t\mapsto(e^{\Lambda(1-t^2)}-1)/(\Lambda t^2)$
		is decreasing on $(0,1)$.
		Moreover, $0\le1-e^{-a}\le a$ for $a\ge0$ gives
		\[
		0\le
		\frac{e^{\Lambda(1-t^2)}-1}{\Lambda t^2}
		\,t^4e^{-\xi t-\Lambda(1-t^2)}
		=
		t^2e^{-\xi t}
		\frac{1-e^{-\Lambda(1-t^2)}}{\Lambda}
		\le t^2,
		\qquad 0<t<1.
		\]
		By \eqref{uc:exterior-ratio},
		$\partial_\xi N_2(\Lambda,\xi)=-N_3(\Lambda,\xi)$ and
		$\partial_\xi Z(\Lambda,\xi)
		=-\int_0^1t^5e^{-\xi t-\Lambda(1-t^2)}\dd t$.
		Let $\mu$ be the probability measure on $(0,1)$ with density
		$t^4e^{-\xi t-\Lambda(1-t^2)}/Z(\Lambda,\xi)$.
		By the quotient rule,
		\[
		\begin{aligned}
			\partial_\xi\Phi(\Lambda,\xi)
			&=\frac{\partial_\xi N_2}{\Lambda Z}
			-\frac{N_2}{\Lambda Z}\frac{\partial_\xi Z}{Z} =(\mathbb E_\mu t)\,
			\mathbb E_\mu\!\left[\frac{e^{\Lambda(1-t^2)}-1}{\Lambda t^2}\right]
			-\mathbb E_\mu\!\left[t\,\frac{e^{\Lambda(1-t^2)}-1}{\Lambda t^2}\right]
			\ge0.
		\end{aligned}
		\]
		The last inequality follows from Lemma~\ref{lem:common-covariance},
		since $t$ is increasing and
		$(e^{\Lambda(1-t^2)}-1)/(\Lambda t^2)$ is decreasing on $(0,1)$.
		
		Next, fix $\xi>0$.
		For $0\le u<1$, define
		\[
		A_\xi(u)=\int_0^{\sqrt{1-u}}t^2e^{-\xi t}\dd t,
		\qquad
		H_\xi(u)=\frac12(1-u)^{3/2}e^{-\xi\sqrt{1-u}}.
		\]
		Since
		$(1-e^{-\Lambda(1-t^2)})/\Lambda
		=\int_0^{1-t^2}e^{-\Lambda u}\dd u$,
		Fubini's theorem and the substitution $t=\sqrt{1-u}$
		in $Z$ give
		\begin{equation}\label{eq:C-integral-ratio}
			\Phi(\Lambda,\xi)
			=
			\frac{\int_0^1e^{-\Lambda u}A_\xi(u)\dd u}
			{\int_0^1e^{-\Lambda u}H_\xi(u)\dd u}.
		\end{equation}
		The substitution $t=\sqrt{1-u}\,z$ in $A_\xi$ gives
		\[
		\frac{A_\xi(u)}{H_\xi(u)}
		=2\int_0^1z^2e^{\xi\sqrt{1-u}(1-z)}\dd z,
		\qquad 0\le u<1.
		\]
		Thus $A_\xi(u)/H_\xi(u)$ is nonincreasing in $u$
		and tends to $2/3$ as $u\to1^-$.
		Let $\mu$ be the probability measure on $(0,1)$ with density
		proportional to $e^{-\Lambda u}H_\xi(u)$.
		By the quotient rule applied to \eqref{eq:C-integral-ratio},
		\[
		\partial_\Lambda\Phi(\Lambda,\xi)
		=\mathbb E_\mu\!\left[-u\,\frac{A_\xi(u)}{H_\xi(u)}\right]
		-\mathbb E_\mu(-u)\,
		\mathbb E_\mu\!\left[\frac{A_\xi(u)}{H_\xi(u)}\right]
		\ge0.
		\]
		The inequality follows from Lemma~\ref{lem:common-covariance},
		since $-u$ and $A_\xi(u)/H_\xi(u)$ are both nonincreasing in $u$.
		
		For fixed $P>0$, $2\sqrt{\Lambda}/P$ increases
		with $\Lambda$, so $\Phi(\Lambda,2\sqrt{\Lambda}/P)$
		is nondecreasing in $\Lambda$.
		For fixed $\Lambda>0$, $2\sqrt{\Lambda}/P$ decreases
		with $P$, so $\Phi(\Lambda,2\sqrt{\Lambda}/P)$
		is nonincreasing in $P$.
		The function $y\mapsto[1-1/y]_+$ is nondecreasing for $y>0$.
		Therefore, $d_0(\Lambda,P)$ is nondecreasing in $\Lambda$
		for fixed $P$, and nonincreasing in $P$ for fixed $\Lambda$.
	\end{proof}
	
	\subsection{A sufficient condition for radial nondegeneracy}
	
	After studying $d_0$ in Lemma~\ref{new:d-monotonicity}, we turn to
	the sign of $p^3-3vJ_1$ on $(0,R)$.
	We first prove that $p^3>3vJ_1$ for small $r>0$. We then use the
	estimates for $p$ and $v$ to see whether equality can occur before
	$r=R$.
	\begin{lemma}\label{lem:new-prefix-moment}
		Let $Q\in H^1(\R^2)$ be a positive radial solution of
		\eqref{eq:nds-pde}, and let $R$ be the radius with $Q(R)=b$.
		Then, for $0<r\le R$,
		\begin{equation}\label{eq:new-prefix-moment}
			\mathcal N(r):=p(r)^3-3v(r)J_1(r)>0.
		\end{equation}
		Moreover, $G/p^2$ is strictly increasing on $(0,R)$.
	\end{lemma}
	
	\begin{proof}
		Using $p'=pv/r$ from \eqref{eq:nds-phase-input} and
		$J_1'=p^3/r$, we obtain
		\[
		\mathcal N'
		=3p^2p'-3v'J_1-3vJ_1'
		=-3v'J_1.
		\]
		The center limits in \eqref{eq:nds-phase-center} and
		\eqref{eq:nds-kq-center} give
		$\mathcal N(0)=0$ and
		$k-\ell_\Lambda(Q)\to-k_0<0$ as $r\to0$.
		Since $p'>0$ on $(0,R)$, \eqref{eq:nds-phase-ode} implies
		$v'<0$ near zero. Thus $\mathcal N'>0$ and $\mathcal N>0$ there.
		At a first zero of $\mathcal N$ in $(0,R)$, $\mathcal N'\le0$
		implies $v'\ge0$ because $J_1>0$. It suffices to prove
		$\mathcal N(r)>0$ wherever $v'(r)\ge0$.	
		Fix $r\in(0,R)$ with $v'(r)\ge0$, and put $s=Q(r)$.
		
		\emph{Claim.} For $0\le t\le r$, we have
		\begin{equation}\label{eq:prefix-critical-point}
			k(t)\le k_0,\qquad \ell_\Lambda'(M)>0.
		\end{equation}
		Since $v'(r)\ge0$ and $p'(r)>0$,
		\eqref{eq:nds-phase-ode} gives $k(r)\ge\ell_\Lambda(s)$.
		Also, $\ell_\Lambda(s)>0$ by \eqref{v5:eq:certificate-ell}.
		Hence
		$
		q(r)=v(r)[\ell_\Lambda(s)-2k(r)]
		\le-v(r)\ell_\Lambda(s)<0.
		$
		By Lemma~\ref{ir:phase-shape}, $q$ can change sign only
		from negative to positive, so $q(t)\le0$ for $0<t\le r$.
		Thus $k'=q/r\le0$ on $(0,r]$ by \eqref{eq18}.
		Together with $k(0)=k_0$ from \eqref{eq:nds-kq-center},
		this proves $k(t)\le k_0$ for $0\le t\le r$.
		If $\ell_\Lambda'(M)\le0$, the strict convexity in
		\eqref{eq:nds-ell-convex} and $Q(t)<M$ would give
		$\ell_\Lambda'(Q(t))<\ell_\Lambda'(M)\le0$ for $0<t<R$.
		Then \eqref{eq di} would imply $I_\ell(r)<0$, and
		\eqref{eq18} would yield
		$q(r)=-v(r)I_\ell(r)/p(r)^2>0$, a contradiction.
		Therefore $\ell_\Lambda'(M)>0$.
		
		Since $\ell_\Lambda'(M)>0$,
		\eqref{v5:eq:certificate-ell} gives
		\[
		\begin{aligned}
			0<(1-e^{\Lambda-M^2})\ell_\Lambda'(M)
			&=2-\frac{1-e^{\Lambda-M^2}}{M^2}
			-\frac{4M^2}{e^{M^2-\Lambda}-1} <2-\frac{4M^2}{e^{M^2-\Lambda}-1}.
		\end{aligned}
		\]
		Hence $M^2/(e^{M^2-\Lambda}-1)<1/2$.
		By $k_0=\ell_\Lambda(M)/2$ and
		\eqref{v5:eq:certificate-ell},
		\[
		\begin{aligned}
			k_0
			&=\frac{\ell_\Lambda(M)}2
			=\frac1{2M}+\frac{M}{1-e^{\Lambda-M^2}} =M+\frac1{2M}+\frac{M}{e^{M^2-\Lambda}-1}
			<M+\frac1M.
		\end{aligned}
		\]
		In particular, $k_0>M$.
		Recalling that $s=Q(r)$, we combine
		$k(r)\ge\ell_\Lambda(s)=2s+\eta(s)$ with
		\eqref{eq:new-k-density} and use
		$\eta(s)=1/s+2s/(e^{s^2-\Lambda}-1)>0$ for $s>b$ to obtain
		$2s+\eta(s)\le k(r)\le M+\eta(s)/2<M+\eta(s)$.
		Hence
		\[
		s<\frac M2.
		\]
		The function $t(1+e^{-t})-2(1-e^{-t})$ vanishes at zero, with
		derivative $1-(1+t)e^{-t}>0$ for $t>0$, since $e^t>1+t$.
		Thus, for $t>0$,
		\begin{equation}\label{eq:exponential-secant}
			t(1+e^{-t})>2(1-e^{-t}),\qquad
			\frac2{1-e^{-t}}>1+\frac2t.
		\end{equation}
		Applying this with $t=s^2-\Lambda>0$ gives
		\[
		\ell_\Lambda(s)
		=\frac1s+\frac{2s}{1-e^{\Lambda-s^2}}
		>\frac1s+s+\frac{2s}{s^2-\Lambda}
		>s+\frac3s.
		\]
		Since $\ell_\Lambda(s)\le k(r)\le k_0<M+1/M$ and $s<M/2$, it holds
		$
		3<s\bigl(\ell_\Lambda(s)-s\bigr)
		\le  s(M-s)+\frac{s}{M}
		<\frac{M^2}{4}+\frac12.
		$
		Thus \[s(k_0-s)>3,\qquad M^2>10,\qquad \Lambda<s^2<M^2/4.\]
		
		We now estimate $p(r)/v(r)$.
		For $0<t<r$, \eqref{eq:phase}, $k\le k_0$ on $[0,r]$
		and $p/\tau=-Q'$ give
		\[
		\begin{aligned}
			\frac{v(t)}{v(r)}
			&=\frac{f(Q(t))}{f(s)}
			\exp\left(-\int_t^r\frac{k(\tau)p(\tau)}{\tau}\dd\tau\right) \ge\frac{f(Q(t))}{f(s)}e^{-k_0(Q(t)-s)}.
		\end{aligned}
		\]
		For $s<\tau\le M$, the definition of $f$ gives
		\[
		\frac{f(\tau)}{f(s)}
		=\frac{\tau}{s}e^{\tau^2-s^2}
		\frac{1-e^{\Lambda-\tau^2}}{1-e^{\Lambda-s^2}}
		>\frac{\tau}{s}e^{\tau^2-s^2}.
		\]
		Since $p(0)=0$, the fundamental theorem of calculus,
		$p'=v(-Q')$ and the preceding two estimates give
		\[
		\begin{aligned}
			\frac{p(r)}{v(r)}
			=\frac1{v(r)}\int_0^r p'(t)\dd t
			=\int_0^r\frac{v(t)}{v(r)}(-Q'(t))\dd t 
			&>\frac1s\int_0^r
			Q(t)e^{(Q(t)-s)(Q(t)+s-k_0)}(-Q'(t))\dd t \\
			&=\frac1s\int_s^M
			\tau e^{(\tau-s)(\tau+s-k_0)}\dd\tau,
		\end{aligned}
		\]
		By \eqref{v5:eq:certificate-ell}, $k_0=\ell_\Lambda(M)/2>M$.
		Thus $\tau\le M<k_0$, and hence
		\[
		\frac{\dd}{\dd\tau}e^{(\tau-s)(\tau+s-k_0)}
		=(2\tau-k_0)e^{(\tau-s)(\tau+s-k_0)}
		<\tau e^{(\tau-s)(\tau+s-k_0)}.
		\]
		Integrating from $s$ to $M$ gives
		\begin{equation}\label{eq:prefix-ratio-lower}
			\frac{p(r)}{v(r)}
			>\frac{e^{(M-s)(M+s-k_0)}-1}{s}.
		\end{equation}	
		To estimate the last expression, note that
		$t/(e^{3t/4}-1)$ decreases for $t\ge10$:
		its derivative has numerator $e^{3t/4}(1-3t/4)-1<0$.
		Using $M^2>10$, $\Lambda<M^2/4$ and the bounds
		$e^{15/2}>e^5>144$ and $\log2>2/3$, we obtain
		\[
		\begin{aligned}
			M(k_0-M)
			&=\frac12+\frac{M^2}{e^{M^2-\Lambda}-1}
			<\frac12+\frac{M^2}{e^{3M^2/4}-1} <\frac12+\frac{10}{e^{15/2}-1}
			<\frac23<\log2.
		\end{aligned}
		\]
		Also, $e^3>20$, and
		$(e^t-6t-2)'=e^t-6>0$ for $t\ge3$.
		Hence $e^t>6t+2$ for $t\ge3$.
		Together with $s(k_0-s)>3$ and
		$(M-s)(M+s-k_0)=s(k_0-s)-M(k_0-M)$, this gives
		\begin{equation}\label{eq:new-prefix-fixed-comparison}
			\begin{aligned}
				\frac{p(r)}{v(r)}
				&>\frac{e^{s(k_0-s)-M(k_0-M)}-1}{s} >\frac{\tfrac12e^{s(k_0-s)}-1}{s}
				>3(k_0-s)>3(M-s).
			\end{aligned}
		\end{equation}
		
		Since $p$ increases on $(0,R)$ and $p/t=-Q'$,
		\[
		J_1(r)
		=\int_0^r p(t)^2(-Q'(t))\dd t
		\le p(r)^2\int_0^r(-Q'(t))\dd t
		=(M-s)p(r)^2.
		\]
		Since $v(r)>0$ by \eqref{eq:nds-v-sign}, the bound for $J_1$
		and \eqref{eq:new-prefix-fixed-comparison} give
		$
		\mathcal N(r)
		=p(r)^3-3v(r)J_1(r)
		\ge p(r)^3-3v(r)(M-s)p(r)^2
		>0.
		$
		The first-zero argument proves $\mathcal N>0$
		on $(0,R)$. At $R$, $v(R)=0$ and $p(R)=P>0$ give
		$\mathcal N(R)=P^3>0$.
		Finally, using $p'=pv/r$, $J_1'=p^3/r$, $I'=p^2/r$
		and $G=I-J_1/p$, differentiation yields
		\[
		\left(\frac{3J_1}{p}-2I\right)'
		=\frac{\mathcal N}{rp},\qquad
		\left(\frac G{p^2}\right)'
		=\frac{v}{rp^2}\left(\frac{3J_1}{p}-2I\right).
		\]
		By \eqref{eq:nds-phase-center} and \eqref{eq:core-integral-definitions},
		$3J_1/p-2I\to0$ as $r\to0$.
		The first identity and $\mathcal N>0$ give $3J_1/p-2I>0$ on $(0,R)$.
		Since $p,v>0$ there, the second identity gives $(G/p^2)'>0$.
	\end{proof}
	
	Recall from \eqref{eq:nds-phase-variables} that $p=-rQ'$,
	and from \eqref{eq:core-integral-definitions} that
	$I(r)=\int_0^r p(t)^2\dd t/t$,
	$J_1(r)=\int_0^r p(t)^3\dd t/t$ and $G=I-J_1/p$.
	The following criterion uses these integrals and the exterior
	coefficient $D_0$ in \eqref{eq:new-exact-exterior}.
	
	To obtain a sufficient condition for radial nondegeneracy, we test
	$(rU')'=(pq/r)U$ against a comparison function on $(0,R)$ and use
	$G(r)/p(r)^2\le G(R)/P^2$ from Lemma~\ref{lem:new-prefix-moment}
	to bound $U(R)+D_0RU'(R)$ from below.
	We seek a nonnegative lower bound, since a nontrivial radial kernel
	would give $U(R)+D_0RU'(R)<0$ by Lemma~\ref{v5:lem:exterior-interface}.
	
	\begin{proposition}\label{prop:new-terminal}
		If
		\begin{equation}\label{eq:new-terminal-criterion}
			\left[(\ell_\Lambda'(M))_+
			\left(\frac{J_1(R)}P+D_0P^2\right)-2\right]
			\frac{G(R)}{P^2}\le\frac12,
		\end{equation}
		then $L$ has trivial kernel in $H^1_{\mathrm{rad}}(\R^2)$.
	\end{proposition}
	\begin{proof}
		\par\smallskip\Needspace{3\baselineskip}\noindent
		\emph{Positivity and monotonicity of $U$.}
		Suppose that a nontrivial radial kernel exists, and take $U$ as in
		\eqref{eq:nds-transform}. By \eqref{eq:nds-U-positive} and
		\eqref{eq:exterior-boundary-signs}, $U>0$ and $U'(R)<0$.
		Since $p,U>0$ on $(0,R)$, \eqref{eq:nds-U-equation} gives
		$(rU')'=(pU/r)q$, which has the same sign as $q$.
		By Lemma~\ref{ir:phase-shape}, $q$ either does not change sign,
		or changes once from negative to positive.
		In the first case, $rU'$ is monotone on $(0,R)$;
		in the second, it is first nonincreasing and then nondecreasing.
		By \eqref{eq:nds-phase-center} and \eqref{eq:nds-U-center},
		$v(r)\to2$ and $U(r)\to1$ as $r\to0$.
		Since $z(0)=1$, \eqref{eq:nds-U} gives $rU'(r)\to0$.
		Consequently $rU'(r)\le\max\{0,RU'(R)\}=0$, so $U'\le0$ on $(0,R]$.
		
		For $0<r<R$, using $p'=pv/r$, $J_1'=p^3/r$ and $I'=p^2/r$,
		we obtain
		\[
		r\left(\frac{J_1}{p}\right)'
		=p^2-\frac{vJ_1}{p},\qquad
		G'=\frac{p^2}{r}-\left(\frac{J_1}{p}\right)'
		=\frac{vJ_1}{rp}>0.
		\]
		Here the strict inequality uses $v>0$ for $0<r<R$
		from \eqref{eq:nds-v-sign}, together with $p,J_1>0$.
		\par\smallskip\Needspace{3\baselineskip}\noindent
		\emph{The comparison function $\phi$.}
		Define $\phi$ for $0<r\le R$ and the differential operator
		$\mathcal L$ by
		\[
		\phi(r)=\frac{J_1(R)}P+D_0P^2-\frac{J_1(r)}{p(r)},
		\qquad \mathcal Lw=(rw')'-\frac{pq}{r}w.
		\]
		By \eqref{eq:nds-phase-center} and
		\eqref{eq:core-integral-definitions}, $J_1/p=O(r^4)$
		as $r\to0$, so $\phi$ extends continuously to $r=0$;
		also $\mathcal LU=0$ by \eqref{eq:nds-U-equation}.
		Using \eqref{eq:nds-phase-coefficients},
		\eqref{eq:nds-phase-ode}, $v+pk=2$ and the preceding
		derivative identities, we compute, for $0<r<R$,
		\[
		\begin{aligned}
			&v^2-pq-rv'
			=v^2-pv[\ell_\Lambda(Q)-2k]-pv[k-\ell_\Lambda(Q)]
			=v(v+pk)=2v,\\
			&\mathcal L\left(\frac{J_1}{p}\right)
			=2pp'-v'\frac{J_1}{p}
			-v\left(\frac{J_1}{p}\right)'-\frac{pq}{r}\frac{J_1}{p} =pp'+\frac{J_1}{rp}(v^2-pq-rv')=pp'+2G'.
		\end{aligned}
		\]
		Convexity in \eqref{eq:nds-ell-convex} and $Q(r)<M$ give
		$\ell_\Lambda'(Q(r))\le\ell_\Lambda'(M)\le(\ell_\Lambda'(M))_+$.
		Hence \eqref{eq di} implies
		$I_\ell\le(\ell_\Lambda'(M))_+J_1$, and \eqref{eq18},
		with $v>0$, yields
		\[
		\frac{pq}{r}=-\frac{vI_\ell}{rp}
		\ge-\frac{(\ell_\Lambda'(M))_+vJ_1}{rp}
		=-(\ell_\Lambda'(M))_+G'.
		\]
		Since $J_1(R)/P+D_0P^2>0$, it follows that, for $0<r<R$,
		\[
		\begin{aligned}
			\mathcal L\phi
			&=-\left(\frac{J_1(R)}P+D_0P^2\right)\frac{pq}{r}
			-\mathcal L\left(\frac{J_1}{p}\right) \le\left[(\ell_\Lambda'(M))_+
			\left(\frac{J_1(R)}P+D_0P^2\right)-2\right]G'-pp'.
		\end{aligned}
		\]
		By \eqref{eq:nds-phase-center}, \eqref{eq:nds-kq-center}
		and \eqref{eq:core-integral-definitions},
		$p(r)\sim f(M)r^2/2$, $v(r)\to2$, $q(r)=O(r^2)$
		and $J_1(r)=O(r^6)$ as $r\to0$.
		Since $f(M)>0$, $p'=pv/r$ and $G'=vJ_1/(rp)$, we have
		$
		\frac{pq}{r}=O(r^3),\ 
		pp'=\frac{p^2v}{r}=O(r^3),\ 
		G'=\frac{vJ_1}{rp}=O(r^3).
		$
		Thus the preceding identities give
		\[
		\mathcal L\phi
		=-\left(\frac{J_1(R)}P+D_0P^2\right)\frac{pq}{r}
		-pp'-2G'=O(r^3).
		\]
		\par\smallskip\Needspace{3\baselineskip}\noindent
		\emph{An upper bound for $\int_0^R U\mathcal L\phi\,\dd r$.}
		We may therefore integrate from zero to $r$.
		Using $G(0)=p(0)=0$ and extending to $r=R$ by continuity,
		we obtain, for $0<r\le R$,
		\[
		H(r):=\int_0^r\mathcal L\phi(t)\dd t
		\le\left[(\ell_\Lambda'(M))_+
		\left(\frac{J_1(R)}P+D_0P^2\right)-2\right]G(r)-\frac{p(r)^2}{2}.
		\]
		If $(\ell_\Lambda'(M))_+(J_1(R)/P+D_0P^2)-2\le0$,
		then $G(r)\ge0$ gives $H(r)\le-p(r)^2/2<0$
		for $0<r\le R$.
		If this coefficient is positive, the increase of $G/p^2$
		from Lemma~\ref{lem:new-prefix-moment} and continuity at $R$
		give $G(r)\le p(r)^2G(R)/P^2$ for $0<r\le R$.
		Substituting this upper bound into the inequality for $H$
		and using \eqref{eq:new-terminal-criterion}, we obtain
		\[
		H(r)\le p(r)^2\left\{
		\left[(\ell_\Lambda'(M))_+
		\left(\frac{J_1(R)}P+D_0P^2\right)-2\right]
		\frac{G(R)}{P^2}-\frac12\right\}\le0.
		\]
		Thus $H(r)\le0$ for $0<r\le R$, and $H(0)=0$ by definition.
		
		Since $H(0)=0$, $U>0$, $U'\le0$ and $H\le0$ for
		$0<r\le R$, integration by parts gives
		\[
		\int_0^R U\mathcal L\phi\dd r
		=\int_0^R UH'\dd r
		=U(R)H(R)-\int_0^R U'H\dd r\le0.
		\]
		\par\smallskip\Needspace{3\baselineskip}\noindent
		\emph{A lower bound for $\int_0^R U\mathcal L\phi\,\dd r$.}
		On the other hand, the definition of $\phi$ and the
		preceding derivative identity give
		$r\phi'=-r(J_1/p)'=-p^2+vJ_1/p$.
		Using $p(R)=P$ and $v(R)=0$ from \eqref{eq:nds-v-sign},
		we obtain $\phi(R)=D_0P^2$ and $R\phi'(R)=-P^2$.
		By \eqref{eq:nds-phase-center} and
		\eqref{eq:core-integral-definitions},
		$p^2,J_1/p=O(r^4)$ and $v\to2$, so $r\phi'=O(r^4)$
		as $r\to0$.
		Also, $p,q=O(r^2)$ by \eqref{eq:nds-phase-center}
		and \eqref{eq:nds-kq-center}, while $U\to1$.
		Thus \eqref{eq:nds-U-equation} gives $(rU')'=O(r^3)$.
		Since $rU'\to0$ at zero, integration yields $rU'=O(r^4)$.
		Both $U$ and $\phi$ are bounded near zero, so
		$r(U\phi'-U'\phi)\to0$ there.
		Using $\mathcal LU=0$ and integrating by parts, we therefore obtain
		\[
		\begin{aligned}
			\int_0^R U\mathcal L\phi\dd r
			&=\int_0^R(U\mathcal L\phi-\phi\mathcal LU)\dd r
			=\int_0^R\bigl[U(r\phi')'-\phi(rU')'\bigr]\dd r\\
			&=\left[r(U\phi'-U'\phi)\right]_0^R
			=U(R)\,R\phi'(R)-RU'(R)\,\phi(R)\\
			&=-P^2U(R)-D_0P^2RU'(R)
			=-P^2[U(R)+D_0RU'(R)]>0,
		\end{aligned}
		\]
		where the strict inequality follows from
		Lemma~\ref{v5:lem:exterior-interface}.
		This contradicts the preceding nonpositive bound.
	\end{proof}
	
	Define
	\begin{equation}\label{new:terminal-density}
		\begin{aligned}
			\mathcal T
			&:=\Big[(2-M^{-2})\big(\frac{J_1(R)}P+D_0P^2\big)-2\Big]
			\frac{G(R)}{P^2} =\frac{G(R)}P
			\Big[(2-M^{-2})\big(\frac{J_1(R)}{P^2}+D_0P\big)-\frac2P\Big].
		\end{aligned}
	\end{equation}
	
	\begin{corollary}\label{cor:terminal-density-criterion}
		If $\mathcal T\le1/2$, then $L$ has trivial kernel in
		$H^1_{\mathrm{rad}}(\R^2)$.
	\end{corollary}
	\begin{proof}
		By \eqref{eq:core-integral-definitions},
		$G(R)=\int_0^R \frac{p(t)^2}{t}\bigl(1-p(t)/P\bigr)\dd t>0$
		since $0<p(t)<P$ for $0<t<R$.
		If $\ell_\Lambda'(M)\le0$, then the left-hand side of
		\eqref{eq:new-terminal-criterion} equals $-2G(R)/P^2<0$.
		Otherwise, \eqref{eq:slope-basic} gives
		$0<\ell_\Lambda'(M)<2-M^{-2}$.
		Since $J_1(R)/P+D_0P^2>0$, the definition
		\eqref{new:terminal-density} yields
		\[
		\left[(\ell_\Lambda'(M))_+
		\left(\frac{J_1(R)}P+D_0P^2\right)-2\right]
		\frac{G(R)}{P^2}
		<\mathcal T\le\frac12.
		\]
		Thus \eqref{eq:new-terminal-criterion} holds in both cases,
		and Proposition~\ref{prop:new-terminal} proves the conclusion.
	\end{proof}
	
	\begin{corollary}\label{cor:analytic-low-energy}
		Let $Q$ be a positive radial solution of \eqref{eq:nds-pde}
		with Morse index one. If
		$\int_{\R^2}|\nabla Q|^2\dd x\le2\pi$, then
		\[
		\ker_{H^1(\R^2)}L
		=\operatorname{span}\big\{\partial_1Q,\partial_2Q\big\}.
		\]
	\end{corollary}
	
	\begin{proof}
		By Proposition~\ref{prop:new-terminal} and
		Proposition~\ref{prop:full-spectral}~(iii), it is enough
		to prove \eqref{eq:new-terminal-criterion}.
		By \eqref{eq:full-radial-energy}, the assumption $A(Q)\le2\pi$
		gives $E=A(Q)/(2\pi)\le1$.
		For $0<r<R$, \eqref{eq:nds-phase-input} and
		\eqref{eq:nds-v-sign} give $p'=pv/r>0$.
		Since $\ell_\Lambda(Q(r))>0$ by
		\eqref{v5:eq:certificate-ell},
		\eqref{eq:unconditional-flux-average} gives $k(r)>0$.
		Thus $0<v(r)=2-p(r)k(r)<2$ by
		\eqref{eq:nds-phase-coefficients}.
		Using $p=-rQ'$ in the definitions of $E$ and $I$ in
		\eqref{eq:full-radial-energy} and \eqref{eq:core-integral-definitions},
		we have $E-I(R)=\int_R^\infty rQ'(r)^2\dd r>0$,
		since $Q'(r)<0$ for $r\neq 0$.
		Since $p(0)=0$ and $p(R)=P$, we obtain
		\[
		P^2
		=2\int_0^R p(r)p'(r)\dd r
		=2\int_0^R\frac{p(r)^2v(r)}r\dd r
		<4I(R)<4E\le4.
		\]
		Also, $0<p(r)<P$ for $0<r<R$, so
		\eqref{eq:core-integral-definitions} gives
		\[
		G(R)
		=\int_0^R\frac{p(r)^2}{r}
		\big(1-\frac{p(r)}P\big)\dd r>0.
		\]
		By \eqref{eq:new-exact-exterior}, $0<D_0P^2\le bP$.
		Since $E_{\rm out}=E-I(R)$, \eqref{eq:shared-exterior-energy}
		gives $bP\le E-I(R)+P^2/2$.
		Using $J_1(R)>0$ and the definition of $G$ in
		\eqref{eq:core-integral-definitions}, we obtain
		\[
		0<\frac{J_1(R)}P+D_0P^2
		=I(R)-G(R)+D_0P^2
		\le I(R)-G(R)+bP
		\le E-G(R)+\frac{P^2}{2}.
		\]
		Since $(\ell_\Lambda'(M))_+<2$ by
		\eqref{eq:slope-basic}, $E\le1$, $G(R)>0$ and $P^2<4$, we obtain
		\[
		\begin{aligned}
			\Big[
			(\ell_\Lambda'(M))_+
			\big(\frac{J_1(R)}P+D_0P^2\big)-2
			\Big]\frac{G(R)}{P^2}
			&<\big[2E-2+P^2-2G(R)\big]\frac{G(R)}{P^2}\\
			&\le G(R)-\frac{2G(R)^2}{P^2} =\frac{P^2}{8}
			-\frac{2}{P^2}\Big(G(R)-\frac{P^2}{4}\Big)^2
			 <\frac12,
		\end{aligned}
		\]
		Thus \eqref{eq:new-terminal-criterion} holds.
		Proposition~\ref{prop:new-terminal} gives
		$\ker_{H^1_{\rm rad}(\R^2)}L=\{0\}$, and
		Proposition~\ref{prop:full-spectral}~(iii) proves
		the conclusion.
	\end{proof}
	
	\begin{remark}
		The preceding corollary gives an analytic proof of nondegeneracy
		for ground states with $A(Q)\le2\pi$.
		Together with the continuation argument in the proof of
		Proposition~\ref{prop:uniqueness-index-one}, this gives a purely
		analytic proof that, for each fixed $\lambda$, ground states with
		$A(Q)\le2\pi$ are unique up to sign and translation.
		By the variational correspondence in Lemma~\ref{lem:full-variational},
		the extremals for \eqref{eq:tm-inequality} are therefore unique up to
		sign, translation and spatial dilation for every $0<\alpha\le2\pi$.
	\end{remark}
	
	\section{Verification of the nondegeneracy criterion}
	\label{ir:verification}\label{sec:full-first-three}
	
	Throughout this section, $Q$ is a positive radial solution of
	\eqref{eq:nds-pde} with Morse index one and $E<2$.
	We verify the sufficient condition for radial nondegeneracy in
	Proposition~\ref{prop:new-terminal} for every $0<\lambda<1$.
	The moment estimates give this condition directly when
	$\ell_\Lambda'(M)\le1$ or $P\ell_\Lambda(M)\le4$.
	For the remaining cases, the proof uses bounds relating the peak $M$,
	the parameter $\Lambda$ and the flux $P$. When $M<9$ or $\Lambda<81/25$,
	we verify \eqref{eq:new-terminal-criterion} directly by estimating two
	integrals of the normalized flux $p/P$. When $M\ge9$ and
	$\Lambda\ge81/25$, two fixed integral estimates give $\mathcal T<1/2$
	and hence \eqref{eq:new-terminal-criterion}.
	
	\subsection{Moment estimates and parameter bounds}
	\label{sec:terminal-moments-parameters}
	
	To estimate $J_1(R)/P+D_0P^2$ and $G(R)/P^2$ in
	\eqref{eq:new-terminal-criterion}, define, for $0<r<R$,
	\begin{equation}\label{eq-miu}
		\dd\mu(r)=\frac{2p(r)p'(r)}{P^2}\dd r.
	\end{equation}
	This is a probability measure, since $p'>0$, $p(0)=0$,
	$p(R)=P$ and
	$\int_0^R\dd\mu=[p(r)^2]_0^R/P^2=1$.
	
	We first compute the averages of $Q$ and $\ell_\Lambda(Q)$ with respect
	to $\mu$. We then use $\ell_\Lambda(s)>2s+1/s$ for $s>b$ to estimate
	the flux $P$, and an upper bound on $\ell_\Lambda'$ 
	to bound $\Cov_\mu(Q,\ell_\Lambda(Q))$ by a multiple of the variance
	$\mathbb E_\mu(Q^2)-(\mathbb E_\mu Q)^2$.
	\begin{lemma}\label{lem:terminal-moment-bounds}
		The following identities and bounds hold.
		\begin{enumerate}
			\item[(i)]
			\[
			\frac{J_1(R)}P+D_0P^2
			=P\mathbb E_\mu Q-d_0(\Lambda,P)P^2,\qquad
			1+\Cov_\mu(Q,\ell_\Lambda(Q))
			=\frac{4G(R)}{P^2}>0.
			\]
			
			\item[(ii)]
			\[
			P^2<2,\qquad
			\frac{J_1(R)}P+D_0P^2
			<2-(d_0(\Lambda,P)+1/4)P^2<2.
			\]
			
			\item[(iii)]
			\[
			\frac{4G(R)}{P^2}
			\le1+(2-M^{-2})
			\left[\mathbb E_\mu(Q^2)-(\mathbb E_\mu Q)^2\right].
			\]
		\end{enumerate}
	\end{lemma}
	\begin{proof}
		\emph{(i)}
		Since $b\le Q\le M$ and
		$pp'\ell_\Lambda(Q)=rp f'(Q)$ extends continuously to both endpoints,
		the expectations below are finite.
		Taking $r\uparrow R$ in the first equality of
		\eqref{eq:unconditional-flux-average} and using $k(R)=2/P$
		gives the first identity below. Integrating by parts with
		$Q'=-p/r$ gives the second.
		\begin{equation}\label{eq:terminal-means}
			\begin{aligned}
				&\mathbb E_\mu\ell_\Lambda(Q)
				=\frac2{P^2}\int_0^R\ell_\Lambda(Q)pp'\dd r
				=2k(R)=\frac4P,\\
				&\mathbb E_\mu Q
				=\frac1{P^2}\int_0^R Q(p^2)'\dd r
				=b-\frac1{P^2}\int_0^R Q'p^2\dd r
				=b+\frac{J_1(R)}{P^2}.
			\end{aligned}
		\end{equation}
		The second identity gives $J_1(R)/P=P(\mathbb E_\mu Q-b)$.
		Together with $d_0=b/P-D_0$ from
		\eqref{eq:exterior-loss-definitions}, this proves the first
		identity in {\normalfont(i)}.
		To prove the second, differentiate $pv=r^2f(Q)$ and use
		\eqref{eq:nds-phase-input} to obtain
		$(pv)'=2rf(Q)+r^2f'(Q)Q'=2p'-pp'\ell_\Lambda(Q)$.
		Since $pv$ vanishes at both endpoints, integration by parts,
		using $Q'=-p/r$ and $p'=pv/r$, gives
		\[
		\begin{aligned}
			\int_0^R Qpp'\ell_\Lambda(Q)\dd r
			&=2\int_0^R Qp'\dd r-\int_0^R Q(pv)'\dd r\\
			&=2bP-2\int_0^R Q'p\dd r+\int_0^R Q'pv\dd r
			=2bP+2I(R)-\frac{P^2}{2}.
		\end{aligned}
		\]
		By \eqref{eq:expectation-covariance-def},
		\eqref{eq:terminal-means} and $G(R)=I(R)-J_1(R)/P$, we conclude that
		\[
		\begin{aligned}
			1+\Cov_\mu(Q,\ell_\Lambda(Q))
			&=1+\frac2{P^2}\left(2bP+2I(R)-\frac{P^2}{2}\right)
			-\frac4P\left(b+\frac{J_1(R)}{P^2}\right)\\
			&=\frac4{P^2}\left(I(R)-\frac{J_1(R)}P\right)
			=\frac{4G(R)}{P^2}>0.
		\end{aligned}
		\]
		By \eqref{eq:core-integral-definitions},
		$G(R)=\int_0^R \frac{p(r)^2}{r}\bigl(1-p(r)/P\bigr)\dd r>0$,
		since $0<p(r)<P$ for $0<r<R$.
		
		\emph{(ii)}
		Recall that $\ell_\Lambda(s)=2s+\eta(s)$, where
		$\eta(s)=1/s+2s/(e^{s^2-\Lambda}-1)>1/s$ for $s>b$.
		By \eqref{eq:terminal-means} and H\"older's inequality
		$\mathbb E_\mu Q\,\mathbb E_\mu(1/Q)\ge(\mathbb E_\mu1)^2=1$,
		we obtain
		\[
		2=\frac P2\mathbb E_\mu\ell_\Lambda(Q)
		=P\mathbb E_\mu Q+\frac P2\mathbb E_\mu\eta(Q)
		>P\mathbb E_\mu Q+\frac P2\mathbb E_\mu(1/Q)
		\ge P\mathbb E_\mu Q+\frac{P}{2\mathbb E_\mu Q}.
		\]
		Thus $0<P\mathbb E_\mu Q<2$, and multiplication by
		$2P\mathbb E_\mu Q>0$ gives
		\[
		P^2<2(P\mathbb E_\mu Q)(2-P\mathbb E_\mu Q)
		=2-2(P\mathbb E_\mu Q-1)^2\le2.
		\]
		Moreover,
		$2-P\mathbb E_\mu Q>P/(2\mathbb E_\mu Q)=P^2/(2P\mathbb E_\mu Q)>P^2/4$.
		By the first identity in {\normalfont(i)} and $d_0\ge0$,
		\[
		\frac{J_1(R)}P+D_0P^2
		=P\mathbb E_\mu Q-d_0P^2
		<2-\frac{P^2}{4}-d_0P^2
		=2-(d_0+1/4)P^2<2.
		\]
		
		\emph{(iii)}
		By \eqref{eq:slope-basic},
		$\ell_\Lambda'(s)<2-s^{-2}\le2-M^{-2}$ for $b<s\le M$.
		Hence $s\mapsto\ell_\Lambda(s)-(2-M^{-2})s$ is decreasing.
		Since $Q(r)$ decreases, the function
		$\ell_\Lambda(Q(r))-(2-M^{-2})Q(r)$ increases for $0<r<R$.
		Lemma~\ref{lem:common-covariance} and
		\eqref{eq:expectation-covariance-def} therefore give
		\[
		0\ge\Cov_\mu(Q,\ell_\Lambda(Q)-(2-M^{-2})Q)
		=\Cov_\mu(Q,\ell_\Lambda(Q))
		-(2-M^{-2})\left[\mathbb E_\mu(Q^2)-(\mathbb E_\mu Q)^2\right].
		\]
		Combining this with the second identity in {\normalfont(i)}
		proves {\normalfont(iii)}.
	\end{proof}
	
	We now use the  estimates in Lemma~\ref{lem:terminal-moment-bounds}
	to verify the criterion \eqref{eq:new-terminal-criterion} for radial
	nondegeneracy in two cases. For $\ell_\Lambda'(M)\le1$, we estimate the
	first factor directly from the bound on $J_1(R)/P+D_0P^2$, and for
	$P\ell_\Lambda(M)\le4$, we estimate the second factor $G(R)/P^2$ using
	the covariance identity and the sign change of $\ell_\Lambda(s)-4/P$
	on $(b,M)$.
	
	\begin{lemma}\label{sp:sign-region}
		If $\ell_\Lambda'(M)\le1$ or $P\ell_\Lambda(M)\le4$,
		then \eqref{eq:new-terminal-criterion} holds.
	\end{lemma}
	\begin{proof}
		By Lemma~\ref{lem:terminal-moment-bounds} (i)--(ii),
		$G(R)>0$ and $0<J_1(R)/P+D_0P^2<2$.
		If $\ell_\Lambda'(M)\le1$, then $0\le(\ell_\Lambda'(M))_+\le1$, so
		\[
		(\ell_\Lambda'(M))_+
		\left(\frac{J_1(R)}P+D_0P^2\right)-2
		\le\frac{J_1(R)}P+D_0P^2-2<0.
		\]
		Multiplication by $G(R)/P^2>0$ proves
		\eqref{eq:new-terminal-criterion}.
		
		Suppose $P\ell_\Lambda(M)\le4$.
		By \eqref{eq:terminal-means},
		$\mathbb E_\mu[\ell_\Lambda(Q)-4/P]=0$.
		Since $\ell_\Lambda(s)\to+\infty$ as $s\downarrow b$,
		$\ell_\Lambda(Q(r))-4/P>0$ for $r$ sufficiently close to $R$.
		The zero mean $\mathbb E_\mu[\ell_\Lambda(Q)-4/P]=0$ and the positive density of $\mu$ therefore imply
		that $\ell_\Lambda(Q)-4/P$ also takes negative values.
		Strict convexity in \eqref{eq:nds-ell-convex}, together with
		$\ell_\Lambda(M)\le4/P$, now gives a unique $s_*\in(b,M)$ such that
		\[
		\ell_\Lambda(s)>4/P\quad\text{for }b<s<s_*,
		\qquad
		\ell_\Lambda(s)<4/P\quad\text{for }s_*<s<M.
		\]
		Using \eqref{eq:expectation-covariance-def},
		$\mathbb E_\mu\ell_\Lambda(Q)=4/P$ and the zero mean above,
		we obtain
		\[
		\Cov_\mu(Q,\ell_\Lambda(Q))
		=\mathbb E_\mu\bigl[Q(\ell_\Lambda(Q)-4/P)\bigr]
		=\mathbb E_\mu\bigl[(Q-s_*)(\ell_\Lambda(Q)-4/P)\bigr]<0.
		\]
		The product is negative whenever $Q\ne s_*$, and
		$Q=s_*$ holds at only one radius because $Q$ is strictly decreasing.
		Thus Lemma~\ref{lem:terminal-moment-bounds} (i) gives
		$0<G(R)/P^2<1/4$.
		By \eqref{eq:slope-basic}, $(\ell_\Lambda'(M))_+<2$.
		Using Lemma~\ref{lem:terminal-moment-bounds} (ii)
		and the preceding bound for $G(R)/P^2$, we obtain
		\[
		\left[(\ell_\Lambda'(M))_+
		\left(\frac{J_1(R)}P+D_0P^2\right)-2\right]
		\frac{G(R)}{P^2}
		<2\frac{G(R)}{P^2}<\frac12.
		\]
		This proves \eqref{eq:new-terminal-criterion}.
	\end{proof}
	
	By Lemma~\ref{sp:sign-region}, \eqref{eq:new-terminal-criterion}
	holds whenever  
	$\ell_\Lambda'(M)\le1$ or $P\ell_\Lambda(M)\le4$.
	The remaining case therefore satisfies
	\begin{equation}\label{eq:remaining-assumptions}
		\ell_\Lambda'(M)>1,\qquad P\ell_\Lambda(M)>4,\qquad M>1.
	\end{equation}
	The last inequality follows from \eqref{eq:slope-basic}, since
	$1<\ell_\Lambda'(M)<2-M^{-2}$.

	To verify \eqref{eq:new-terminal-criterion} under
	\eqref{eq:remaining-assumptions}, we first need bounds on $\Lambda$
	and $P$ in terms of the peak $M$. For $\Lambda$, we estimate
	$\lambda M^2=M^2e^{-\Lambda}$ by comparing bounds for $\log R+b/P$
	from the regions $r<R$ and $r>R$, and for $P$, we use $P>2/k_0$
	together with an upper bound on $k_0=\ell_\Lambda(M)/2$.
	\begin{lemma}\label{lem:parameter-bounds}
		Suppose that $\ell_\Lambda'(M)>1$ and $P\ell_\Lambda(M)>4$. Then
		\begin{equation}\label{eq:coarse-correlated-bound}
			\frac1{200}<\lambda M^2<16(1-\lambda),\qquad
			M<k_0<M+\frac1M,\qquad
			M^2-\Lambda>\log(1+2M^2),
		\end{equation}
		where $k_0=\ell_\Lambda(M)/2$.
	\end{lemma}
	
	\begin{proof}
		\medskip
		\Needspace{3\baselineskip}\noindent\emph{Step 1. Bounds for $M^2-\Lambda$ and $k_0$.}
		
		Since $M>b=\sqrt{\Lambda}$, we have $1-e^{\Lambda-M^2}>0$.
		Using $\ell_\Lambda'(M)>1$ and
		\eqref{v5:eq:certificate-ell}, we obtain
		\[
		\begin{aligned}
			0<(1-e^{\Lambda-M^2})\ell_\Lambda'(M)
			=2-\frac{1-e^{\Lambda-M^2}}{M^2}
			-\frac{4M^2}{e^{M^2-\Lambda}-1}
			<2-\frac{4M^2}{e^{M^2-\Lambda}-1}.
		\end{aligned}
		\]
		Thus $e^{M^2-\Lambda}>1+2M^2$, and taking logarithms yields
		\begin{equation}\label{eq-11}
			M^2-\Lambda>\log(1+2M^2).
		\end{equation}
		Next, the definition $k_0=\ell_\Lambda(M)/2$, \eqref{eq-11} and
		\eqref{v5:eq:certificate-ell} yield
		\begin{equation}\label{eq-3322}
			\begin{aligned}
				M<k_0
				=\frac{1}{2M}+\frac{M}{1-e^{\Lambda-M^2}}
				=M+\frac{1}{2M}+\frac{M}{e^{M^2-\Lambda}-1}<M+\frac{1}{M}.
			\end{aligned}
		\end{equation}
		
		\medskip
		\Needspace{3\baselineskip}\noindent\emph{Step 2. An upper bound for $\lambda M^2$.}
		
		We first obtain a lower bound for $\log R+b/P$.
		Let $\gamma:=\lim_{n\to\infty}
		\Big(\sum_{j=1}^{n}\frac1j-\log n\Big)$ be Euler's constant,
		and let $K_0$ denote the modified Bessel function of the second kind
		of order zero, given by
		\begin{equation}\label{integral-formula}
			K_0(x)=\int_0^\infty e^{-x\cosh t}\dd t,\qquad x>0.
		\end{equation}
		The integral representation \eqref{integral-formula} and its
		derivative give exponential decay of $K_0$ and $K_0'$ as
		$x\to\infty$. The function $K_0$ satisfies the modified Bessel equation of order zero.
		Together with its small-argument expansion in
		\cite[Appendix~A]{Seto1974}, this gives
		\begin{equation}\label{eq:bessel-K0-properties}
			K_0''(x)+\frac{K_0'(x)}x=K_0(x),\qquad
			K_0(x)-\log(2/x)\longrightarrow-\gamma
			\quad\text{as }x\to0^+.
		\end{equation}
		We differentiate \eqref{integral-formula} with respect to $x$
		and obtain
		$-K_0'(x)=\int_0^\infty \cosh t\,e^{-x\cosh t}\dd t$.
		We then set $u=\sinh t$, so that
		$\dd u=\cosh t\,\dd t$ and $\cosh t=\sqrt{1+u^2}$.
		Thus
		\begin{equation}\label{eq:bessel-derivative-bound}
			0<-xK_0'(x)
			=x\int_0^\infty e^{-x\sqrt{1+u^2}}\dd u
			<x\int_0^\infty e^{-xu}\dd u=1,\qquad x>0.
		\end{equation}
		Here the strict inequality follows from $\sqrt{1+u^2}>u$,
		and the last equality uses
		$\int_0^\infty e^{-xu}\dd u=1/x$.
		By \eqref{eq:bessel-derivative-bound},
		\[[K_0(x)-\log(2/x)]'=(1+xK_0'(x))/x>0\qquad\text{for}\ \ x>0,\]
		so $K_0(x)-\log(2/x)$ is strictly increasing.
		The limit in \eqref{eq:bessel-K0-properties} then gives
		\begin{equation}\label{eq:K0-global-lower-bound}
			K_0(x)>\log(2/x)-\gamma,\qquad x>0.
		\end{equation}
		For $r\ge R$, define $\phi(r):=K_0(\sqrt{1-\lambda}\,r)$.
		The equation for $K_0$ in \eqref{eq:bessel-K0-properties} gives
		$(r\phi')'=(1-\lambda)r\phi$.
		Since $(rQ')'=-rf(Q)$ and $f(Q)=\lambda Qe^{Q^2}-Q$, we have
		\begin{equation}\label{preceding-identity}
			\big[r(\phi Q'-Q\phi')\big]'
			=\phi(rQ')'-Q(r\phi')'
			=-\lambda r\phi Q(e^{Q^2}-1).
		\end{equation}
		The functions $Q,Q',\phi,\phi'$ decay exponentially, so
		$r(\phi Q'-Q\phi')\to0$ as $r\to+\infty$.
		We integrate \eqref{preceding-identity} from $R$ to infinity and use
		$Q(R)=b$ and $RQ'(R)=-P$ to obtain
		\[
		-P\phi(R)-bR\phi'(R)
		=\lambda\int_R^\infty r\phi Q(e^{Q^2}-1)\dd r>0.
		\]
		The integral is positive because $\phi,Q>0$ and $\lambda>0$.
		By \eqref{eq:bessel-derivative-bound} with
		$x=\sqrt{1-\lambda}\,R$, we have $0<-R\phi'(R)<1$.
		Hence $P\phi(R)<-bR\phi'(R)<b$, so
		$b/P>\phi(R)=K_0(\sqrt{1-\lambda}\,R)$.
		We add $\log R$ to both sides and use
		\eqref{eq:K0-global-lower-bound} to obtain
		\begin{equation}\label{rb:Bessel-phase}
			\log R+\frac bP
			>\log2-\gamma-\frac12\log(1-\lambda)
			>\log2-\frac{29}{50}
			-\frac12\log(1-e^{-\Lambda}).
		\end{equation}
		The last inequality uses $\lambda=e^{-\Lambda}$ and
		$\gamma<29/50$ from Lemma~\ref{lem:euler-constant}.
		
		We next estimate $\log R+b/P$ from above.
		Recall that $k(0)=k_0=\ell_\Lambda(M)/2$.
		Since $p(R)=P$ and $v(R)=0$, the definition of $k$ in \eqref{eq:nds-phase-coefficients} and $P\ell_\Lambda(M)>4$ give
		\begin{equation}\label{eq:parameter-endpoint-flux}
			k(R)=\frac2P<\frac{\ell_\Lambda(M)}2=k_0.
		\end{equation}
		By Lemma~\ref{ir:phase-shape}, $k$ has no interior local maximum.
		Since $k$ is continuous on $[0,R]$, with $k(0)=k_0$ and $k(R)<k_0$,
		we have $k(r)\le k_0$ for all $r\in[0,R]$.
		Using $p(t)/t=-Q'(t)$, we therefore obtain
		\[
		\int_0^r\frac{k(t)p(t)}t\dd t
		\le k_0\int_0^r(-Q'(t))\dd t
		=k_0\big(M-Q(r)\big),\qquad 0\le r\le R.
		\]
		Substituting this estimate into \eqref{eq:radius} at $r=R$
		and setting $s=Q(t)$, with $\dd s=-p(t)\dd t/t$, we obtain
		\begin{equation}\label{eq:parameter-radius-upper}
			R^2
			\le\frac4{f(M)}\int_b^M e^{k_0(M-s)}\dd s
			=\frac{4(e^{k_0(M-b)}-1)}{k_0f(M)}
			<\frac{4e^{k_0(M-b)}}{k_0f(M)}.
		\end{equation}
		Moreover, \eqref{eq:parameter-endpoint-flux} gives $b/P<bk_0/2$.
		We take logarithms in \eqref{eq:parameter-radius-upper}
		and use $b/P<bk_0/2$ to obtain
		\begin{equation}\label{eq:parameter-core-phase-upper}
			\log R+\frac bP
			<\log2-\frac12\log(k_0f(M))+\frac{k_0M}{2}.
		\end{equation}
		
		We next prove that $\lambda M^2<16(1-\lambda)$.
		By \eqref{rb:Bessel-phase} and
		\eqref{eq:parameter-core-phase-upper}, we obtain
		\begin{equation}\label{eq:log-correlated-bound}
			\log\frac{k_0f(M)}{1-\lambda}<k_0M+2\gamma.
		\end{equation}
		Finally, by \eqref{eq:nds-kq-center} and
		\eqref{v5:eq:certificate-ell}, together with
		$f(M)=M(e^{M^2-\Lambda}-1)$, we obtain
		\begin{equation}\label{eq:k0-fM-lower}
			k_0f(M)
			=\lambda e^{M^2}
			\Big(M^2+\frac{1-e^{\Lambda-M^2}}2\Big)
			>\lambda M^2e^{M^2}.
		\end{equation}
		By this, \eqref{eq-3322}, \eqref{eq:log-correlated-bound}, we obtain
		\[
		\log\frac{\lambda M^2}{1-\lambda}
		<k_0M-M^2+2\gamma
		<1+2\gamma<\frac52,
		\]
		where we used Step~1 and
		$\gamma<29/50<7/12$ from
		Lemma~\ref{lem:euler-constant}.
		Thus $\lambda M^2/(1-\lambda)<e^{5/2}<16$,
		so $\lambda M^2<16(1-\lambda)$.

		\medskip
		\Needspace{3\baselineskip}\noindent\emph{Step 3. A lower bound for $\lambda M^2$.}
		
		We prove that $\lambda M^2>e^{-5}$.
		If $\Lambda<5$, then $M>1$ gives
		$\lambda M^2=e^{-\Lambda}M^2>e^{-5}$.
		We now assume $\Lambda\ge5$ and first use the energy bound $E<2$
		to estimate $\log R+b/P$ from below.
		
		By 
		\eqref{eq:shared-exterior-energy}, \eqref{eq:common-interface-flux}, $\Lambda\ge5$, $E<2$,$E=I(R)+E_{\rm out}$ by
		\eqref{eq:full-radial-energy}, and $b=\sqrt{\Lambda}$, we have
		\begin{equation}\label{eq:parameter-flux-energy-bounds}
			\begin{gathered}
				\frac Pb<\frac4{2\Lambda+1}\le\frac4{11},
				\qquad
				P^2<\frac{16\Lambda}{(2\Lambda+1)^2}
				<\frac4\Lambda,\qquad
				I(R)+bP-\frac{P^2}{2}\le E<2.
			\end{gathered}
		\end{equation}
		For $0<r<R$, we have $Q(r)>b$ and
		$v(r)>0$ by \eqref{eq:nds-v-sign}.
		Since $\ell_\Lambda(s)>0$ for $s>b$,
		\eqref{eq:unconditional-flux-average} gives
		$k(r)>0$ for $0<r<R$.
		Hence $0<v(r)=2-p(r)k(r)<2$ for $0<r<R$.
		By $p'=pv/r$, for $0<r<R$, we have
		\begin{equation}\label{eq-12}
			\begin{aligned}
				\frac p r\left(1-\frac v2\right)
				&=\frac p r-\frac{p'}2,\qquad
				\frac{p^2}r\big(1-\frac v2\big)
				=\frac{p^2}r-\frac{(p^2)'}4.
			\end{aligned}
		\end{equation}
		Integrating \eqref{eq-12} over $(0,R)$ and using $Q'=-p/r$,
		$p(0)=0$ and the definition of $I$ in
		\eqref{eq:core-integral-definitions} gives the first two identities.
		For the third, use $kp=2-v$ and take logarithms in
		\eqref{eq:nds-radius-over-flux} at $r=R$.
		\begin{equation}\label{eq:parameter-weighted-identities}
			\begin{aligned}
				&\int_0^R\frac{p(r)}r
				\big(1-\frac{v(r)}2\big)\dd r
				=-\int_0^R Q'(r)\dd r-\frac P2
				=M-b-\frac P2,\\
				&\int_0^R\frac{p(r)^2}r
				\big(1-\frac{v(r)}2\big)\dd r
				=I(R)-\frac14\bigl[p(r)^2\bigr]_0^R
				=I(R)-\frac{P^2}4,\\
				&\int_0^R\frac{1-v(r)/2}r\dd r
				=\frac12\int_0^R\frac{k(r)p(r)}r\dd r
				=\log R-\frac12\log\frac{2P}{f(M)}.
			\end{aligned}
		\end{equation}
		By \eqref{eq:parameter-flux-energy-bounds}, $P<b$, so
		$bP-P^2/4>0$.
		Using the identities in
		\eqref{eq:parameter-weighted-identities},
		we apply H\"older's inequality and use
		$I(R)+bP-P^2/2\le E<2$ from the third estimate in
		\eqref{eq:parameter-flux-energy-bounds} to obtain
		\begin{equation}\label{eq:parameter-energy-comparison}
			\begin{aligned}
				M^2
				&=\Big[
				\int_0^R\frac{p(r)}r
				\big(1-\frac{v(r)}2\big)\dd r+b+\frac P2
				\Big]^2\\
				&\le\Big[
				\sqrt{I(R)-\frac{P^2}4}
				\Big(\int_0^R\frac{1-v(r)/2}r\dd r\Big)^{1/2}
				+\sqrt{bP-\frac{P^2}4}\,
				\frac{b+P/2}{\sqrt{bP-P^2/4}}
				\Big]^2\\
				&\le
				\big(I(R)+bP-\frac{P^2}{2}\big)
				\Big[
				\int_0^R\frac{1-v(r)/2}r\dd r
				+\frac{(b+P/2)^2}{bP-P^2/4}
				\Big]\\
				&<2\Big[
				\int_0^R\frac{1-v(r)/2}r\dd r
				+\frac{(b+P/2)^2}{bP-P^2/4}
				\Big].
			\end{aligned}
		\end{equation}
		By \eqref{eq:parameter-flux-energy-bounds}, $0<P/b<4/11$, so
		\[
		\frac bP-\frac{(b+P/2)^2}{bP-P^2/4}
		=-\frac{5+P/b}{4-P/b}
		>-\frac{59}{40}.
		\]
		Also, \eqref{eq:parameter-endpoint-flux} and
		Step~1 give
		$MP>2M/k_0>2M^2/(M^2+1)>1$ since $M>1$.
		Hence $\log(2MP)>0$.
		Moreover, $M>b=\sqrt{\Lambda}$ gives
		$0<e^{\Lambda-M^2}<1$.
		By \eqref{eq:parameter-energy-comparison} and the third identity
		in \eqref{eq:parameter-weighted-identities}, we obtain
		\begin{equation}\label{rb:phase-lower}
			\begin{aligned}
				\log R+\frac bP
				&>\frac12\log\frac{2P}{f(M)}
				+\frac{M^2}{2}-\frac{59}{40}\\
				&=-\frac12\log(\lambda M^2)
				+\frac12\log(2MP)
				-\frac12\log(1-e^{\Lambda-M^2})
				-\frac{59}{40}\\
				&>-\frac12\log(\lambda M^2)-\frac{59}{40}.
			\end{aligned}
		\end{equation}
		The equality uses
		$f(M)=Me^{M^2-\Lambda}(1-e^{\Lambda-M^2})$
		and $\lambda=e^{-\Lambda}$.
		
		We now estimate $\log R+b/P$ from above.
		By \eqref{eq:parameter-flux-energy-bounds} and $\Lambda\ge5$,
		we have $\Lambda-P^2>\Lambda-4/\Lambda>4$.
		Thus,
		\begin{equation}\label{eq-8nn}
			-\log(1-e^{P^2-\Lambda})
			<-\log(1-e^{-4})
			\le\frac{e^{-4}}{1-e^{-4}}
			=\frac1{e^4-1}
			<\frac1{20}.
		\end{equation}
		By Lemma~\ref{lem:exterior-geometry}, both $p/Q$ and
		$\log r+Q/p$ are strictly increasing on $(R,\infty)$,
		and $p(r)/Q(r)\to\infty$ as $r\to\infty$.
		Since $p(R)/Q(R)=P/b<1$, there is a unique $r_1>R$
		such that $p(r_1)=Q(r_1)$.
		By \eqref{eq:nds-phase-input}, $p'=rf(Q)<0$ on $(R,\infty)$,
		so $Q(r_1)=p(r_1)<P$.
		Using \eqref{eq:exterior-flux-energy} at $r=r_1$, we obtain
		\[
		1=\frac{p(r_1)}{Q(r_1)}
		>r_1\sqrt{1-e^{Q(r_1)^2-\Lambda}}
		>r_1\sqrt{1-e^{P^2-\Lambda}}.
		\]
		Hence $\log r_1<-\frac12\log(1-e^{P^2-\Lambda})$.
		Since $r\mapsto\log r+Q(r)/p(r)$ is strictly increasing and
		$p(r_1)=Q(r_1)$, the preceding bound on $\log r_1$ and
		\eqref{eq-8nn} give
		\begin{equation}\label{rb:phase-upper}
			\log R+\frac bP
			<\log r_1+1
			<1-\frac12\log(1-e^{P^2-\Lambda})
			<\frac{41}{40}.
		\end{equation}
		
		Finally, \eqref{rb:phase-lower} and \eqref{rb:phase-upper} give
		$
		-\frac12\log(\lambda M^2)
		<\frac52.
		$
		Hence $\lambda M^2>e^{-5}>1/200$.
	\end{proof}
	
	\subsection{Integral bounds and the terminal inequality}
	\label{sec:remaining-integrals}
	
	Under the remaining assumptions \eqref{eq:remaining-assumptions},
	we verify the condition in Proposition~\ref{prop:new-terminal}.
	For $M<9$ or $\Lambda<81/25$, comparison bounds for $p/P$ reduce
	\eqref{eq:new-terminal-criterion} to the maximum of a quadratic
	polynomial on an explicit interval. For $M\ge9$ and $\Lambda\ge81/25$,
	we use the flux $P$ and the variance of $Q$ to estimate $\mathcal T$.
	
	\begin{lemma}\label{lem:terminal-bound}
		If $\ell_\Lambda'(M)>1$ and $P\ell_\Lambda(M)>4$, then
		\eqref{eq:new-terminal-criterion} holds.
	\end{lemma}
	
	\begin{proof}
		We consider two cases.
		
		\medskip
		\Needspace{3\baselineskip}\noindent\emph{Case (i). $M<9$ or $\Lambda<81/25$.}
		
		Write $K=\ell_\Lambda'(M)>1$ and $z=G(R)/P$.
		Then the identity $G(R)=I(R)-J_1(R)/P$ in
		\eqref{eq:core-integral-definitions} gives
		$J_1(R)/P^2=I(R)/P-z$.
		Also, $D_0P=b-d_0P$ by \eqref{eq:exterior-loss-definitions}.
		Writing $G(R)/P^2=z/P$ and substituting these two identities,
		we obtain
		\begin{equation}\label{eq:finite-terminal-identity}
			\begin{aligned}
				\left[K\left(\frac{J_1(R)}P+D_0P^2\right)-2\right]
				\frac{G(R)}{P^2}
				&=z\left[K\left(\frac{J_1(R)}{P^2}+D_0P\right)
				-\frac2P\right]\\
				&=z\left[K\left(b+\frac{I(R)}P-d_0P\right)
				-\frac2P\right]-Kz^2.
			\end{aligned}
		\end{equation}
		We bound $I(R)/P$ and $G(R)/P$ by comparing the normalized flux
		$p(r)/P$ with two explicit functions of $Q(r)$.
		
		\medskip
		\Needspace{3\baselineskip}\noindent\emph{Step 1. An upper bound for the normalized flux $p(r)/P$.}
		By \eqref{eq:nds-ell-convex}, $\ell_\Lambda'$ is nondecreasing on
		$(b,\infty)$. Since $b<Q(r)\le M$ for $0<r<R$, we have
		$\ell_\Lambda'(Q(r))\le\ell_\Lambda'(M)=K$. Thus \eqref{eq di} and
		\eqref{eq:core-integral-definitions} give $I_\ell(r)\le KJ_1(r)$
		for $0<r<R$. Since $v>0$ by \eqref{eq:nds-v-sign} and
		$3vJ_1<p^3$ by \eqref{eq:new-prefix-moment}, we use \eqref{eq18}
		and then integrate from $0$ to $r$, with $k(0)=k_0$ by
		\eqref{eq:nds-kq-center} and $p(t)/t=-Q'(t)$ by
		\eqref{eq:nds-phase-input}, to obtain
		\begin{equation}\label{eq:finite-k-lower}
			k'=-\frac{vI_\ell}{rp^2}
			\ge-\frac{KvJ_1}{rp^2}\ge-\frac{Kp}{3r},
			\qquad
			k(r)-k_0\ge-\frac K3\int_0^r\frac{p(t)}t\dd t
			=-\frac K3\bigl(M-Q(r)\bigr).
		\end{equation}
		For $b\le s\le M$, define
		\[
		h(s)=\frac{2f(s)}{f(M)}
		\exp\!\left(k_0(M-s)-\frac K6(M-s)^2\right),
		\qquad L_h(s)=\int_s^M h(t)\dd t.
		\]
		By \eqref{eq:phase} and the definition of $h$, for $0<r<R$ we have
		\[
		\log\frac{v(r)}{h(Q(r))}
		=\int_0^r\frac{k(t)p(t)}t\dd t
		-k_0(M-Q(r))+\frac K6(M-Q(r))^2.
		\]
		Differentiating in $r$ and using $p(r)/r=-Q'(r)>0$ and
		\eqref{eq:finite-k-lower}, we obtain
		\begin{equation}\label{eq:finite-density-ratio}
			\begin{aligned}
				\frac{\dd}{\dd r}\log\frac{v(r)}{h(Q(r))}
				&=k(r)\frac{p(r)}r
				+\left[-k_0+\frac K3(M-Q(r))\right](-Q'(r))\\
				&=(-Q'(r))\left[k(r)-k_0+\frac K3(M-Q(r))\right]\ge0.
			\end{aligned}
		\end{equation}
		Since $v(r)\to2$ as $r\downarrow0$ by \eqref{eq:nds-phase-center}, $Q(r)\to M$ as $r\downarrow0$,
		and $h(M)=2$, we have $\lim_{r\downarrow0}v(r)/h(Q(r))=1$.
		Thus \eqref{eq:finite-density-ratio} gives $v(r)\ge h(Q(r))$
		for $0<r<R$.
		
		For $0<t<r<R$, \eqref{eq:finite-density-ratio} gives
		$v(t)\le[v(r)/h(Q(r))]h(Q(t))$. Integrating against $-Q'(t)$
		and using $p'=v(-Q')$, $p(0)=0$, and $s=Q(t)$, we obtain
		\[
		\frac{p(r)}{L_h(Q(r))}
		=\frac{\displaystyle\int_0^r v(t)(-Q'(t))\dd t}
		{\displaystyle\int_0^r h(Q(t))(-Q'(t))\dd t}
		\le\frac{v(r)}{h(Q(r))}.
		\]
		Since $L_h'=-h$, differentiating the quotient gives
		\begin{equation}\label{eq:finite-flux-quotient-derivative}
			\left(\frac{p(r)}{L_h(Q(r))}\right)'
			=\frac{h(Q(r))(-Q'(r))}{L_h(Q(r))}
			\left[\frac{v(r)}{h(Q(r))}
			-\frac{p(r)}{L_h(Q(r))}\right]\ge0.
		\end{equation}
		Thus $p(t)/L_h(Q(t))\le p(r)/L_h(Q(r))$ for $0<t\le r<R$.
		Rearranging and extending to $t=0$ and $r=R$ by continuity gives
		\begin{equation}\label{eq:finite-prefix-ratio}
			\frac{p(t)}{p(r)}
			\le\frac{L_h(Q(t))}{L_h(Q(r))},
			\qquad 0\le t\le r\le R,\quad r>0.
		\end{equation}
		Since $v(t)\ge h(Q(t))$ and $Q(R)=b$, we also have
		\[
		P=\int_0^R v(t)(-Q'(t))\dd t
		\ge\int_0^R h(Q(t))(-Q'(t))\dd t
		=\int_b^M h(s)\dd s=L_h(b).
		\]
		Combining this with $P>2/k_0$ from \eqref{eq:parameter-endpoint-flux},
		we obtain
		\begin{equation}\label{eq:finite-flux-lower}
			P\ge P_-:=\max\{L_h(b),2/k_0\}.
		\end{equation}
		Taking the right endpoint to be $R$ in \eqref{eq:finite-prefix-ratio}
		gives $p(r)/P\le L_h(Q(r))/L_h(b)$ for $0\le r\le R$.
		
		\medskip
		\Needspace{3\baselineskip}\noindent\emph{Step 2. A lower bound for the normalized flux $p(r)/P$.}
		By \eqref{v5:eq:certificate-ell}
		and \eqref{eq:nds-ell-convex}, $\ell_\Lambda'$ is strictly increasing
		on $(b,M]$, with $\ell_\Lambda'(s)\to-\infty$ as $s\downarrow b$
		and $\ell_\Lambda'(M)=K>1$. Hence there is a unique $s_*\in(b,M)$
		such that $\ell_\Lambda'(s_*)=0$. 
		
		Suppose first that $0<r<R$ and $Q(r)\ge s_*$.
		Since $Q(t)\ge Q(r)\ge s_*$ for $0\le t\le r$, we have
		$\ell_\Lambda'(Q(t))\ge0$ and may use the upper bound for $p(t)/p(r)$
		in \eqref{eq:finite-prefix-ratio}. Substituting \eqref{eq di} into
		\eqref{eq18}, using $p(t)/t=-Q'(t)$, and setting $s=Q(t)$, we obtain
		\begin{equation}\label{eq:finite-phase-upper}
			\begin{aligned}
				2k(r)
				=\ell_\Lambda(Q(r))+\frac{I_\ell(r)}{p(r)^2}
				&=\ell_\Lambda(Q(r))+\int_0^r \ell_\Lambda'(Q(t))
				\left(\frac{p(t)}{p(r)}\right)^2(-Q'(t))\dd t\\
				&\le \ell_\Lambda(Q(r))+\frac{1}{L_h(Q(r))^2}
				\int_{Q(r)}^M\ell_\Lambda'(s)L_h(s)^2\dd s\\
				&=\frac{2}{L_h(Q(r))^2}\int_{Q(r)}^M
				\ell_\Lambda(s)L_h(s)h(s)\dd s=:2C(Q(r)).
			\end{aligned}
		\end{equation}
		The last equality follows by integration by parts, using $L_h(M)=0$
		and $(L_h^2)'=-2L_hh$. For $s_*\le s\le t<M$, we have
		$0\le\ell_\Lambda'(t)\le \ell_\Lambda'(M)= K$ and $L_h(t)\le L_h(s)$. Thus the last
		two lines of \eqref{eq:finite-phase-upper} give
		\[
		0\le 2C(s)-\ell_\Lambda(s)
		=\frac{1}{L_h(s)^2}\int_s^M\ell_\Lambda'(t)L_h(t)^2\dd t
		\le K(M-s).
		\]
		It follows that $C$ extends continuously to
		$C(M)=\ell_\Lambda(M)/2=k_0$. The last line of \eqref{eq:finite-phase-upper} gives
		$
		C(s)L_h(s)^2=\int_s^M\ell_\Lambda(t)L_h(t)h(t)\dd t.
		$
		Differentiating this  and using $L_h'=-h$,
		we obtain
		\[
		C'(s)L_h(s)^2-2C(s)L_h(s)h(s)
		=-\ell_\Lambda(s)L_h(s)h(s).
		\]
		Since $L_h(s)>0$ and $2C(s)\ge\ell_\Lambda(s)$, it follows that
		\begin{equation}\label{eq:finite-C-monotonicity}
			C'(s)=\frac{h(s)}{L_h(s)}
			\bigl[2C(s)-\ell_\Lambda(s)\bigr]\ge0,
			\qquad s_*<s<M.
		\end{equation}
		On the remaining radial interval, where $b\le Q(r)\le s_*$,
		$k$ attains its maximum at an endpoint by Lemma~\ref{ir:phase-shape}.
		At the radius where $Q(r)=s_*$, \eqref{eq:finite-phase-upper} gives
		$k(r)\le C(s_*)$. At $R$, \eqref{eq:parameter-endpoint-flux} and
		\eqref{eq:finite-flux-lower} give $k(R)=2/P\le2/P_-$.
		We therefore extend $C$ to $[b,s_*)$ and obtain
		\begin{equation}\label{eq:finite-k-upper}
			C(s)=\max\{C(s_*),2/P_-\},\quad b\le s<s_*,
			\qquad k(r)\le C(Q(r)),\quad0\le r\le R.
		\end{equation}
		
		For $b\le s\le M$, define
		\[
		H(s)=\frac{2f(s)}{f(M)}
		\exp\!\left(\int_s^M C(t)\dd t\right),
		\qquad L_H(s)=\int_s^M H(t)\dd t.
		\]
		By \eqref{eq:phase} and the definition of $H$, using
		$p(t)/t=-Q'(t)$, we obtain
		\[
		\log\frac{v(r)}{H(Q(r))}
		=\int_0^r k(t)(-Q'(t))\dd t-\int_{Q(r)}^M C(s)\dd s
		=\int_0^r [k(t)-C(Q(t))](-Q'(t))\dd t\le0,
		\]
		where we have used \eqref{eq:finite-k-upper} and $-Q'(t)>0$.
		Hence $v(r)\le H(Q(r))$, and $v(r)/H(Q(r))$ is nonincreasing
		on $(0,R)$ since the integrand is nonpositive.
		Using $p'=v(-Q')$, we obtain
		\begin{equation}\label{eq:finite-flux-upper}
			P=\int_0^R v(r)(-Q'(r))\dd r
			\le\int_0^R H(Q(r))(-Q'(r))\dd r
			=\int_b^M H(s)\dd s=L_H(b).
		\end{equation}
		For $0<t<r<R$, the monotonicity just proved gives
		$v(t)/H(Q(t))\ge v(r)/H(Q(r))$. So we have
		\[
		\frac{p(r)}{L_H(Q(r))}
		=\frac{\displaystyle\int_0^r v(t)(-Q'(t))\dd t}
		{\displaystyle\int_0^r H(Q(t))(-Q'(t))\dd t}
		\ge\frac{v(r)}{H(Q(r))}.
		\]
		Using the quotient rule as in \eqref{eq:finite-flux-quotient-derivative},
		with $H$ in place of $h$, we therefore obtain
		$(p(r)/L_H(Q(r)))'\le0$. Hence
		$p(r)/L_H(Q(r))\ge p(R)/L_H(Q(R))=P/L_H(b)$ for $0<r\le R$.
		Combining this lower bound with $p(r)/P\le L_h(Q(r))/L_h(b)$
		from \eqref{eq:finite-prefix-ratio} with endpoints $r$ and $R$, we obtain
		\begin{equation}\label{eq:finite-flux-comparison}
			F_H(Q(r))\le\frac{p(r)}P\le F_h(Q(r)),
			\qquad
			F_j(s)=\frac{L_j(s)}{L_j(b)},
			\quad  b\le s\le M,\ j=h,H .
		\end{equation}

		\medskip
		\Needspace{3\baselineskip}\noindent\emph{Step 3. Moment bounds and verification of \eqref{eq:new-terminal-criterion}.}
		By \eqref{rb:Bessel-phase} and the bound
		$R^2\le 4(e^{k_0(M-b)}-1)/(k_0f(M))$ in
		\eqref{eq:parameter-radius-upper}, we have
		$$\frac bP>\frac12\log\frac{4}{(1-e^{-\Lambda})R^2}-\frac{29}{50}
		\ge\frac12\log\frac{k_0f(M)}
		{(1-e^{-\Lambda})(e^{k_0(M-b)}-1)}-\frac{29}{50}.$$
		By this, the bound $P^2<2$ in
		Lemma~\ref{lem:terminal-moment-bounds}~(ii), and $P\le L_H(b)$
		from \eqref{eq:finite-flux-upper}, we obtain
		\begin{equation}\label{eq:finite-flux-endpoints}
			\frac1P\ge\frac1{P_+}:=
			\max\left\{
			\frac1{\sqrt2},\,
			\frac1{L_H(b)},\,
			\frac1b\left[
			\frac12\log
			\frac{k_0f(M)}{(1-e^{-\Lambda})(e^{k_0(M-b)}-1)}
			-\frac{29}{50}\right]
			\right\}.
		\end{equation}
		Thus $P\le P_+$.
		Since $d_0(\Lambda,P)$ is nonnegative by \eqref{new:d-formula}
		and nonincreasing in $P$ by Lemma~\ref{new:d-monotonicity},
		\eqref{eq:finite-flux-lower} and \eqref{eq:finite-flux-endpoints} give
		$d_0(\Lambda,P)P\ge d_0(\Lambda,P_+)P_-$.
		Define the two explicit integrals
		\begin{equation}\label{eq:finite-comparison-data}
			m_-=\int_b^M(1-F_h(s))\dd s,\qquad
			B_+=\int_b^M\max_{F_H(s)\le t\le F_h(s)}t(1-t)\dd s.
		\end{equation}
		Using $p/r=-Q'$ in \eqref{eq:core-integral-definitions}, we apply
		\eqref{eq:finite-flux-comparison} and set $s=Q(r)$ to obtain
		\begin{equation}\label{eq:finite-moment-bounds}
			\begin{aligned}
				&\frac{I(R)}P
				=\int_0^R\frac{p(r)}P(-Q'(r))\dd r
				\le\int_b^M F_h(s)\dd s=M-b-m_-,\\
				&0\le z=\frac{G(R)}P
				=\int_0^R\frac{p(r)}P
				\left(1-\frac{p(r)}P\right)(-Q'(r))\dd r
				\le B_+.
			\end{aligned}
		\end{equation}
		Using \eqref{eq:finite-moment-bounds}, \eqref{eq:finite-flux-endpoints},
		and $d_0(\Lambda,P)P\ge d_0(\Lambda,P_+)P_-$ in
		\eqref{eq:finite-terminal-identity}, we obtain
		\begin{equation}\label{eq:finite-terminal-quadratic}
			\left[K\left(\frac{J_1(R)}P+D_0P^2\right)-2\right]
			\frac{G(R)}{P^2}
			\le\max_{0\le t\le B_+}
			\left\{t\left[K\bigl(M-m_--d_0(\Lambda,P_+)P_-\bigr)
			-\frac2{P_+}\right]-Kt^2\right\}.
		\end{equation}
		By Lemma~\ref{lem:verified-integral-bounds}, this maximum is less
		than $1/2$, which proves \eqref{eq:new-terminal-criterion}
		in Case~{\normalfont(i)}.
		
		\medskip
		\Needspace{3\baselineskip}\noindent\emph{Case (ii). $M\ge9$ and $\Lambda\ge81/25$.}
		
		\medskip
		\noindent\emph{Step 1. A lower bound for $MP/2$
			and upper bounds for two integrals.}
		
		Since $\Lambda\ge81/25$, we have
		$b=\sqrt{\Lambda}\ge9/5$.
		By \eqref{eq:coarse-correlated-bound} and $\lambda=e^{-\Lambda}$,
		we have $e^{-\Lambda}M^2>1/200$, hence
		$\Lambda<\log(200M^2)$.
		Moreover,
		\[
		\frac{\dd}{\dd M}\Big[\frac{M^2}{4}-\log(200M^2)\Big]
		=\frac M2-\frac2M>0
		\qquad\text{for}\ \ M\ge9.
		\]
		At $M=9$,
		$
		\log(200\cdot9^2)<\frac{81}{4}.
		$
		Therefore,
		$
		\Lambda<\log(200M^2)<\frac{M^2}{4},
		\ M\ge9.
		$
		At $r=R$, \eqref{eq:new-base-primitive} and
		$Q(R)=b=\sqrt{\Lambda}$ give
		\begin{equation}\label{eq:large-flux-lower}
			\frac{MP}{2}>
			\frac{1-e^{(\Lambda-M^2)/2}}{1+e^{(\Lambda-M^2)/2}}
			>\frac{999}{1000},
		\end{equation}
		where the last inequality follows from
		$e^{(\Lambda-M^2)/2}<e^{-3M^2/8}<2^{-11}<1/1999$.
		
		We next prove that, for every $M\ge9$,
		\begin{equation}\label{eq:large-integral-bounds}
			\begin{aligned}
				\int_0^{M^2-9M/5}e^{-x+x^2/M^2}\dd x
				<\frac{26}{25},\qquad
				\int_0^{M^2-9M/5}
				(x-3/2)^2\min\big\{x,21/20\big\}e^{-x+x^2/M^2}\dd x
				<\frac{19}{20}.
			\end{aligned}
		\end{equation}
		We split both integrals at $x=M^2/2$.
		On $[0,M^2/2]$, we have
		\[
		e^{-x+x^2/M^2}\le e^{-x+x^2/81}\quad0\le x\le81/2,
		\qquad
		e^{-x+x^2/M^2}\le e^{-x/2}\quad81/2\le x\le M^2/2.
		\]
		Using these bounds, we estimate the parts of the integrals in
		\eqref{eq:large-integral-bounds} over $[81/2,M^2/2]$ as follows:
		\begin{equation}\label{eq-33}
			\begin{aligned}
				&\int_{81/2}^{M^2/2}e^{-x+x^2/M^2}\dd x
				\le \int_{81/2}^{\infty}e^{-x/2}\dd x
				=2e^{-81/4},\\
				&\int_{81/2}^{M^2/2}
				(x-3/2)^2\min\{x,21/20\}e^{-x+x^2/M^2}\dd x
				\le \frac{21}{20}\int_{81/2}^{\infty}
				(x-3/2)^2e^{-x/2}\dd x
				=\frac{7077}{2}e^{-81/4}.
			\end{aligned}
		\end{equation}
		On the remaining interval, the exponent $-x+x^2/M^2$ is convex.
		It therefore lies below the line joining its values at $M^2/2$
		and $M^2-9M/5$. Writing that line explicitly gives
		\begin{equation}\label{eq-44}
			-x+\frac{x^2}{M^2}
			\le -\frac95M+\frac{81}{25}
			-\left(\frac12-\frac9{5M}\right)
			\left(M^2-\frac95M-x\right),
			\qquad \frac{M^2}{2}\le x\le M^2-\frac95M.
		\end{equation}
		Since $M\ge9$, we have $1/2-9/(5M)\ge3/10$.
		Also,
		\begin{equation}\label{eq-551}
			\big(x-\frac{3}{2}\big)^2
			\min\big\{x,\frac{21}{20}\big\}
			\le\frac{21}{20}
			\big(M^2-\frac{9M}{5}-\frac{3}{2}\big)^2,
			\qquad
			x\in\big[\frac{M^2}{2},M^2-\frac{9M}{5}\big].
		\end{equation}
		Using the preceding bounds \eqref{eq-44} and \eqref{eq-551}, we estimate the two integrals in
		\eqref{eq:large-integral-bounds} over $[M^2/2,M^2-9M/5]$:
		\begin{equation}\label{upper-bound-11}
			\begin{aligned}
				&\int_{M^2/2}^{M^2-9M/5}e^{-x+x^2/M^2}\dd x
				\le
				e^{-9M/5+81/25}
				\int_{M^2/2}^{M^2-9M/5}
				e^{-\frac3{10}(M^2-9M/5-x)}\dd x
				\leq\frac{10}{3}e^{-9M/5+81/25},
			\end{aligned}
		\end{equation}
		\begin{equation}\label{upper-bound-111}
			\begin{aligned}
				&\int_{M^2/2}^{M^2-9M/5}
				(x-3/2)^2\min\{x,21/20\}e^{-x+x^2/M^2}\dd x\\
				&\qquad\le
				\frac{21}{20}\big(M^2-\frac95M-\frac32\big)^2
				\int_{M^2/2}^{M^2-9M/5}e^{-x+x^2/M^2}\dd x 
				\le
				\frac72\left(M^2-\frac95M-\frac32\right)^2
				e^{-9M/5+81/25}.
			\end{aligned}
		\end{equation}
		Both final upper bounds in \eqref{upper-bound-11} and \eqref{upper-bound-111} decrease
		for $M\ge9$. Taking $M=9$, we therefore obtain the bounds
		$(10/3)e^{-324/25}$ and $(7/2)(633/10)^2e^{-324/25}$,
		respectively.
		Since the integrands of the two integrals in
		\eqref{eq:large-integral-bounds} are nonnegative,
		their integrals over $[0,81/2]$ are bounded by
		the corresponding integrals over $[0,324/5]$.
		By \eqref{eq-33}, the bounds from \eqref{upper-bound-11}, \eqref{upper-bound-111}
		at $M=9$, and Lemma~\ref{lem:fixed-integral-bounds},
		we obtain \eqref{eq:large-integral-bounds}.
		
		\medskip
		\noindent\emph{Step 2. An upper bound for $\mathcal T$.}
		
		We first estimate $P$ and $G(R)/P^2$.
		By \eqref{eq:new-complete-densities}, for $0<r<R$,
		\begin{equation}\label{bound-v}
			0<\frac{v(r)}2
			\le\sqrt{\frac{Q(r)}M}\,e^{-Q(r)(M-Q(r))}
			\le e^{-M(M-Q(r))+(M-Q(r))^2}.
		\end{equation}
		We integrate $p'=-vQ'$ from \eqref{eq:nds-phase-input}
		over $(0,R)$, change variables to $x=M(M-Q(r))$,
		and apply the first bound in \eqref{eq:large-integral-bounds}
		to obtain
		\begin{equation}\label{eq:large-flux-upper}
			\begin{aligned}
				\frac{MP}{2}
				&\le\int_0^{M(M-b)}e^{-x+x^2/M^2}\dd x
				\le\int_0^{M^2-9M/5}e^{-x+x^2/M^2}\dd x<\frac{26}{25}<\frac{21}{20}.
			\end{aligned}
		\end{equation}
		Here we used $b\ge9/5$.
		Since $0<v\le2$ on $(0,R)$, $p$ increases and
		$p(r)=-\int_0^r v(t)Q'(t)\dd t\le2(M-Q(r))$.
		Together with $p(r)\le P$ and \eqref{eq:large-flux-upper},
		this gives
		\begin{equation}\label{bound-p}
			\frac{Mp(r)}2
			\le\min\big\{M(M-Q(r)),21/20\big\},
			\qquad 0\le r\le R.
		\end{equation}
		Since $\mu$ in \eqref{eq-miu} is a probability measure,
		expanding the square gives
		\[
		\begin{aligned}
			\mathbb E_\mu\Big[\left(Q-M+\frac{3}{2M}\right)^2\Big]
			=\mathbb E_\mu(Q^2)-(\mathbb E_\mu Q)^2
			+\Big(\mathbb E_\mu Q-M+\frac{3}{2M}\Big)^2
			\ge\mathbb E_\mu(Q^2)-(\mathbb E_\mu Q)^2.
		\end{aligned}
		\]
		Set $x=M(M-Q(r))$. By \eqref{eq:nds-phase-input},
		$\dd x=-MQ'(r)\dd r$ and $p'(r)\dd r=v(r)\dd x/M$.
		Since $Q'<0$, $Q(0)=M$ and $Q(R)=b$, the interval
		$0\le r\le R$ corresponds to $0\le x\le M(M-b)$.
		Moreover, \eqref{bound-v} and \eqref{bound-p} give
		\[
		v(r)\le2e^{-x+x^2/M^2},
		\qquad
		p(r)\le\frac2M\min\{x,21/20\}.
		\]
		Using this, \eqref{eq:expectation-covariance-def} and \eqref{eq-miu},
		we obtain
		\begin{equation}\label{eq-vvv}
			\begin{aligned}
				\mathbb E_\mu\Big[\Big(Q-M+\frac{3}{2M}\Big)^2\Big]
				&=\frac{2}{M^2P^2}\int_0^R
				[M(M-Q(r))-3/2]^2p(r)p'(r)\dd r\\
				&\le\frac{8}{M^4P^2}\int_0^{M(M-b)}
				(x-3/2)^2\min\{x,21/20\}e^{-x+x^2/M^2}\dd x\\
				&\le\frac{2}{M^2(MP/2)^2}\int_0^{M^2-9M/5}
				(x-3/2)^2\min\{x,21/20\}e^{-x+x^2/M^2}\dd x.
			\end{aligned}
		\end{equation}
		The last inequality uses the nonnegativity of the integrand
		and $b=\sqrt{\Lambda}\ge9/5$, since $\Lambda\ge81/25$ in Case~(ii).
		Since $19/20<(999/1000)^4$,
		Lemma~\ref{lem:terminal-moment-bounds}~(iii),
		\eqref{eq:large-flux-lower},
		\eqref{eq:large-integral-bounds} and \eqref{eq-vvv} imply
		\begin{equation}\label{eq:large-G-bound}
			\begin{aligned}
				\frac{G(R)}{P^2}
				&\le\frac14+\frac{2-M^{-2}}{2M^2(MP/2)^2}
				\int_0^{M^2-9M/5}
				(x-3/2)^2\min\{x,21/20\}e^{-x+x^2/M^2}\dd x\\
				&<\frac14+
				\frac{(2-M^{-2})(999/1000)^2}{2M^2}.
			\end{aligned}
		\end{equation}
		
		We next estimate $d_0$.
		By \eqref{eq:large-flux-upper}, $b\ge9/5$ and $M\ge9$, we have
		\[
		\frac{2b}{P}>\frac{25bM}{26}>\frac{25}{2},
		\qquad
		\big(\frac{2b}{P}-1\big)^2+24
		<\big(\frac{2b}{P}\big)^2.
		\]
		Then by this, Lemma~\ref{lem:exterior-consequences},
		\eqref{eq:D} and \eqref{eq:exterior-loss-definitions},
		\[
		d_0>\frac bP-D_1(2b/P)
		=\frac{2b/P+3-\sqrt{(2b/P-1)^2+24}}4
		>\frac34.
		\]
		Thus by this and  Lemma~\ref{lem:terminal-moment-bounds}~(ii),
		\begin{equation}\label{eq:large-moment-bound}
			\frac{J_1(R)}P+D_0P^2
			<2-(d_0+1/4)P^2<2-P^2.
		\end{equation}
		Next we estimate $\mathcal T$.
		If $\mathcal T\le0$, then $\mathcal T<1/2$.
		For $\mathcal T>0$, \eqref{new:terminal-density},
		Lemma~\ref{lem:terminal-moment-bounds}~(i),
		\eqref{eq:large-G-bound}, \eqref{eq:large-moment-bound}
		and \eqref{eq:large-flux-lower} give
		\begin{equation}\label{eq:large-terminal-integral}
			\begin{aligned}
				\mathcal T
				&<
				\Big(
				2-\frac2{M^2}
				-\frac{4(2-M^{-2})(999/1000)^2}{M^2}
				\Big)
				\Big(
				\frac14+\frac{(2-M^{-2})(999/1000)^2}{2M^2}
				\Big)\\
				&=\frac12-\frac1{2M^2}
				-\frac{(2-M^{-2})(999/1000)^2}{M^4}
				-\frac{2(2-M^{-2})^2(999/1000)^4}{M^4}<\frac12.
			\end{aligned}
		\end{equation}
		The last inequality holds for $M\ge9$, since $2-M^{-2}>0$.
		By \eqref{eq:slope-basic}, $\ell_\Lambda'(M)<2-M^{-2}$.
		Since $J_1(R)/P+D_0P^2>0$ and $G(R)>0$ by
		Lemma~\ref{lem:terminal-moment-bounds}, the left-hand side of
		\eqref{eq:new-terminal-criterion} is bounded above by
		$\mathcal T<1/2$.
	\end{proof}
	
	\section{Continuation and uniqueness}
	\label{sec:full-conclusion}
	
	In this section, we first combine the sufficient condition in Section~\ref{v5:sec-interface}
	with the estimates in Section~\ref{ir:verification} to exclude a radial
	kernel for positive radial solutions of \eqref{eq:nds-pde} with Morse
	index one and $A(Q)<4\pi$. Radial nondegeneracy and compactness allow
	these solutions to be continued towards $\lambda=1$ within the same
	class. After rescaling, the branches converge to the same cubic ground
	state, and local uniqueness near that state identifies the branches.
	Finally, we use the variational correspondence to transfer uniqueness
	and the kernel description from ground states to extremals of
	\eqref{eq:tm-inequality}.
	
	\begin{proposition}\label{prop:strengthened-all}
		Let $0<\lambda<1$, and let $Q$ be a positive radial solution
		of \eqref{eq:nds-pde} with Morse index one.
		If $A(Q)<4\pi$, then $L$ has trivial kernel in
		$H^1_{\mathrm{rad}}(\R^2)$.
	\end{proposition}
	
	\begin{proof}
		By \eqref{eq:full-radial-energy}, $E=A(Q)/(2\pi)<2$.
		If $\ell_\Lambda'(M)\le1$ or $P\ell_\Lambda(M)\le4$,
		\eqref{eq:new-terminal-criterion} follows from
		Lemma~\ref{sp:sign-region}. In the remaining case it follows from
		Lemma~\ref{lem:terminal-bound}. Proposition~\ref{prop:new-terminal}
		therefore gives the triviality of the radial kernel.
	\end{proof}
	
	\begin{lemma}\label{lem:branch-peak-bound}
		Let $0<\lambda_0<1$ and $E_0<2$.
		Then there exists a constant $C>0$, depending only on $\lambda_0$
		and $E_0$, such that $Q(0)\le C$ for every positive radial decaying
		solution $Q$ of \eqref{eq:nds-pde} with parameter $\lambda\in [\lambda_0,1)$
		and radial energy $E\le E_0$.
	\end{lemma}
	
	\begin{proof}
		For $s\ge0$, we have $(s-1)e^s+1=\int_0^s te^t\dd t\ge s^2/2$.
		Also, $Q(r)\ge Q(1)$ for $0\le r\le1$ by the radial decrease
		in Lemma~\ref{lem:full-regularity}.
		Subtracting the first identity in \eqref{eq:full-pohozaev}
		from the second and using $A(Q)=2\pi E$ from
		\eqref{eq:full-radial-energy}, we obtain
		\[
		\frac{\pi}{2}Q(1)^4
		\le\frac12\int_{\R^2}Q^4\dd x
		\le\int_{\R^2}\big[(Q^2-1)e^{Q^2}+1\big]\dd x
		=\frac{A(Q)}{\lambda}
		\le\frac{2\pi E_0}{\lambda_0}.
		\]
		Thus $Q(1)$ is uniformly bounded. For $0<r<1$,
		H\"older's inequality and $E\le E_0$ give
		\[
		Q(r)-Q(1)=\int_r^1(-Q'(t))\dd t
		\le\left(\int_r^1 tQ'(t)^2\dd t\right)^{1/2}
		\left(\int_r^1\frac{\dd t}{t}\right)^{1/2}
		\le\sqrt{E_0\log(1/r)}.
		\]
		Fix $\beta=(E_0+2)/2$, so that $E_0<\beta<2$.
		Using $\log t\le t$ for $t>0$ and the preceding bound for $Q(r)$,
		we obtain
		\[
		\begin{aligned}
			Q(r)^2+\log Q(r)
			\le Q(r)^2+Q(r) &\le \bigl[Q(1)+\sqrt{E_0\log(1/r)}\bigr]^2
			+Q(1)+\sqrt{E_0\log(1/r)}\\
			&\le E_0\log(1/r)+C\bigl(1+\sqrt{\log(1/r)}\bigr).
		\end{aligned}
		\]
		By Young's inequality,
		$C\sqrt{\log(1/r)}\le(\beta-E_0)\log(1/r)+C^2/[4(\beta-E_0)]$.
		Thus $Q(r)^2+\log Q(r)\le\beta\log(1/r)+C'$, with $C'$ depending
		only on $\lambda_0$ and $E_0$. Since $0<\lambda<1$, we obtain
		\[
		f(Q(r))\le Q(r)e^{Q(r)^2}
		=e^{Q(r)^2+\log Q(r)}\le Cr^{-\beta}.
		\]
		Here and below, $C>0$ depends only on $\lambda_0$ and $E_0$
		and may change from line to line.
		Using $p(0)=0$, $p'=rf(Q)$ and $-Q'=p/r$ from
		\eqref{eq:nds-phase-input}, we obtain the following estimates
		since $\beta<2$ and $\beta$ depends only on $E_0$:
		\[
		\begin{aligned}
			&p(r)=\int_0^r t f(Q(t))\dd t
			\le C\int_0^r t^{1-\beta}\dd t
			\le Cr^{2-\beta},\\
			&Q(0)-Q(1)=\int_0^1\frac{p(r)}r\dd r
			\le C\int_0^1 r^{1-\beta}\dd r
			\le C.
		\end{aligned}
		\]
		Together with the bound for $Q(1)$, this gives $Q(0)\le C$.
	\end{proof}
	
	Lemma~\ref{lem:branch-peak-bound} gives a uniform bound on $Q(0)$.
	When $\lambda_n\to\lambda_*\in(0,1)$, we need to show that the
	corresponding solutions of \eqref{eq:nds-pde} have a subsequence
	converging in $H^2(\R^2)$ to a solution with parameter $\lambda_*$.
	When $\lambda_n\to1^-$, we need $H^2$ compactness for the rescaled
	solutions. Thus,
	we prove the following compactness lemma.

	\begin{lemma}\label{lem:radial-compactness}
		Let $f_n,f_*\in C^1([0,\infty))$ satisfy $f_n(0)=0$ and
		$f_n\to f_*$ in $C^1$ on every bounded interval. Assume that
		$f_*'(0)<0$ and that $f_*$ has a single positive zero $b_*$,
		with $f_*(s)>0$ for $s>b_*$.
		Let $u_n\in H^2_{\rm rad}(\R^2)$ be positive solutions of
		$-\Delta u_n=f_n(u_n)$ in $\R^2$ such that $u_n(r)$ decreases
		to zero and $\overline M:=\sup_n u_n(0)<\infty$.
		Then a subsequence converges strongly in $H^2(\R^2)$ to a
		positive radial solution $u_*$ of $-\Delta u_*=f_*(u_*)$
		in $\R^2$, with $u_*(r)$ nonincreasing and tending to zero.
	\end{lemma}
	
	\begin{proof}
		\medskip\Needspace{3\baselineskip}\noindent\emph{A small upper bound for $u_n$ outside a fixed ball.}
		Write $F_n(s)=\int_0^s f_n(t)\dd t$ and $F_*(s)=\int_0^s f_*(t)\dd t$.
		By Sobolev embedding and local elliptic regularity, $u_n$ is $C^2$,
		and radial symmetry gives $u_n'(0)=0$.
		Since $-u_n'$ is integrable, for each $n$ there are radii tending
		to infinity along which $u_n'\to0$. Multiplying the radial equation
		by $u_n'$ gives $(u_n'^2/2+F_n(u_n))'=-u_n'^2/r$.
		Integrating to these radii gives
		\begin{equation}\label{eq122}
			\frac12 u_n'(r)^2+F_n(u_n(r))
			=\int_r^\infty\frac{u_n'(t)^2}{t}\dd t\ge0.
		\end{equation}
		Letting $r\downarrow0$ and using $u_n'(0)=0$ and the fact that
		$u_n$ is nonconstant, we obtain $F_n(u_n(0))>0$.
		
		Since $f_*(0)=0$, $f_*'(0)<0$ and $b_*$ is its only positive zero,
		we have $f_*<0$ on $(0,b_*)$. Thus we can choose $a>b_*$ such that
		$F_*<0$ on $(0,a]$. Choose also $\delta\in(0,b_*)$ small enough
		that $f_*'<0$ on $[0,\delta]$. By $C^1$ convergence near zero
		and uniform convergence on the other intervals, there is $c>0$
		such that, for all sufficiently large $n$,
		\begin{equation}\label{eq123}
			\begin{aligned}
				f_n(s)\le-cs \quad\text{for }0\le s\le\delta;\qquad
				F_n(s)\le-c \quad\text{for }\delta\le s\le a;\qquad
				f_n(s)\ge c \quad\text{for }a\le s\le\overline M.
			\end{aligned}
		\end{equation}
		The first two bounds give $F_n<0$ on $(0,a]$. Since
		$F_n(u_n(0))>0$, it follows that $u_n(0)>a$.
		While $u_n(r)\ge a$, monotonicity gives $u_n(t)\ge a$ for
		$0\le t\le r$. The radial equation $-u_n''-u_n'/r=f_n(u_n)$ gives
		$-(ru_n')'=rf_n(u_n)$. Integrating from $0$ to $r$, and using
		$u_n'(0)=0$ and $f_n(u_n(t))\ge c$ for $0\le t\le r$, we obtain
		\[
		-u_n'(r)
		=\frac1r\int_0^r t f_n(u_n(t))\dd t
		\ge\frac cr\int_0^r t\dd t
		=\frac{cr}{2}.
		\]
		Integrating this bound once more gives
		\[
		u_n(r)-u_n(0)
		=\int_0^r u_n'(t)\dd t
		\le-\frac c2\int_0^r t\dd t
		=-\frac{cr^2}{4}.
		\]
		If $u_n(r)\ge a$ at $r=2\sqrt{\overline M/c}$, the preceding
		bound gives $0<a\le u_n(r)\le u_n(0)-cr^2/4
		=u_n(0)-\overline M\le0$, a contradiction. Since $u_n(0)>a$
		and $u_n$ is continuous, it reaches $a$ before this radius.
		For $\delta\le u_n(r)\le a$, we have by \eqref{eq123} that
		$F_n(u_n(r))\le-c$, so \eqref{eq122} gives
		$u_n'(r)^2\ge-2F_n(u_n(r))\ge2c$.
		Since $u_n'(r)\le0$,
		\[
		-u_n'(r)=|u_n'(r)|\ge\sqrt{-2F_n(u_n(r))}\ge\sqrt{2c}.
		\]
		The distance from the level $a$ to the level $\delta$ is
		therefore at most $(a-\delta)/\sqrt{2c}$. Hence there is a
		common radius $\rho$ such that $u_n(r)\le\delta$ for $r\ge\rho$.
		
		\medskip\Needspace{3\baselineskip}\noindent\emph{A uniform exponential bound for $u_n$.}
		On this exterior region, $(-\Delta+c)u_n\le0$, while
		$(-\Delta+c)e^{-\sqrt c(r-\rho)}
		=(\sqrt c/r)e^{-\sqrt c(r-\rho)}\ge0$.
		Since $u_n(\rho)\le\delta$ and both functions tend to zero at
		infinity, comparison gives
		\[
		0<u_n(r)\le\delta e^{-\sqrt c(r-\rho)}
		\qquad\text{for }r\ge\rho.
		\]
		
		\medskip\Needspace{3\baselineskip}\noindent\emph{Strong convergence of a subsequence in $H^2(\R^2)$.}
		The peak and tail bounds give a uniform $L^2$ bound.
		The uniform $C^1$ bound for $f_n$ on $[0,\overline M]$ and
		$f_n(0)=0$ give $|f_n(u_n)|\le C u_n$. Thus the equation
		and the global elliptic estimate for $-\Delta+1$ give a uniform
		$H^2$ bound. By the uniform $H^2$ bound, a subsequence converges weakly to
		$u_*$ in $H^2_{\rm rad}(\R^2)$. Local Rellich compactness and
		the common tail bound give strong convergence in $L^2(\R^2)$
		to the same $u_*$, with $0\le u_*\le\overline M$.
		Since $f_n(0)=f_*(0)=0$, the mean value theorem gives
		\[
		\begin{aligned}
			\|f_n(u_n)-f_*(u_*)\|_2
			&\le\|f_n(u_n)-f_n(u_*)\|_2
			+\|f_n(u_*)-f_*(u_*)\|_2\\
			&\le\|f_n'\|_{L^\infty(0,\overline M)}\|u_n-u_*\|_2
			+\|f_n'-f_*'\|_{L^\infty(0,\overline M)}\|u_*\|_2
			\to0.
		\end{aligned}
		\]
		The $L^2$ convergence of $u_n$ and $f_n(u_n)$ gives
		$-\Delta u_*=f_*(u_*)$ in the sense of distributions.
		Subtracting the two equations gives
		$
		(-\Delta+1)(u_n-u_*)
		=f_n(u_n)-f_*(u_*)+u_n-u_*.
		$
		The global elliptic estimate therefore yields
		\begin{equation}\label{eq:radial-compactness}
			\|u_n-u_*\|_{H^2(\R^2)}
			\le C\bigl(\|f_n(u_n)-f_*(u_*)\|_2+\|u_n-u_*\|_2\bigr)
			\to 0.
		\end{equation}
		By Sobolev embedding, $u_n\to u_*$ uniformly on $\R^2$. Hence
		$u_*$ is nonincreasing, $u_*(0)\ge a>0$, and
		$0\le u_*(r)\le\delta e^{-\sqrt c(r-\rho)}$ for $r\ge\rho$.
		In particular, $u_*(r)\to0$ as $r\to\infty$.
		Since $f_*(0)=0$ and $f_*'$ is bounded on $[0,\overline M]$,
		we have $(-\Delta+C)u_*\ge0$ for some $C>0$.
		The strong maximum principle gives $u_*>0$.
	\end{proof}
	
	To prove uniqueness, we start with two positive radial solutions at
	the same $\lambda_0\in(0,1)$, each with Morse index one and Dirichlet
	energy below $4\pi$. We continue both solutions towards $\lambda=1$
	and use Lemma~\ref{lem:radial-compactness} to show that, after rescaling,
	they converge to the same ground state of $-\Delta W+W=W^3$.
	Local uniqueness near this ground state shows that the two solutions
	are equal for $\lambda$ close to $1$. The set of $\lambda\in[\lambda_0,1)$ for which the two branches
	give the same solution of \eqref{eq:nds-pde} is open by local
	uniqueness and closed by continuity. Hence the two solutions are
	equal throughout $[\lambda_0,1)$.

	\begin{proposition}\label{prop:uniqueness-index-one}
		Let $0<\lambda<1$.
		There is at most one positive solution $Q$ of
		\eqref{eq:nds-pde} that is radially symmetric about the origin,
		has Morse index one, and satisfies
		$A(Q)<4\pi$.
	\end{proposition}
	
	\begin{proof}
		\noindent\emph{Step 1. Local continuation and energy bounds.}
		
		Fix $0<\lambda_0<1$ and a solution $Q_0$ at $\lambda_0$ satisfying
		the assumptions of the proposition. By Lemma~\ref{lem:full-regularity},
		$Q_0$ is bounded and tends to zero at infinity. Since $Q_0\in H^1(\R^2)$,
		we have $Q_0e^{Q_0^2}\in L^2(\R^2)$, and \eqref{eq:nds-pde} gives
		$Q_0\in H^2_{\rm rad}(\R^2)$.
		Write $g(s)=se^{s^2}$. By Sobolev embedding, the values of $Q$
		and $Q+h$ lie in a common bounded interval whenever
		$\|Q-Q_0\|_{H^2}<1$ and $h$ is sufficiently small in $H^2$.
		On this interval $g''$ is bounded, so Taylor's formula gives
		\[
		\|g(Q+h)-g(Q)-g'(Q)h\|_2
		\le C\|h^2\|_2
		\le C\|h\|_\infty\|h\|_2
		\le C'\|h\|_{H^2}^2.
		\]
		This estimate shows that $Q\mapsto g(Q)$ is Fréchet differentiable
		from $H^2_{\rm rad}(\R^2)$ to $L^2_{\rm rad}(\R^2)$, with derivative
		$h\mapsto g'(Q)h$. Applying the same Taylor argument to the
		derivatives of $g$, which are bounded on the same interval, shows
		that this map is smooth.
		Differentiating the equation map
		$(\lambda,Q)\mapsto-\Delta Q+Q-\lambda g(Q)$
		with respect to $Q$ at $(\lambda_0,Q_0)$ gives
		\[
		L_{Q_0}h=(-\Delta+1-\lambda_0)h
		-\lambda_0\big[(1+2Q_0^2)e^{Q_0^2}-1\big]h.
		\]
		Since $(1+2Q_0^2)e^{Q_0^2}\to1$ as $r\to\infty$,
		local Rellich compactness shows that $L_{Q_0}$ is a compact
		perturbation of the invertible operator $-\Delta+1-\lambda_0$.
		Thus $L_{Q_0}$ is Fredholm of index zero. Its radial kernel is
		trivial by Proposition~\ref{prop:strengthened-all}, so
		$L_{Q_0}:H^2_{\rm rad}(\R^2)\to L^2_{\rm rad}(\R^2)$ is invertible.
		The implicit function theorem gives a locally unique smooth branch
		$Q_\lambda$ with $Q_{\lambda_0}=Q_0$ and $Q_\lambda\to Q_0$
		in $H^2(\R^2)$ as $\lambda\to\lambda_0$. By the Sobolev embedding $H^2(\R^2)\hookrightarrow L^\infty(\R^2)$,
		$Q_\lambda\to Q_{\lambda_0}$ uniformly on $\R^2$ as $\lambda\to\lambda_0$.
		Since $Q_0$ is
		positive and tends to zero, we can fix a ball such that, for $\lambda$
		close to $\lambda_0$, $Q_\lambda>0$ inside the ball and
		$1-\lambda e^{Q_\lambda^2}>0$ outside it. Set $(Q_\lambda)_-=\max\{-Q_\lambda,0\}$. Testing \eqref{eq:nds-pde}
		with $-(Q_\lambda)_-$ gives
		\[
		0=\int_{\R^2}
		\big[|\nabla (Q_\lambda)_-|^2+
		(1-\lambda e^{Q_\lambda^2})[(Q_\lambda)_-]^2\big]\dd x.
		\]
		Since $(Q_\lambda)_-$ vanishes inside the ball, this implies
		$(Q_\lambda)_-=0$. The strong maximum principle gives $Q_\lambda>0$,
		and Lemma~\ref{lem:full-regularity} gives $Q_\lambda'<0$ for $r>0$.
		
		For $\lambda$ sufficiently close to $\lambda_0$, the radial
		Morse index of $Q_\lambda$ is at least one. In fact,
		\eqref{eq:nds-pde} gives $L_{Q_\lambda}Q_\lambda
		=-2\lambda Q_\lambda^3e^{Q_\lambda^2}$ and hence
		\[
		\langle L_{Q_\lambda}Q_\lambda,Q_\lambda\rangle
		=-2\lambda\int_{\R^2}Q_\lambda^4e^{Q_\lambda^2}\dd x<0.
		\]
		At $\lambda=\lambda_0$, the radial Morse index is therefore exactly
		one by the assumption on $Q_0$. Let $e_0$ span the negative radial
		eigenspace of $L_{Q_0}$, and set
		$
		X=\{\phi\in H^1_{\rm rad}(\R^2):\langle\phi,e_0\rangle_{L^2}=0\}.
		$
		The radial restriction of $L_{Q_0}$ has trivial kernel, and its
		essential spectrum starts at $1-\lambda_0>0$. Thus there is $c>0$
		such that $\langle L_{Q_0}\phi,\phi\rangle\ge c\|\phi\|_2^2$ for
		all $\phi\in X$. Since $Q_\lambda\to Q_0$ uniformly as
		$\lambda\to\lambda_0$, the linearized potentials converge in
		$L^\infty$. For $\lambda$ close to $\lambda_0$ and $\phi\in X$,
		we therefore have
		\[
		\langle L_{Q_\lambda}\phi,\phi\rangle
		\ge\langle L_{Q_0}\phi,\phi\rangle-\frac c2\|\phi\|_2^2
		\ge\frac c2\|\phi\|_2^2.
		\]
		Since $X$ has codimension one, every two-dimensional radial
		subspace contains a nonzero element of $X$ on which the form is
		positive. Hence the radial Morse index is at most one and
		therefore exactly one.
		By Proposition~\ref{prop:full-spectral}~(iii), every eigenfunction
		of $L_{Q_\lambda}$ associated with a negative eigenvalue is radial.
		Hence the Morse index equals the radial Morse index, which is one. By $H^2$ convergence,
		$A(Q_\lambda)\to A(Q_0)<4\pi$, so $A(Q_\lambda)<4\pi$
		for $\lambda$ close to $\lambda_0$.
		
		We next obtain a uniform bound for $Q_\lambda(0)$ along any
		continuation of this branch with $\lambda\ge\lambda_0$.
		By \eqref{eq:full-pohozaev}, we have $I_\lambda(Q_\lambda)=A(Q_\lambda)/2$.
		Since $I_\lambda'(Q_\lambda)=0$ by \eqref{eq:nds-pde}, differentiation
		along the branch gives
		\begin{equation}\label{eq:branch-bounds}
			\frac{\dd}{\dd\lambda}A(Q_\lambda)
			=2\frac{\dd}{\dd\lambda}I_\lambda(Q_\lambda)
			=2\partial_\lambda I_\lambda(Q_\lambda)
			+2I_\lambda'(Q_\lambda)[\partial_\lambda Q_\lambda]
			=-\int_{\R^2}(e^{Q_\lambda^2}-1)\dd x
			=-\frac{B(Q_\lambda)}{\lambda}<0,
		\end{equation}
		where the last equality follows from \eqref{eq:full-pohozaev}.
		Thus $A(Q_\lambda)\le A(Q_0)$ for $\lambda\ge\lambda_0$ along
		the branch. By \eqref{eq:full-radial-energy},
		$
		E= A(Q_\lambda)/(2\pi)
		\le A(Q_0)/(2\pi)<2.
		$
		Lemma~\ref{lem:branch-peak-bound}, with $E_0=A(Q_0)/(2\pi)$,
		gives the uniform bound for $Q_\lambda(0)$.
		
		\medskip
		\noindent\emph{Step 2. Continuation for $\lambda_0\le\lambda<1$.}
		
		We continue the branch from Step~1 among positive radial solutions
		with Morse index one and $A(Q_\lambda)<4\pi$. By local uniqueness
		and continuity, any two such continuations agree on their common
		interval and thus define a single branch on a maximal interval
		$[\lambda_0,\lambda_*)$.
		
		Suppose $\lambda_*<1$ and choose $\lambda_n\in[\lambda_0,\lambda_*)$
		with $\lambda_n\uparrow\lambda_*$. The peak bound in Step~1 gives
		$\sup_n Q_{\lambda_n}(0)<\infty$, and Lemma~\ref{lem:full-regularity}
		gives that $Q_{\lambda_n}(r)$ decreases to zero. Set
		$f_n(s)=\lambda_n se^{s^2}-s$ and $f_*(s)=\lambda_*se^{s^2}-s$.
		Then $f_n(0)=0$ and $f_n\to f_*$ in $C^1$ on bounded intervals.
		The function $f_*$ has $f_*'(0)=\lambda_*-1<0$ and a single
		positive zero $\sqrt{\log(1/\lambda_*)}$, above which it is
		positive. By Lemma~\ref{lem:radial-compactness} and the Dirichlet
		bound in Step~1, along a subsequence we have
		$
		Q_{\lambda_n}\to Q_*
		\ \text{in }H^2(\R^2),
		\  A(Q_*)\le A(Q_0)<4\pi,
		$
		where $Q_*$ is a positive radial solution at $\lambda_*$.
		By Sobolev embedding, the linearized potentials converge uniformly.
		If the form of $L_{Q_*}$ were negative definite on a two-dimensional
		subspace, its maximum on the $L^2$ unit sphere of that subspace
		would be strictly negative by compactness. By uniform convergence
		of the potentials, the form of $L_{Q_{\lambda_n}}$ would therefore
		also be negative definite on that subspace for large $n$.
		This contradicts the fact that the branch is continued among
		solutions with Morse index one. On the other hand,
		\[
		\langle L_{Q_*}Q_*,Q_*\rangle
		=-2\lambda_*\int_{\R^2}Q_*^4e^{Q_*^2}\dd x<0.
		\]
		Therefore $Q_*$ has Morse index one.
		
		Step~1 gives a local branch through $(\lambda_*,Q_*)$ in the
		same class. Since $Q_{\lambda_n}\to Q_*$ in $H^2$, local uniqueness
		gives agreement at $\lambda_n$ for all large $n$. By the local
		uniqueness and continuity argument above, the branches agree
		on their common interval. The new branch therefore extends
		the original one past $\lambda_*$, contradicting maximality.
		Hence $\lambda_*=1$.
		
		\medskip
		\noindent\emph{Step 3. Convergence of the rescaled solutions
			as $\lambda\to1^-$.}
		
		Set $\varepsilon=(1-\lambda)/\lambda$. By the peak bound in
		Step~1, $Q_\lambda(0)$ is uniformly bounded for
		$\lambda\in[\lambda_0,1)$. We first prove that
		$Q_\lambda(0)^2=O(\varepsilon)$ as $\lambda\to1^-$.
		Suppose this estimate fails. We can then choose $\lambda_n\to1^-$
		such that, with $M_n=Q_{\lambda_n}(0)$ and
		$\varepsilon_n=(1-\lambda_n)/\lambda_n$,
		$\varepsilon_n/M_n^2\to0$. Define
		\[
		V_{0,n}(x)
		=\frac1{M_n}Q_{\lambda_n}
		\Big(\frac{x}{M_n\sqrt{\lambda_n}}\Big),
		\qquad x\in\R^2.
		\]
		Then $V_{0,n}(0)=1$ and $0<V_{0,n}\le1$. Rescaling
		\eqref{eq:nds-pde} and using $1/\lambda_n=1+\varepsilon_n$, we obtain
		\[
		-\Delta V_{0,n}
		=\frac{V_{0,n}}{M_n^2}\left(e^{M_n^2V_{0,n}^2}-1\right)
		-\frac{\varepsilon_n}{M_n^2}V_{0,n}.
		\]
		By the mean value theorem, $s\le e^s-1\le se^s$ for $s\ge0$.
		Applying these inequalities with $s=M_n^2V_{0,n}^2$ and using
		$V_{0,n}\le1$, we obtain
		\begin{equation}\label{eq:rescaled-nonlinearity-bounds}
			V_{0,n}^3
			\le\frac{V_{0,n}}{M_n^2}\left(e^{M_n^2V_{0,n}^2}-1\right)
			\le e^{M_n^2}V_{0,n}^3.
		\end{equation}
		Since $M_n$ is bounded and $\varepsilon_n/M_n^2\to0$,
		the upper bound in \eqref{eq:rescaled-nonlinearity-bounds}
		gives a uniform bound for the right-hand side of the equation.
		The derivative of $s(e^{M_n^2s^2}-1)/M_n^2$ is
		$(e^{M_n^2s^2}-1)/M_n^2+2s^2e^{M_n^2s^2}$.
		Using $e^s-1\le se^s$, we bound
		this derivative by $3s^2e^{M_n^2s^2}\le3e^{M_n^2}$ for $0\le s\le1$.
		Thus the nonlinearities on the right are uniformly Lipschitz
		on $[0,1]$. Local elliptic estimates give, after passing to
		a subsequence,
		$
		V_{0,n}\to V_0
		\ \text{in }C^2_{\rm loc}(\R^2).
		$
		The lower bound in \eqref{eq:rescaled-nonlinearity-bounds} gives
		$-\Delta V_{0,n}\ge V_{0,n}^3-(\varepsilon_n/M_n^2)V_{0,n}$.
		Passing to the limit, we obtain a radial function $V_0$ satisfying
		\[
		V_0(0)=1,\qquad 0\le V_0\le1,\qquad
		-\Delta V_0\ge V_0^3.
		\]
		The radial inequality
		$(-rV_0'(r))'\ge rV_0(r)^3\ge0$
		shows that $-rV_0'(r)$ is nondecreasing.
		Since $V_0'(0)=0$ and $V_0(0)=1$, we also have
		\[
		-V_0'(1)\ge\int_0^1 tV_0(t)^3\dd t>0.
		\]
		Thus $V_0'(r)\le V_0'(1)/r$ for $r\ge1$.
		Integrating from $1$ to $r$ gives
		$
		V_0(r)\le V_0(1)+V_0'(1)\log r,
		\  r\ge1.
		$
		The right-hand side tends to $-\infty$ as $r\to\infty$,
		contrary to $V_0\ge0$. Therefore
		$Q_\lambda(0)^2=O(\varepsilon)$ as $\lambda\to1^-$.
		
		We next prove convergence of the rescaled solutions
		in $H^2(\R^2)$. For $\lambda\in[\lambda_0,1)$, define
		\[
		V_\lambda(x)
		=\frac1{\sqrt{\varepsilon}}
		Q_\lambda\left(\frac{x}{\sqrt{1-\lambda}}\right),
		\qquad x\in\R^2.
		\]
		The estimate $Q_\lambda(0)^2=O(\varepsilon)$ gives
		a uniform bound for $V_\lambda(0)$ as $\lambda\to1^-$.
		Each $V_\lambda\in H^2_{\rm rad}(\R^2)$ is positive, and
		$V_\lambda(r)$ decreases to zero as $r\to\infty$.
		By \eqref{eq:nds-pde},
		\begin{equation}\label{eq:rescaled-equation}
			\begin{gathered}
				-\Delta V_\lambda+V_\lambda
				=g_\varepsilon(V_\lambda)
				\quad\text{in }\R^2,\qquad
				g_\varepsilon(s):=s\frac{e^{\varepsilon s^2}-1}{\varepsilon},
				\qquad s\in\R.
			\end{gathered}
		\end{equation}
		For any sequence $\lambda_n\in[\lambda_0,1)$ with
		$\lambda_n\to1^-$, set $\varepsilon_n=(1-\lambda_n)/\lambda_n$.
		By Taylor's formula, $(e^{\varepsilon_n s^2}-1)/\varepsilon_n\to s^2$
		uniformly on every bounded interval. Thus \eqref{eq:rescaled-equation}
		gives $g_{\varepsilon_n}(s)\to s^3$, and
		$g_{\varepsilon_n}'(s)=(e^{\varepsilon_n s^2}-1)/\varepsilon_n
		+2s^2e^{\varepsilon_n s^2}\to3s^2$, both uniformly on those intervals.
		Hence
		\[
		g_{\varepsilon_n}(s)-s\longrightarrow s^3-s
		\quad\text{in }C^1\text{ on every bounded interval}.
		\]
		Moreover, $g_{\varepsilon_n}(0)=0$.
		The limiting function $s^3-s$ has derivative $-1$ at zero,
		has its only positive zero at $s=1$, and is positive for $s>1$.
		By Lemma~\ref{lem:radial-compactness}, a subsequence of
		$V_{\lambda_n}$ converges strongly in $H^2(\R^2)$
		to a positive radial solution $W$ of
		$
		-\Delta W+W=W^3\ \text{in }\R^2,
		\  W(r)\to0\ \text{as }r\to\infty.
		$
		By Kwong's uniqueness theorem \cite{Kwong},
		the positive radial decaying solution $W$ is unique.
		Thus, for every sequence $\lambda_n\to1^-$, a subsequence of the
		rescaled solutions $V_{\lambda_n}$ converges to $W$ in $H^2(\R^2)$. Hence
		\begin{equation}\label{eq:cubic-limit}
			V_\lambda\to W
			\quad\text{in }H^2(\R^2)
			\quad\text{as }\lambda\to1^-.
		\end{equation}
		Let $\widetilde L_W=-\Delta+1-3W^2$.
		By \cite[Lemma~2.1]{ChangGustafsonNakanishiTsai2007},
		$
		\ker \widetilde L_W=\operatorname{span}\big\{\partial_1W,\partial_2W\big\}.
		$
		Hence its restriction to radial functions has trivial kernel.
		Since the essential spectrum of this restriction is $[1,\infty)$,
		$\widetilde L_W:H^2_{\rm rad}(\R^2)\to L^2_{\rm rad}(\R^2)$ is invertible.
		
		\medskip
		\noindent\emph{Step 4. Uniqueness at $\lambda=\lambda_0$.}
		
		The Taylor expansion of the exponential at zero shows that
		$g_\varepsilon(s)$ in \eqref{eq:rescaled-equation} extends smoothly
		in $(\varepsilon,s)$ across $\varepsilon=0$, with $g_0(s)=s^3$.
		Since $g_\varepsilon(0)=0$, the argument of Step~1 shows that
		\[
		(\varepsilon,V)\longmapsto-\Delta V+V-g_\varepsilon(V)
		\]
		defines a smooth map from $\R\times H^2_{\rm rad}(\R^2)$ to
		$L^2_{\rm rad}(\R^2)$ near $(0,W)$. The map vanishes at $(0,W)$
		because $-\Delta W+W=W^3$. Since $g_0'(W)=3W^2$, its derivative
		with respect to $V$ at $(0,W)$ is $\widetilde L_W$, which is invertible by
		Step~3. The implicit function theorem therefore gives, for each
		sufficiently small $\varepsilon>0$, a unique radial solution $V$
		of \eqref{eq:rescaled-equation} in a fixed $H^2(\R^2)$ neighborhood
		of $W$.
		
		Let $Q_\lambda^{(1)}$ and $Q_\lambda^{(2)}$ be the families obtained
		in Step~2 from two solutions at $\lambda_0$ satisfying the
		assumptions of the proposition. Apply the rescaling defining
		$V_\lambda$ in Step~3 to both families. By \eqref{eq:cubic-limit},
		both rescaled functions converge to $W$ in $H^2(\R^2)$ as
		$\lambda\to1^-$. For each fixed $\lambda$, they solve
		\eqref{eq:rescaled-equation} with the same $\varepsilon$.
		Local uniqueness near $(0,W)$ therefore gives equality of the
		rescaled functions, hence $Q_\lambda^{(1)}=Q_\lambda^{(2)}$,
		for $\lambda$ sufficiently close to $1$.
		
		The set
		$\big\{\lambda\in[\lambda_0,1):
		Q_\lambda^{(1)}=Q_\lambda^{(2)}\big\}$
		is closed by continuity and is nonempty by the preceding argument.
		At each parameter in this set, local uniqueness from Step~1
		gives equality for nearby parameters, so the set is also open
		in $[\lambda_0,1)$. Since $[\lambda_0,1)$ is connected,
		$Q_\lambda^{(1)}=Q_\lambda^{(2)}$ for every
		$\lambda\in[\lambda_0,1)$. In particular, the two solutions at
		$\lambda_0$ are equal.
	\end{proof}
	
	\begin{proof}[Proof of Theorem~\ref{thm:full-nondegeneracy}]
		Fix $0<\lambda<1$.
		By Lemma~\ref{lem:full-variational},
		equation \eqref{eq:nds-pde} admits a ground state,
		and every  ground state $Q$ has constant sign
		and satisfies $A(Q)<4\pi$.
		By Lemma~\ref{lem:full-regularity} and
		Proposition~\ref{prop:full-spectral}~(i), every positive ground state
		is radial after a translation and has Morse index one.
		Proposition~\ref{prop:uniqueness-index-one} therefore gives
		\[
		Q=\pm Q_\lambda(\,\cdot-a)
		\qquad\text{for some }a\in\R^2,
		\]
		where $Q_\lambda$ is the unique positive ground state
		radially symmetric about the origin.
		By Proposition~\ref{prop:strengthened-all},
		$L_{Q_\lambda}$ has trivial radial kernel.
		Proposition~\ref{prop:full-spectral}~(iii) then gives
		\[
		\ker_{H^1(\R^2)}L_{Q_\lambda}
		=\operatorname{span}\big\{\partial_1Q_\lambda,\partial_2Q_\lambda\big\}.
		\]
		At fixed $\lambda$, all ground states have the same Dirichlet
		integral, equal to twice their common action by \eqref{eq:full-pohozaev}.
		If this integral is at most $2\pi$, \eqref{eq:branch-bounds} and
		strong $H^2$ convergence at interior endpoints preserve the bound.
		Corollary~\ref{cor:analytic-low-energy} then provides the nondegeneracy
		needed throughout the continuation proof of
		Proposition~\ref{prop:uniqueness-index-one}, so both conclusions
		are entirely analytic in this range.
	\end{proof}
	
	\begin{proof}[Proof of Corollary~\ref{cor:tm-extremals}]
		Let $u$ be a nonzero extremal for
		\eqref{eq:tm-inequality}, so that $A(u)=\alpha$ and $J(u)=D(\alpha)$.
		By Lemma~\ref{lem:full-variational}, there is $t>0$
		such that $u(\,\cdot/t)$ is a ground state of
		\eqref{eq:nds-pde} with
		$\lambda=D(\alpha)^{-1}\in(0,1)$.
		Since $\lambda$ depends only on $\alpha$,
		Theorem~\ref{thm:full-nondegeneracy} gives
		\[
		u=\pm Q_\lambda\big(t(\,\cdot-a)\big)
		\qquad\text{for some }a\in\R^2.
		\]
		This proves uniqueness up to sign, translation
		and spatial dilation.
		The formula for $u$ and the definitions in
		\eqref{eq:tm-quotient-definitions} also give
		$\int_{\R^2}|\nabla Q_\lambda|^2\dd x=\alpha$
		and $J(Q_\lambda)=D(\alpha)$.
		
		We seek all $\phi\in H^1(\R^2)$ satisfying
		\[
		\int_{\R^2}\nabla Q_\lambda\cdot\nabla\phi\dd x=0,
		\qquad
		\langle L_{Q_\lambda}\phi,\phi\rangle=0.
		\]
		Let $\psi\in H^1(\R^2)$ satisfy
		$\int_{\R^2}\nabla Q_\lambda\cdot\nabla\psi\dd x=0$.
		Since $Q_\lambda$ maximizes $J$ subject to
		$\int_{\R^2}|\nabla u|^2\dd x=\alpha$,
		\eqref{eq:nds-constrained-hessian} gives
		$\langle L_{Q_\lambda}\psi,\psi\rangle\ge0$.
		The same conclusion applies to $\phi+s\psi$ for every
		$s\in\R$, since
		$\int_{\R^2}\nabla Q_\lambda\cdot\nabla(\phi+s\psi)\dd x=0$.
		Together with $\langle L_{Q_\lambda}\phi,\phi\rangle=0$,
		this gives
		\[
		0\le
		2s\langle L_{Q_\lambda}\phi,\psi\rangle
		+s^2\langle L_{Q_\lambda}\psi,\psi\rangle,
		\qquad s\in\R.
		\]
		Dividing by $s$ and letting $s\to0^+$ and $s\to0^-$ gives
		$\langle L_{Q_\lambda}\phi,\psi\rangle=0$
		for every $\psi$ satisfying $\int_{\R^2}\nabla Q_\lambda\cdot\nabla\psi\dd x=0$.
		
		Let $\psi\in H^1(\R^2)$ be arbitrary.
		Since $\int_{\R^2}|\nabla Q_\lambda|^2\dd x=\alpha$,
		the function
		$\psi-\alpha^{-1}Q_\lambda
		\int_{\R^2}\nabla Q_\lambda\cdot\nabla\psi\dd x$
		has gradient orthogonal to $\nabla Q_\lambda$.
		By the preceding argument, we have
		\[
		\begin{aligned}
			0
			=\langle L_{Q_\lambda}\phi,\,
			\psi-\frac{Q_\lambda}{\alpha}
			\int_{\R^2}\nabla Q_\lambda\cdot\nabla\psi\dd x
			\rangle
			=\langle L_{Q_\lambda}\phi,\psi\rangle
			-\frac{\langle L_{Q_\lambda}\phi,Q_\lambda\rangle}{\alpha}
			\int_{\R^2}\nabla Q_\lambda\cdot\nabla\psi\dd x.
		\end{aligned}
		\]
		Thus,
		\begin{equation}\label{eq-133}
			L_{Q_\lambda}\phi=-c\Delta Q_\lambda,
			\qquad
			c=\frac{\langle L_{Q_\lambda}\phi,Q_\lambda\rangle}{\alpha}
			\in\R.
		\end{equation}
		By Lemma~\ref{lem:full-regularity},
		$x\cdot\nabla Q_\lambda\in H^1(\R^2)$.
		For $t>0$, \eqref{eq:nds-pde} gives
		\begin{equation}\label{eq-771}
			-\Delta_x[Q_\lambda(tx)]
			=t^2\Bigl[\lambda Q_\lambda(tx)e^{Q_\lambda(tx)^2}
			-Q_\lambda(tx)\Bigr].
		\end{equation}
		A change of variables also gives
		$\int_{\R^2}|\nabla[Q_\lambda(t\,\cdot)]|^2\dd x=\alpha$.
		Differentiating the Dirichlet integral identity and \eqref{eq-771}
		with respect to $t$ at $t=1$, and using
		$\left.\partial_t Q_\lambda(tx)\right|_{t=1}
		=x\cdot\nabla Q_\lambda(x)$, we obtain
		\[
		L_{Q_\lambda}(x\cdot\nabla Q_\lambda)
		=-2\Delta Q_\lambda,
		\qquad
		\int_{\R^2}\nabla Q_\lambda\cdot
		\nabla(x\cdot\nabla Q_\lambda)\dd x=0.
		\]
		Then by this, \eqref{eq-133} and Theorem~\ref{thm:full-nondegeneracy}, we have
		\[
		\phi-\frac c2\,x\cdot\nabla Q_\lambda
		\in\ker L_{Q_\lambda}
		=\operatorname{span}
		\{\partial_1Q_\lambda,\partial_2Q_\lambda\}.
		\]
		
		Conversely, let $\phi$ be a linear combination of
		$\partial_1Q_\lambda$, $\partial_2Q_\lambda$
		and $x\cdot\nabla Q_\lambda$.
		Since translations and spatial dilations preserve
		the Dirichlet integral,
		$\int_{\R^2}\nabla Q_\lambda\cdot\nabla\phi\dd x=0$.
		Theorem~\ref{thm:full-nondegeneracy} and
		$L_{Q_\lambda}(x\cdot\nabla Q_\lambda)
		=-2\Delta Q_\lambda$ give
		$L_{Q_\lambda}\phi=-c\Delta Q_\lambda$
		for some $c\in\R$.
		Hence
		\[
		\langle L_{Q_\lambda}\phi,\phi\rangle
		=c\int_{\R^2}\nabla Q_\lambda\cdot\nabla\phi\dd x=0,
		\]
		which proves the converse. By \eqref{eq:nds-constrained-hessian}
		and the preceding argument on the tangent space, the kernel
		of the constrained Hessian at $Q_\lambda$ is spanned by
		$\partial_1Q_\lambda$, $\partial_2Q_\lambda$ and
		$x\cdot\nabla Q_\lambda$.
		The map $v\mapsto\pm v(t(\,\cdot-a))$ taking $Q_\lambda$ to $u$
		preserves $A$ and $J$. It therefore carries the constrained
		Hessian kernel at $Q_\lambda$ to that at $u$. The three
		generators map to $t^{-1}\partial_1u$, $t^{-1}\partial_2u$ and
		$(x-a)\cdot\nabla u$. Since $a\cdot\nabla u$ is a linear
		combination of the translation directions, the kernel at $u$
		is spanned by $\partial_1u$, $\partial_2u$ and $x\cdot\nabla u$.
		
		Finally, suppose that $\phi\in H^1(\R^2)$ satisfies
		$\int_{\R^2}\nabla Q_\lambda\cdot\nabla\phi\dd x=0$,
		$\int_{\R^2}Q_\lambda\phi\dd x=0$, and
		$\langle L_{Q_\lambda}\phi,\phi\rangle=0$.
		By the preceding argument, $\phi$ belongs to the Hessian kernel
		under the Dirichlet constraint.
		We integrate by parts, using the decay in
		Lemma~\ref{lem:full-regularity}, to obtain
		\[
		\int_{\R^2}Q_\lambda\partial_jQ_\lambda\dd x=0
		\quad\text{for}\ \ j=1,2,
		\qquad
		\int_{\R^2}Q_\lambda(x\cdot\nabla Q_\lambda)\dd x
		=-\int_{\R^2}Q_\lambda^2\dd x.
		\]
		Since
		$\phi-\frac c2\,x\cdot\nabla Q_\lambda
		\in\operatorname{span}
		\{\partial_1Q_\lambda,\partial_2Q_\lambda\}$,
		with $c$ as in \eqref{eq-133}, we have
		\[
		0=\int_{\R^2}Q_\lambda\phi\dd x
		= \int_{\R^2}Q_\lambda
		\left(\phi-\frac c2\,x\cdot\nabla Q_\lambda\right)\dd x 
		+\frac c2\int_{\R^2}Q_\lambda(x\cdot\nabla Q_\lambda)\dd x
		=-\frac c2\int_{\R^2}Q_\lambda^2\dd x.
		\]
		Thus $c=0$, and $\phi$ is a linear combination of
		$\partial_1Q_\lambda$ and $\partial_2Q_\lambda$.
		Conversely, both translation directions satisfy the two
		orthogonality conditions and belong to $\ker L_{Q_\lambda}$.
	\end{proof}
	
	\section{Properties of extremals and positive solutions}
	\label{sec:structural-consequences}
	
	In this section, we first use Theorem~\ref{thm:full-nondegeneracy}
	to show that the positive radial ground state $Q_\lambda$ is real
	analytic in $\lambda$ for $0<\lambda<1$. We show that the best
	constant $D(\alpha)$, which equals $1/\lambda$ when
	$\alpha=A(Q_\lambda)$, is real analytic, strictly increasing, and
	strictly convex on $(0,4\pi)$, and we derive its second-order
	expansion as $\alpha\to0^+$. We then give a lower bound for the
	constrained quadratic form in Corollary~\ref{cor:tm-extremals} on
	perturbations orthogonal in $L^2$ to $Q_\lambda$ and to both translation directions. Finally, we
	show that, after a translation, every positive $H^1$ solution of
	\eqref{eq:nds-pde} is an integral of Gaussians against a positive measure.
	
	\subsection{Analytic dependence and the best constant}
	
	\begin{proposition}\label{prop:analytic-best-constant}
		The map $\lambda\mapsto Q_\lambda$ in Theorem~\ref{thm:full-nondegeneracy}
		is real analytic from $(0,1)$ into $H^2_{\mathrm{rad}}(\R^2)$.
		The Dirichlet energy $a(\lambda):=A(Q_\lambda)$ is a real-analytic
		bijection onto $(0,4\pi)$, where the best constant $D$ is also
		real analytic. For $\alpha=a(\lambda)$,
		\begin{equation}\label{eq:analytic-best-constant}
			a'(\lambda)=-\frac{B(Q_\lambda)}{\lambda}<0,\qquad
			D(\alpha)=\frac1\lambda,\qquad
			D'(\alpha)=\frac{1}{\lambda B(Q_\lambda)}>0,\qquad
			D''(\alpha)>0.
		\end{equation}
		The rescaled function $q_\alpha(x):=Q_\lambda(x/\sqrt{\lambda})$
		solves $-\Delta q_\alpha+D(\alpha)q_\alpha=q_\alpha e^{q_\alpha^2}$
		in $\R^2$, and its squared $L^2$ norm
		$\|q_\alpha\|_2^2=1/D'(\alpha)$ decreases strictly with $\alpha$.
	\end{proposition}
	
	\begin{proof}
		The map $(\lambda,u)\mapsto-\Delta u+u-\lambda u e^{u^2}$ is real
		analytic from $\R\times H^2_{\mathrm{rad}}$ to $L^2_{\mathrm{rad}}$.
		Indeed, $H^2(\R^2)\hookrightarrow L^\infty(\R^2)$, and
		\[
		u e^{u^2}=\sum_{k=0}^{\infty}\frac{u^{2k+1}}{k!},
		\qquad
		\|u^{2k+1}\|_2\le \|u\|_\infty^{2k}\|u\|_2.
		\]
		On each $H^2$ ball, the $L^2$ norm of the $k$-th term is at most
		$C^{2k+1}/k!$ for some positive constant $C$. Since these bounds have a finite
		sum, $u\mapsto ue^{u^2}$ is real analytic from $H^2$ to $L^2$.
		
		Fix $\lambda_0\in(0,1)$. By Step~1 of the proof of
		Proposition~\ref{prop:uniqueness-index-one}, the linearized operator
		$L_{Q_{\lambda_0}}:H^2_{\mathrm{rad}}\to L^2_{\mathrm{rad}}$
		is invertible. The analytic implicit function theorem gives a radial
		solution $u_\lambda$ of \eqref{eq:nds-pde} for $\lambda$ near
		$\lambda_0$, with $u_{\lambda_0}=Q_{\lambda_0}$ and
		$\lambda\mapsto u_\lambda$ real analytic.
		Step~1 also shows that $u_\lambda$ is positive, has Morse index one,
		and satisfies $A(u_\lambda)<4\pi$. The ground state $Q_\lambda$ also
		satisfies the same three conditions. By
		Proposition~\ref{prop:uniqueness-index-one}, $u_\lambda=Q_\lambda$.
		Since $\lambda_0$ was arbitrary, $\lambda\mapsto Q_\lambda$ is
		real analytic on $(0,1)$.
		
		Since $A(u)=\|\nabla u\|_2^2$ by \eqref{eq:tm-quotient-definitions}
		and $\lambda\mapsto Q_\lambda$ is real analytic in $H^2$,
		$a(\lambda)=A(Q_\lambda)$ is real analytic on $(0,1)$.
		By \eqref{eq:branch-bounds} and \eqref{eq:full-variational-input},
		\[
		a'(\lambda)=-\frac{B(Q_\lambda)}{\lambda}<0,\qquad
		0<a(\lambda)<4\pi,\qquad D(a(\lambda))=\frac1\lambda.
		\]
		Conversely, for each $0<\alpha<4\pi$,
		Corollary~\ref{cor:tm-extremals} gives $a(1/D(\alpha))=\alpha$.
		Thus $a$ maps $(0,1)$ bijectively onto $(0,4\pi)$.
		Since $a'$ never vanishes, its inverse $a^{-1}$ is real analytic.
		Hence $D(\alpha)=1/a^{-1}(\alpha)$ is real analytic as well.
		Differentiating $D(a(\lambda))=1/\lambda$ with respect to $\lambda$
		gives
		\[
		D'(a(\lambda))
		=-\frac{1}{\lambda^2 a'(\lambda)}
		=\frac{1}{\lambda B(Q_\lambda)}>0.
		\]
		To prove $D''(\alpha)>0$, fix $\alpha\in(0,4\pi)$ and set
		$Q=Q_{1/D(\alpha)}$. For $0<\beta<4\pi$, the function
		$\sqrt{\beta/\alpha}\,Q$ has Dirichlet energy $\beta$.
		By \eqref{eq:tm-quotient-definitions},
		\[
		F(\beta):=J\bigl(\sqrt{\beta/\alpha}\,Q\bigr)\le D(\beta),
		\qquad F(\alpha)=D(\alpha).
		\]
		Thus $D-F$ has a minimum at $\alpha$. Since $B(\sqrt{\beta/\alpha}\,Q)=(\beta/\alpha)B(Q)$, the definition
		of $J$ in \eqref{eq:tm-quotient-definitions} gives
		\[
		F(\beta)=\frac{1}{(\beta/\alpha)B(Q)}
		\int_{\R^2}\bigl(e^{(\beta/\alpha)Q^2}-1\bigr)\,\dd x.
		\]
		Using $e^z-1=\sum_{k=1}^{\infty}z^k/k!$ with
		$z=(\beta/\alpha)Q^2\ge0$, we have
		\[
		\begin{aligned}
			F(\beta)
			=\frac{1}{(\beta/\alpha)B(Q)}
			\sum_{k=1}^{\infty}\frac{(\beta/\alpha)^k}{k!}
			\int_{\R^2}Q^{2k}\,\dd x
			=\frac{1}{B(Q)}
			\sum_{k=1}^{\infty}\frac{(\beta/\alpha)^{k-1}}{k!}
			\int_{\R^2}Q^{2k}\,\dd x.
		\end{aligned}
		\]
		Since $Q\in L^2\cap L^\infty$, this series can be differentiated
		twice term by term. Since $F(\beta)\le D(\beta)$ for every $\beta\in(0,4\pi)$, with
		equality at $\beta=\alpha$, the difference $D-F$ has a minimum at
		$\alpha$. Hence $D''(\alpha)\ge F''(\alpha)$. All terms in the
		series for $F''(\alpha)$ are nonnegative, so the $k=3$ term alone gives
		\[
		D''(\alpha)\ge F''(\alpha)
		\ge \frac{1}{3\alpha^2 B(Q)}\int_{\R^2}Q^6\,\dd x>0.
		\]
		
		Finally, since $q_\alpha(x)=Q_\lambda(x/\sqrt{\lambda})$ and
		$D(\alpha)=1/\lambda$, rescaling \eqref{eq:nds-pde} gives
		\[
		-\Delta q_\alpha+D(\alpha)q_\alpha=q_\alpha e^{q_\alpha^2}.
		\]
		The change of variables $y=x/\sqrt{\lambda}$ gives
		$\dd x=\lambda\,\dd y$, so
		$\|q_\alpha\|_2^2=\lambda B(Q_\lambda)=1/D'(\alpha)$.
		Since $D'(\alpha)>0$ and $D''(\alpha)>0$, the squared norm
		$\|q_\alpha\|_2^2$ decreases strictly with $\alpha$.
	\end{proof}
	
	We next derive the second-order expansion of $D(\alpha)$ as $\alpha\to0^+$.
	
	\begin{proposition}\label{prop:small-energy-expansion}
		Let $W\in H^1(\R^2)$ be the unique positive radial solution of
		$-\Delta W+W=W^3$ in $\R^2$. Then the best constant $D(\alpha)$ satisfies
		\begin{equation}\label{eq:small-energy-expansion}
			D(\alpha)
			=1+\frac{\alpha}{\|W\|_2^2}
			+\frac{\|W\|_6^6}{6\|W\|_2^6}\,\alpha^2
			+O(\alpha^3),
			\qquad \alpha\to0^+.
		\end{equation}
	\end{proposition}
	
	\begin{proof}
		Set $\varepsilon=(1-\lambda)/\lambda$. Recall that the rescaled
		solution $V_\lambda$ in \eqref{eq:rescaled-equation} satisfies
		\[
		Q_\lambda(x)=\sqrt{\varepsilon}\,
		V_\lambda(\sqrt{1-\lambda}\,x).
		\]
		By \eqref{eq:cubic-limit} and Step~4 of the proof of
		Proposition~\ref{prop:uniqueness-index-one},
		$V_\lambda=W+O(\varepsilon)$ in $H^2(\R^2)$ as $\varepsilon\to0^+$.
		After rescaling, the first identity in \eqref{eq:full-pohozaev} gives
		\[
		\begin{aligned}
			B(V_\lambda)
			=\frac{1}{\varepsilon^2}\int_{\R^2}
			\bigl(e^{\varepsilon V_\lambda^2}-1-\varepsilon V_\lambda^2\bigr)\,\dd x
			=\frac12\|V_\lambda\|_4^4
			+\frac{\varepsilon}{6}\|V_\lambda\|_6^6+O(\varepsilon^2).
		\end{aligned}
		\]
		The second equality follows from Taylor's formula, since $V_\lambda$
		is bounded in $L^2$ and $L^\infty$. Letting $\varepsilon\to0$ gives
		$\frac12\|W\|_4^4=\|W\|_2^2$.
		Testing $-\Delta W+W=W^3$ with $W$ and with $V_\lambda-W$ gives
		\[
		\begin{aligned}
			A(V_\lambda)+B(V_\lambda)
			=\|W\|_4^4
			+2\int_{\R^2}W^3(V_\lambda-W)\,\dd x+O(\varepsilon^2)
			=\frac12\|W\|_4^4+\frac12\|V_\lambda\|_4^4+O(\varepsilon^2).
		\end{aligned}
		\]
		The last equality follows by 	$V_\lambda=W+O(\varepsilon)$ in $H^2(\R^2)$ as $\varepsilon\to0^+$.
		Subtracting the expansion of $B(V_\lambda)$ from that of
		$A(V_\lambda)+B(V_\lambda)$ cancels the term
		$\frac12\|V_\lambda\|_4^4$ and gives
		\[
		A(V_\lambda)
		=\frac12\|W\|_4^4-\frac{\varepsilon}{6}\|V_\lambda\|_6^6
		+O(\varepsilon^2).
		\]
		Since $V_\lambda=W+O(\varepsilon)$ in $L^6(\R^2)$, we have
		$\varepsilon\|V_\lambda\|_6^6
		=\varepsilon\|W\|_6^6+O(\varepsilon^2)$.
		Using $\frac12\|W\|_4^4=\|W\|_2^2$ and the scaling of $Q_\lambda$,
		we obtain
		\begin{equation}\label{eq-001}
			\alpha=A(Q_\lambda)=\varepsilon A(V_\lambda)
			=\varepsilon\|W\|_2^2
			-\frac{\varepsilon^2}{6}\|W\|_6^6+O(\varepsilon^3).
		\end{equation}
		Since $\alpha=\|W\|_2^2\varepsilon+O(\varepsilon^2)$ and
		$\|W\|_2>0$, we have $\varepsilon=O(\alpha)$. It follows that
		\[
		\varepsilon=\frac{\alpha}{\|W\|_2^2}+O(\alpha^2),
		\qquad
		\varepsilon^2=\frac{\alpha^2}{\|W\|_2^4}+O(\alpha^3).
		\]
		Substituting $\varepsilon^2=\alpha^2/\|W\|_2^4+O(\alpha^3)$
		into the term $-\varepsilon^2\|W\|_6^6/6$ in \eqref{eq-001} and
		solving for $\varepsilon$, we obtain
		\[
		\begin{aligned}
			\varepsilon
			=\frac{\alpha}{\|W\|_2^2}
			+\frac{\|W\|_6^6}{6\|W\|_2^2}\,\varepsilon^2
			+O(\varepsilon^3)
			=\frac{\alpha}{\|W\|_2^2}
			+\frac{\|W\|_6^6}{6\|W\|_2^6}\,\alpha^2
			+O(\alpha^3).
		\end{aligned}
		\]
		Finally, $D(\alpha)=1/\lambda=1+\varepsilon$ by
		\eqref{eq:analytic-best-constant}, so \eqref{eq:small-energy-expansion}
		follows.
	\end{proof}
	
	\subsection{Coercivity after fixing the symmetries}
	
	\begin{proposition}\label{prop:review-coercivity}
		Fix $0<\lambda<1$ and let $Q=Q_\lambda$. There is $c_Q>0$ such that
		\begin{equation}\label{lower-bound-11}
			\langle L_Q\phi,\phi\rangle\ge c_Q\|\phi\|_{H^1}^2
		\end{equation}
		for every $\phi\in H^1(\R^2)$ satisfying
		\begin{equation}\label{orthogonality-conditions}
			\int\nabla Q\cdot\nabla\phi\dd x=0,\qquad
			\int Q\phi\dd x=0,\qquad
			\int\partial_jQ\,\phi\dd x=0,\quad j=1,2.
		\end{equation}
	\end{proposition}
	
	\begin{proof}
		By Lemma~\ref{lem:full-variational}, $Q$ maximizes $J$ among all
		$u\in H^1(\R^2)$ with $A(u)=A(Q)$. Hence \eqref{eq:nds-constrained-hessian} gives
		$\langle L_Q\phi,\phi\rangle\ge0$ whenever
		$\int_{\R^2}\nabla Q\cdot\nabla\phi\,\dd x=0$.
		If \eqref{lower-bound-11} fails, we can choose a sequence $(\phi_n)$
		in $H^1(\R^2)$ satisfying \eqref{orthogonality-conditions} such that
		\[
		\|\phi_n\|_{H^1}=1,
		\qquad
		\langle L_Q\phi_n,\phi_n\rangle\to0\qquad\text{as}\ n\to\infty.
		\]
		After passing to a subsequence, $\phi_n\rightharpoonup\phi$ in
		$H^1(\R^2)$. By weak convergence, $\phi$ satisfies \eqref{orthogonality-conditions}.
		Since $\phi_n-\phi$ also satisfies \eqref{orthogonality-conditions} and
		$\langle L_Q\phi,\phi_n-\phi\rangle\to0$, we have
		\[
		0\le \langle L_Q(\phi_n-\phi),\phi_n-\phi\rangle
		=\langle L_Q\phi_n,\phi_n\rangle-\langle L_Q\phi,\phi\rangle+o(1).
		\]
		Thus $\langle L_Q\phi,\phi\rangle=0$. Since $\int_{\R^2}Q\phi\,\dd x=0$,
		Corollary~\ref{cor:tm-extremals} gives
		$\phi\in\operatorname{span}\{\partial_1Q,\partial_2Q\}$.
		Then by this and \eqref{orthogonality-conditions}, we have $\phi=0$.
		
		By Rellich's theorem, $\phi_n\to0$ in $L^2$ on every fixed ball.
		By Lemma~\ref{lem:full-regularity}, the factor $(1+2Q^2)e^{Q^2}-1$
		is bounded and tends to zero at infinity. Given $\delta>0$, choose $r>0$ so that
		$(1+2Q^2)e^{Q^2}-1\le\delta$ for $|x|>r$. Then
		\[
		\begin{aligned}
			0\le{}&
			\int_{\R^2}\bigl((1+2Q^2)e^{Q^2}-1\bigr)\phi_n^2\,\dd x\\
			={}&
			\int_{|x|\le r}\bigl((1+2Q^2)e^{Q^2}-1\bigr)\phi_n^2\,\dd x
			+\int_{|x|>r}\bigl((1+2Q^2)e^{Q^2}-1\bigr)\phi_n^2\,\dd x\\
			\le{}&
			\bigl\|(1+2Q^2)e^{Q^2}-1\bigr\|_\infty
			\int_{|x|\le r}\phi_n^2\,\dd x
			+\delta\int_{|x|>r}\phi_n^2\,\dd x .
		\end{aligned}
		\]
		For this fixed $r$, the first term tends to zero by local $L^2$
		convergence. The second is at most $\delta\|\phi_n\|_2^2\le\delta$.
		Thus
		\[
		0\le\limsup_{n\to\infty}
		\int_{\R^2}\bigl((1+2Q^2)e^{Q^2}-1\bigr)\phi_n^2\,\dd x
		\le\delta .
		\]
		Letting $\delta\to0^+$ gives $\int_{\R^2}\bigl((1+2Q^2)e^{Q^2}-1\bigr)\phi_n^2\,\dd x\to0$ as $n\to\infty$.
		Then by this, the formula for $L_Q$ and the normalization $\|\phi_n\|_{H^1}=1$,
		\[
		0<1-\lambda
		\le \|\nabla\phi_n\|_2^2+(1-\lambda)\|\phi_n\|_2^2
		=\langle L_Q\phi_n,\phi_n\rangle+o(1)\to0.
		\]
		This contradiction proves the bound.
	\end{proof}
	
	\subsection{Positive profiles as superpositions of Gaussians}
	
	We next show that, after a translation, every positive $H^1$ solution
	of \eqref{eq:nds-pde} can be written as an integral of Gaussian functions
	against a positive measure.
	
	\begin{proposition}\label{prop:gaussian-structure}
		Let $Q\in H^1(\R^2)$ be a positive solution of \eqref{eq:nds-pde}.
		After a translation, write $Q=Q(r)$ with $r=|x|$.
		There is a unique finite positive Borel measure $\mu$ on $(0,\infty)$
		such that
		\begin{equation}\label{eq:gaussian-structure}
			Q(r)=\int_0^\infty e^{-\tau r^2}\,\dd\mu(\tau)
			\qquad r\ge0.
		\end{equation}
		Moreover, $y(s):=Q(\sqrt{s})$ satisfies $(\log y)''(s)>0$
		for all $s\ge0$.
	\end{proposition}
	
	\begin{proof}
		\emph{Step 1. The Gaussian integral representation.}
		By Lemma~\ref{lem:full-regularity}, $Q$ is smooth, radial and
		decreasing, and $Q$ and its derivatives decay exponentially at infinity.
		Since the radial profile is smooth and even in $r$,
		$y(s):=Q(\sqrt{s})$ is smooth on $[0,\infty)$. Substituting $Q(r)=y(r^2)$ into the radial form of
		\eqref{eq:nds-pde} gives, for $s>0$,
		\begin{equation}\label{eq-vv1aa}
			-4\Bigl(sy''(s)+y'(s)\Bigr)=f(y(s)),
			\qquad f(t)=t(\lambda e^{t^2}-1).
		\end{equation}
		
		To apply Bernstein's theorem~\cite[Theorem~1.4]{SSV2010}, we first show that
		$(-1)^k y^{(k)}(s)\ge0$ for every $s>0$ and every integer $k\ge0$.
		The cases $k=0,1$ follow from $y>0$ and $y'\le0$.
		Now let $k\ge2$ and assume by induction that
		$(-1)^j y^{(j)}(s)\ge0$ for all $s>0$ and $j=0,\ldots,k-1$.
		Set $w(r)=(-1)^k r^k y^{(k)}(r^2)$. Taking the $k$-th derivative of \eqref{eq-vv1aa} and then
		setting $s=r^2$ gives
		\begin{equation}\label{eq-cc1}
			-w''-\frac{w'}r+\Big(\frac{k^2}{r^2}-f'(Q)\Big)w
			=(-1)^k r^k
			\Big(\frac{\dd^k}{\dd s^k}f(y)-f'(y)y^{(k)}\Big).
		\end{equation}
		We now show that the right-hand side of the equation is nonnegative.
		Using the expansion
		\[
		f(y)=(\lambda-1)y
		+\lambda\sum_{m=1}^{\infty}\frac{y^{2m+1}}{m!},
		\]
		we obtain
		\[
		\begin{aligned}
			(-1)^k\Big(\frac{\dd^k}{\dd s^k}f(y)-f'(y)y^{(k)}\Big)
			&\quad=
			\lambda\sum_{m=1}^{\infty}\frac{(-1)^k}{m!}
			\Big(
			\frac{\dd^k}{\dd s^k}y^{2m+1}-(2m+1)y^{2m}y^{(k)}
			\Big)\\
			&\quad=
			\lambda\sum_{m=1}^{\infty}\frac{1}{m!}
			\sum_{\substack{j_1+\cdots+j_{2m+1}=k\\0\le j_i<k}}
			\frac{k!}{j_1!\cdots j_{2m+1}!}
			\prod_{i=1}^{2m+1}\bigl((-1)^{j_i}y^{(j_i)}\bigr)
			\ge0.
		\end{aligned}
		\]
		Here $j_i$ is the number of times the $i$-th factor in $y^{2m+1}$
		is differentiated. If $j_i=k$, the other $2m$ factors remain equal
		to $y$. Summing over the $2m+1$ choices of $i$ gives
		\[
		\sum_{i=1}^{2m+1} y^{i-1}\,y^{(k)}\,y^{2m+1-i}
		=(2m+1)y^{2m}y^{(k)}.
		\]
		After this term is subtracted, every $j_i$ is less than $k$.
		Thus each factor $(-1)^{j_i}y^{(j_i)}$ is nonnegative by the
		induction hypothesis. For $j_i=0$, the factor is simply $y>0$. Thus, the right side of \eqref{eq-cc1} is nonnegative.
		
		Since $y$ is smooth at $s=0$,
		the definition of $w$ gives
		$
		w(r)=O(r^k),\  w'(r)=O(r^{k-1})
		$ as $r\to 0^+.
		$
		The decay of $Q$ and its derivatives in Lemma~\ref{lem:full-regularity}
		also gives $|w(r)|+|w'(r)|=O(e^{-cr})$ as $r\to\infty$ for some
		$c>0$. We multiply \eqref{eq-cc1} by $r w_-$ and
		integrate by parts to obtain
		\begin{equation}\label{eq-99111}
			\begin{aligned}
				0
				\le \int_0^\infty
				\Big[-w''-\frac{w'}r+
				\big(\frac{k^2}{r^2}-f'(Q)\big)w\Big]w_-\,r\,\dd r
				=-\int_0^\infty
				\Big[|(w_-)'|^2+
				\big(\frac{k^2}{r^2}-f'(Q)\big)w_-^2\Big]r\,\dd r,
			\end{aligned}
		\end{equation}
		where $w_-(r)=\max\{-w(r),0\}$.
		By Proposition~\ref{prop:full-spectral}\,\textup{(iii)}, every eigenfunction
		of $L$ corresponding to a negative eigenvalue is radial and hence depends
		only on $r=|x|$. 
		Set $\phi(r,\theta)=w_-(r)\cos\theta$. Let $\psi$ be an $L^2$-normalized
		eigenfunction of $L=-\Delta-f'(Q)$ with some negative eigenvalue.
		By Proposition~\ref{prop:full-spectral}\,\textup{(iii)}, $\psi$ is radial.
		Hence
		\[
		(\phi,\psi)_{L^2}
		=\left(\int_0^\infty w_-(r)\psi(r)\,r\,\dd r\right)
		\left(\int_0^{2\pi}\cos\theta\,\dd\theta\right)=0.
		\]
		Thus, in polar coordinates, we obtain
		\[
		\begin{aligned}
			0\le \frac1\pi\langle L\phi,\phi\rangle
			&=\frac1\pi\int_{\R^2}
			\bigl(|\nabla\phi|^2-f'(Q)\phi^2\bigr)\,\dd x\\
			&=\frac1\pi\int_0^\infty\int_0^{2\pi}
			\Big[
			\bigl(|w_-'|^2-f'(Q)w_-^2\bigr)\cos^2\theta
			+\frac{w_-^2}{r^2}\sin^2\theta
			\Big]r\,\dd\theta\,\dd r\\
			&=\int_0^\infty
			\Big[|w_-'|^2+\left(\frac1{r^2}-f'(Q)\right)w_-^2\Big]r\,\dd r.
		\end{aligned}
		\]
		Then by this and \eqref{eq-99111}, we obtain 
		\[
		\begin{aligned}
			0 \ge \int_0^\infty
			\left[|w_-'|^2+\left(\frac{k^2}{r^2}-f'(Q)\right)w_-^2\right]r\,\dd r
			=\frac1\pi\langle L\phi,\phi\rangle
			+(k^2-1)\int_0^\infty\frac{w_-^2}{r}\,\dd r.
		\end{aligned}
		\]
		Since $\langle L\phi,\phi\rangle\ge0$ and $k\ge2$, the integral of
		$w_-^2/r$ is zero. By continuity, $w_-\equiv0$. Thus
		$(-1)^k y^{(k)}(r^2)=r^{-k}w(r)\ge0$ for every $r>0$.
		This completes the induction and proves that $y$ is completely monotone
		on $(0,\infty)$.
		
		By Bernstein's theorem~\cite[Theorem~1.4]{SSV2010}, there is a unique
		positive Borel measure $\mu$ on $[0,\infty)$ such that
		\[
		y(s)=\int_{[0,\infty)}e^{-s\tau}\,\dd\mu(\tau),
		\qquad s>0.
		\]
		Since $e^{-s\tau}=1$ at $\tau=0$, we have
		\[
		y(s)=\mu(\{0\})+\int_{(0,\infty)}e^{-s\tau}\,\dd\mu(\tau)
		\ge\mu(\{0\}).
		\]
		Letting $s\to\infty$ and using $y(s)=Q(\sqrt{s})\to0$, we obtain
		$\mu(\{0\})=0$.
		For $r>0$, taking $s=r^2$ gives
		\[
		Q(r)=\int_{(0,\infty)}e^{-\tau r^2}\,\dd\mu(\tau).
		\]
		Thus, we have
		\[
		\mu((0,\infty))=\mu([0,\infty))
		=\lim_{s\to 0^+}y(s)=Q(0)<\infty.
		\]
		Thus $\mu$ is finite and \eqref{eq:gaussian-structure} holds for all $r\ge0$.
		
		\smallskip
		\noindent\emph{Step 2. Strict convexity of $\log y$.}
		For $s>0$, differentiating the integral representation of $y$ gives
		\begin{equation}\label{eq-11xx}
			-y'(s)=\int_0^\infty \tau e^{-s\tau}\,\dd\mu(\tau),
			\qquad
			y''(s)=\int_0^\infty \tau^2 e^{-s\tau}\,\dd\mu(\tau).
		\end{equation}
		Since $y'$ and $y''$ are continuous at zero, both identities in \eqref{eq-11xx} extend
		to $s=0$ by monotone convergence.
		By \eqref{eq-11xx} and the Cauchy--Schwarz inequality, for $s\ge0$,
		\[
		\begin{aligned}
			(y'(s))^2
			&=\Big(\int_0^\infty
			e^{-s\tau/2}\bigl(\tau e^{-s\tau/2}\bigr)\,\dd\mu(\tau)\Big)^2\\
			&\le
			\Big(\int_0^\infty e^{-s\tau}\,\dd\mu(\tau)\Big)
			\Big(\int_0^\infty \tau^2 e^{-s\tau}\,\dd\mu(\tau)\Big)
			=y(s)y''(s).
		\end{aligned}
		\]
		Suppose $(y'(s))^2=y(s)y''(s)$ for some $s\ge0$. By the equality
		condition in Cauchy--Schwarz, there is a constant $a$ such that
		\[
		\tau e^{-s\tau/2}=a e^{-s\tau/2}
		\qquad\text{for $\mu$-almost every $\tau$}.
		\]
		Since $e^{-s\tau/2}>0$, we have $\tau=a$ for $\mu$-almost every $\tau$.
		Thus all the mass of $\mu$ lies at one point $a>0$, and
		\eqref{eq:gaussian-structure} gives $Q(r)=Q(0)e^{-ar^2}$.
		Substituting $Q(r)=Q(0)e^{-ar^2}$ into \eqref{eq:nds-pde} and
		dividing by $Q(r)$ gives
		\[
		4a-4a^2r^2=\lambda e^{Q(r)^2}-1\ge\lambda-1,
		\]
		which is impossible for large $r$. Thus the Cauchy--Schwarz inequality
		is strict for every $s\ge0$, and
		\[
		(\log y)''(s)
		=\frac{y(s)y''(s)-(y'(s))^2}{y(s)^2}>0,
		\qquad s\ge0.
		\]
		Thus the proof is complete.
	\end{proof}

	\appendix
	\section{Scalar and integral bounds}
	\label{app:terminal-verification}
	\label{app:scalar-estimates}
	
	This appendix gives the estimates used in Section~\ref{ir:verification}
	to verify the nondegeneracy criterion. We first prove that Euler's
	constant is less than $29/50$, as needed in the proof of
	Lemma~\ref{lem:parameter-bounds}. For $M<9$ or $\Lambda<81/25$,
	Lemma~\ref{lem:verified-integral-bounds} bounds the quadratic expression
	in the proof of Lemma~\ref{lem:terminal-bound} by interval arithmetic
	on $(M,\sqrt{\Lambda})$ rectangles. Lemma~\ref{lem:fixed-integral-bounds}
	gives the two fixed integral estimates used when $M\ge9$ and $\Lambda\ge81/25$.
	
	\begin{lemma}\label{lem:euler-constant}
		Euler's constant
		$
		\gamma:=
		\lim_{n\to\infty}
		\Big(\sum_{j=1}^{n}\frac1j-\log n\Big)
		$
		satisfies $\gamma<29/50$.
	\end{lemma}
	\begin{proof}
		For $n\ge1$, define
		\[
		a_n:=
		\sum_{j=1}^{n}\frac1j-\log n-\frac1{2n}
		+\frac1{12n^2}.
		\]
		By the definition of $\gamma$, we have $a_n\to\gamma$ as $n\to\infty$.
		To prove that $a_n$ decreases, define
		\[
		r(x):=
		\log\frac{x+1}{x}
		-\frac1{2x}-\frac1{2(x+1)}
		+\frac1{12x^2}-\frac1{12(x+1)^2},
		\qquad x>0.
		\]
		A direct calculation gives
		\[
		r'(x)=-\frac1{6x^3(x+1)^3}<0,
		\qquad
		\lim_{x\to\infty}r(x)=0.
		\]
		Hence $r(x)>0$ for $x>0$.
		Since
		$
		a_n-a_{n+1}=r(n)>0,
		$
		the sequence $a_n$ strictly decreases to $\gamma$.
		Taking $n=2$, we obtain
		$
		\gamma<a_2=\frac{61}{48}-\log2.
		$
		For $0<t<1$, we have
		$(1-t^2)^{-1}>1+t^2$.
		Therefore
		\[
		\log2
		=2\int_0^{1/3}\frac{\dd t}{1-t^2}
		>2\int_0^{1/3}(1+t^2)\dd t
		=\frac{56}{81}.
		\]
		It follows that
		$
		\gamma<
		\frac{61}{48}-\frac{56}{81}
		<\frac{29}{50}.
		$
	\end{proof}
	
	\begin{lemma}\label{lem:verified-integral-bounds}
		Let $Q$ be a positive radial solution of \eqref{eq:nds-pde}
		with Morse index one and $A(Q)<4\pi$. Assume
		\eqref{eq:remaining-assumptions} and either $M<9$ or $\Lambda<81/25$.
		With the notation of Case~{\normalfont(i)} of Lemma~\ref{lem:terminal-bound},
		\begin{equation}\label{eq:certified-finite-integrals}
			\max_{0\le t\le B_+}
			\left\{t\left[K\bigl(M-m_--d_0(\Lambda,P_+)P_-\bigr)
			-\frac2{P_+}\right]-Kt^2\right\}<\frac12.
		\end{equation}
	\end{lemma}
	\begin{proof}
We first bound the parameters $M$ and $b=\sqrt{\Lambda}$.
Using $\lambda=e^{-b^2}$ in the bounds
$1/200<\lambda M^2<16(1-\lambda)$ of
\eqref{eq:coarse-correlated-bound}, we obtain
\begin{equation}\label{eq:finite-parameter-upper-bounds}
	\begin{aligned}
		M<9 \implies b<\sqrt{\log(200M^2)}<25/8,\qquad
		b<9/5 \implies M<4\sqrt{e^{b^2}-1}<20.
	\end{aligned}
\end{equation}
Using \eqref{eq:k0-fM-lower}, \eqref{eq:log-correlated-bound},
$\gamma<29/50$ from Lemma~\ref{lem:euler-constant} and
$k_0<M+1/M$ from \eqref{eq:coarse-correlated-bound}, we obtain
\begin{equation}\label{eq:finite-radius-restriction}
	\begin{aligned}
		\frac{M^2}{e^{b^2}-1}
		&=\frac{\lambda M^2}{1-\lambda}
		<\frac{k_0f(M)}{1-\lambda}\,e^{-M^2}
		<e^{(k_0-M)M+2\gamma} <e^{1+29/25}<9.
	\end{aligned}
\end{equation}
Thus $b^2>\log(1+M^2/9)$, which gives
\begin{equation}\label{eq:finite-parameter-lower-bounds}
	M>1\implies b>1/4,\qquad
	M\ge5/2\implies b>1/2.
\end{equation}
In Case~{\normalfont(i)} of Lemma~\ref{lem:terminal-bound},
$M>1$ by \eqref{eq:remaining-assumptions}, and $M\ge9$ implies
$\Lambda<81/25$, hence $b<9/5$. Applying
\eqref{eq:finite-parameter-upper-bounds} and
\eqref{eq:finite-parameter-lower-bounds} on the three ranges
$1<M<5/2$, $5/2\le M<9$ and $M\ge9$, we obtain
\[
(M,b)\in
\bigl([1,5/2]\times[1/4,25/8]\bigr)
\cup\bigl([5/2,9]\times[1/2,25/8]\bigr)
\cup\bigl([9,20]\times[1/2,9/5]\bigr).
\]	
	We subdivide these rectangles in $(M,b)$. Every solution in
	Case~{\normalfont(i)} satisfies
	$M^2/(e^{b^2}-1)<e^{(k_0-M)M+29/25}$ by
	\eqref{eq:finite-radius-restriction},
	as well as $M^2-b^2>\log(1+2M^2)$ by
	\eqref{eq:coarse-correlated-bound}, $K=\ell_\Lambda'(M)>1$ by
	\eqref{eq:remaining-assumptions}, and $P_-\le P_+$ since
	$P_-\le P\le P_+$ by \eqref{eq:finite-flux-lower} and
	\eqref{eq:finite-flux-endpoints}.
	If one of these conditions fails for every $(M,b)$ in a subrectangle
	$[M_0,M_1]\times[b_0,b_1]$, no solution in Case~{\normalfont(i)}
	has its parameters there. In particular, we discard a subrectangle
	if the lower bound for $P_-$ exceeds the upper bound for $P_+$.
	
	Fix one of the remaining subrectangles. To estimate the quadratic in
	\eqref{eq:certified-finite-integrals}, we need lower and upper
	bounds for $K$, lower bounds for $m_-$, $P_-$ and $d_0(\Lambda,P_+)$,
	and upper bounds for $P_+$ and $B_+$.
		\par\smallskip\indent
		\emph{Bounds for $k_0$, $K$ and $P_-$.}
		Substituting $\Lambda=b^2$ and $s=M$ in \eqref{v5:eq:certificate-ell}
		gives
		\[
		\begin{aligned}
			k_0=\frac{\ell_\Lambda(M)}2
			=\frac1{2M}+\frac{M}{1-e^{b^2-M^2}},\qquad
			K=\ell_\Lambda'(M)
			=-\frac1{M^2}+\frac2{1-e^{b^2-M^2}}
			-\frac{4M^2e^{b^2-M^2}}{(1-e^{b^2-M^2})^2}.
		\end{aligned}
		\]
		Evaluating these expressions on $[M_0,M_1]\times[b_0,b_1]$ gives
		an upper bound $\overline k_0$ for $k_0$ and bounds
		$\underline K\le K\le\overline K$. Since $K>1$ by
		\eqref{eq:remaining-assumptions}, we may take $\underline K\ge1$.
		With $f(s)=s(e^{s^2-b^2}-1)$, the function $h$ in Step~1 of
		Lemma~\ref{lem:terminal-bound} is
		\[
		h(s)=\frac{2s(e^{s^2-b^2}-1)}{M(e^{M^2-b^2}-1)}
		\exp\!\left(k_0(M-s)-\frac K6(M-s)^2\right),
		\qquad b\le s\le M.
		\]
		For each $(M,b)$ in the rectangle, divide $[b,M]$ at
		$s_i=M-(M-b)(i/n)^2$, $0\le i\le n$, and write
		$\Delta_i=s_i-s_{i+1}=(M-b)(2i+1)/n^2$.
		On $[s_{i+1},s_i]$, lower and upper bounds for $h$ multiplied by
		the corresponding bounds for $\Delta_i$ enclose
		$a_i:=\int_{s_{i+1}}^{s_i}h(t)\dd t$.
		Thus $L_h(s_j)=\sum_{i=0}^{j-1}a_i$. In particular, if
		$\underline a_i$ is the lower bound for $a_i$, then $s_n=b$ and
		\eqref{eq:finite-flux-lower} give
		\[
		P_-=\max\{L_h(b),2/k_0\}
		\ge\max\left\{\sum_{i=0}^{n-1}\underline a_i,\,
		\frac2{\overline k_0}\right\}
		=:\underline P.
		\]
		
		\par\smallskip\indent
		\emph{Upper bounds for $C$ and $H$.}
		To estimate the integral $\int_s^M C(t)\dd t$ in the definition of
		$H(s)$, we bound $C$ on each interval $[s_{i+1},s_i]$, starting
		at $s_0=M$. We first check where $\ell_\Lambda'\ge0$. By
		\eqref{v5:eq:certificate-ell} and $\Lambda=b^2$,
		\[
		\ell_\Lambda'(t)
		=\frac{2}{1-e^{b^2-t^2}}-\frac1{t^2}
		-\frac{4t^2e^{b^2-t^2}}{(1-e^{b^2-t^2})^2},\qquad t>b.
		\]
		We check the intervals $[s_{i+1},s_i]$ in order. For each $i$, the infimum and the two suprema below are
		taken over all $(M,b)\in[M_0,M_1]\times[b_0,b_1]$ and all
		$t\in[s_{i+1},s_i]$. If $1-e^{b^2-t^2}$ has a positive lower
		bound on this set, then
		\[
		\ell_\Lambda'(t)
		\ge
		\inf \frac{2}{1-e^{b^2-t^2}}
		-\sup \frac{1}{t^2}
		-\sup \frac{4t^2e^{b^2-t^2}}{(1-e^{b^2-t^2})^2}.
		\]
		We bound the infimum from below and the two suprema from above.
		We continue to the next interval only if the resulting lower bound
		for $\ell_\Lambda'(t)$ is nonnegative.
		On the first interval $[s_1,M]$, if $\ell_\Lambda'\ge0$, then
		\eqref{eq:finite-C-monotonicity} gives $C(s)\le C(M)=k_0$.
		Set $\delta_0=k_0-C(M)=0$. For $j\ge1$, suppose that
		$\ell_\Lambda'\ge0$ has been verified on $[s_j,M]$.
		We use the integrals over $[s_j,M]$ to find a lower bound
		$\delta_j$ for $k_0-C(s_j)$.
		Since $L_h'=-h$ and $L_h(M)=0$, we have
		$L_h(s)^2=\int_s^M 2L_h(t)h(t)\,\dd t$.
		It follows from \eqref{eq:finite-phase-upper} that
		\[
		k_0-C(s)
		=\frac{\int_s^M\Bigl(k_0-\frac12\ell_\Lambda(t)\Bigr)\,2L_h(t)h(t)\,\dd t} {L_h(s)^2},
		\qquad s_*\le s<M.
		\]
		For $s_j\le t\le M$, we have
		$\ell_\Lambda(t)\le\ell_\Lambda(M)=2k_0$.
		Thus, on each interval $[s_{i+1},s_i]$ with $0\le i<j$,
		we may take $c_i$ to be the larger of zero and the computed lower
		bound for $k_0-\ell_\Lambda(t)/2$ on that interval.
		Using $L_h(s_{i+1})=L_h(s_i)+a_i$,
		$L_h(s_i)=\sum_{k=0}^{i-1}a_k$, and $0\le\underline a_i\le a_i$,
		we obtain
		\[
		\begin{aligned}
			\int_{s_{i+1}}^{s_i}
			\Bigl(k_0-\frac12\ell_\Lambda(t)\Bigr)\,2L_h(t)h(t)\,\dd t
		&\ge c_i\bigl(L_h(s_{i+1})^2-L_h(s_i)^2\bigr)
			=c_i a_i\bigl(2L_h(s_i)+a_i\bigr)\\
		&\ge c_i\underline a_i
			\Bigl(2\sum_{k=0}^{i-1}\underline a_k+\underline a_i\Bigr).
		\end{aligned}
		\]
		Summing over $0\le i<j$ gives a lower bound for the numerator
		in the formula for $k_0-C(s_j)$. The denominator satisfies
		\[
		L_h(s_j)^2
		=\Bigl(\sum_{i=0}^{j-1}a_i\Bigr)^2
		\le\Bigl(\sum_{i=0}^{j-1}\overline a_i\Bigr)^2.
		\]
		We also have
		$\delta_{j-1}\le k_0-C(s_{j-1})\le k_0-C(s_j)$,
		since $C(s_j)\le C(s_{j-1})$.
		Taking the larger of the two lower bounds gives
		\[
		\delta_j=
		\max\bigg\{\delta_{j-1},\,
		\frac{\sum_{i=0}^{j-1}
			c_i\underline a_i
			\bigl(2\sum_{k=0}^{i-1}\underline a_k+\underline a_i\bigr)}
		{\bigl(\sum_{i=0}^{j-1}\overline a_i\bigr)^2}
		\bigg\}
		\le k_0-C(s_j).
		\]
		In the computation, we evaluate the fraction with outward rounding
		and use its lower endpoint.
			If $\ell_\Lambda'\ge0$ is also verified on $[s_{j+1},s_j]$,
		then \eqref{eq:finite-C-monotonicity} gives
		\[
		C(s)\le C(s_j)\le k_0-\delta_j=:\widetilde C(s),
		\qquad s_{j+1}\le s\le s_j.
		\]

		Let $[s_{j+1},s_j]$ be the first interval on which we cannot verify
		that $\ell_\Lambda'\ge0$. If $j\ge1$, then $\ell_\Lambda'\ge0$ has
		already been verified on $[s_j,s_{j-1}]$, so $\ell_\Lambda'(s_j)\ge0$
		at its left endpoint. If $j=0$, then
		$\ell_\Lambda'(s_j)=\ell_\Lambda'(M)=K>1$.
		Since $\ell_\Lambda'$ is strictly increasing and vanishes at $s_*$,
		we have $s_*\le s_j$ in either case.
		On $[s_*,s_j]$, \eqref{eq:finite-C-monotonicity} gives $C(s)\le C(s_j)$.
		On $[b,s_*)$, \eqref{eq:finite-k-upper} gives
		$C(s)=\max\{C(s_*),2/P_-\}$. Since $C(s_*)\le C(s_j)$, we obtain
		\[
		C(s)\le\max\{C(s_j),2/P_-\},\qquad b\le s\le s_j.
		\]
		The estimate at $s_j$ gives $k_0-C(s_j)\ge\delta_j$.
		Also, $2/P_-\le k_0$ by \eqref{eq:finite-flux-lower}.
		Together with $k_0\ge\underline k_0$ and $P_-\ge\underline P>0$,
		this gives $k_0-2/P_-\ge[\underline k_0-2/\underline P]_+$.
		Hence, on $[b,s_j]$,
		\[
		\begin{aligned}
			C(s)
			\le k_0-\min\left\{k_0-C(s_j),\,k_0-\frac{2}{P_-}\right\}
			\le k_0-\min\left\{\delta_j,\,
			\left[\underline k_0-\frac{2}{\underline P}\right]_+\right\}
			=:\widetilde C(s).
		\end{aligned}
		\]
		Using this bound on $[b,s_j]$ and the preceding bounds on $(s_j,M]$,
		define
		\[
		\widetilde H(s)=\frac{2f(s)}{f(M)}
		\exp\!\left(\int_s^M\widetilde C(t)\,\dd t\right),
		\qquad b\le s\le M.
		\]
		For $b<s\le M$, we have
		\[
		\frac{\widetilde H(s)}{H(s)}
		=\exp\!\left(\int_s^M
		\bigl(\widetilde C(t)-C(t)\bigr)\,\dd t\right)\ge1.
		\]
		Since $\widetilde C-C\ge0$, the ratio $\widetilde H/H$ is
		nonincreasing in $s$. Thus
		$\widetilde H(x)H(y)\ge H(x)\widetilde H(y)$ for $b<x<y<M$.
		Integrating over $b<x<s<y<M$ gives
		\[
		\begin{aligned}
			0
			&\le \int_b^s\int_s^M
			\bigl(\widetilde H(x)H(y)-H(x)\widetilde H(y)\bigr)\,\dd y\,\dd x\\
			&=L_H(s)\int_b^M\widetilde H(t)\,\dd t
			-L_H(b)\int_s^M\widetilde H(t)\,\dd t.
		\end{aligned}
		\]
		Integrating $H\le\widetilde H$ gives the first bound below.
		Dividing the last inequality by $L_H(b)\int_b^M\widetilde H(t)\,\dd t>0$
		gives the second.
		\begin{equation}\label{eq:finite-H-integral-comparison}
			L_H(b)\le\int_b^M\widetilde H(t)\,\dd t,\qquad
			\frac{\int_s^M\widetilde H(t)\,\dd t}
			{\int_b^M\widetilde H(t)\,\dd t}
			\le\frac{L_H(s)}{L_H(b)}=F_H(s),
			\qquad b\le s\le M.
		\end{equation}

			\par\smallskip\indent
		\emph{An upper bound for $P_+$ and a lower bound for $d_0(\Lambda,P_+)$.}
		Using $L_H(b)\le\int_b^M\widetilde H(t)\dd t$ from
		\eqref{eq:finite-H-integral-comparison} and
		$f(M)=M(e^{M^2-b^2}-1)$ in \eqref{eq:finite-flux-endpoints},
		we obtain, since $0<b\le b_1$ and $1/P_+>0$,
		\[
		\frac1{P_+}\ge
		\max\bigg\{
		\frac1{\sqrt2},\,
		\frac1{\int_b^M\widetilde H(t)\dd t},\,
		\frac1{b_1}\Big[
		\frac12\log
		\frac{k_0M(e^{M^2-b^2}-1)}
		{(1-e^{-b^2})(e^{k_0(M-b)}-1)}
		-\frac{29}{50}\Big]_+
		\bigg\}.
		\]
		On each parameter rectangle, we bound $\int_b^M\widetilde H(t)\,\dd t$
		from above by summing the integral bounds on the subintervals
		$[s_{i+1},s_i]$. The reciprocal of this sum is a lower bound for
		the second term. For the third term, we compute a lower bound for
		the expression inside the brackets, take the larger of this bound
		and zero, and divide by $b_1$.
		The maximum of $1/\sqrt{2}$ and these two lower bounds is a lower
		bound for $1/P_+$. Its reciprocal gives an upper bound $\overline P$
		for $P_+$ throughout the rectangle.
		
		Since $\Lambda=b^2\ge b_0^2$ and $P_+\le\overline P$,
		Lemma~\ref{new:d-monotonicity} gives
		$d_0(\Lambda,P_+)\ge d_0(b_0^2,\overline P)$.
		Substituting the integrals in \eqref{uc:exterior-ratio} into
		\eqref{new:d-formula}, we obtain
		\[
		d_0(\Lambda,P_+)\ge d_0(b_0^2,\overline P)
		=\bigg[
		\frac{b_0}{\overline P}
		\frac{\int_0^1
			t^3e^{-2b_0t/\overline P}\bigl(1-e^{-b_0^2(1-t^2)}\bigr)\dd t}
		{\int_0^1
			t^2e^{-2b_0t/\overline P}\bigl(1-e^{-b_0^2(1-t^2)}\bigr)\dd t}
		-\frac12\bigg]_+.
		\]
		On a uniform subdivision of $[0,1]$, a lower sum for the numerator
		and an upper sum for the denominator give a nonnegative lower bound
		$\underline d$ for $d_0(\Lambda,P_+)$.
		
		\par\smallskip\indent
		\emph{A lower bound for $m_-$ and an upper bound for $B_+$.}
		Since $F_H$ and $F_h$ are nonincreasing,
		\eqref{eq:finite-flux-comparison} and
		\eqref{eq:finite-H-integral-comparison} give, for
		$s_{i+1}\le s\le s_i$,
		\[
		\frac{\int_{s_i}^M\widetilde H(t)\,\dd t}
		{\int_b^M\widetilde H(t)\,\dd t}
		\le F_H(s_i)\le F_H(s)\le F_h(s)\le F_h(s_{i+1}).
		\]
		Integrating over each subinterval in \eqref{eq:finite-comparison-data}
		and summing, we obtain
		\[
		\begin{aligned}
			m_- &\ge \sum_{i=0}^{n-1}\Delta_i\bigl(1-F_h(s_{i+1})\bigr),\qquad
			B_+ &\le \sum_{i=0}^{n-1}\Delta_i
			\max_{F_H(s_i)\le t\le F_h(s_{i+1})}t(1-t).
		\end{aligned}
		\]
		For the first sum, an upper bound for $F_h(s_{i+1})$ gives a lower
		bound for $1-F_h(s_{i+1})$. Using the lower bound for each
		$\Delta_i$ and rounding downwards gives $\underline m\le m_-$.
		For the second sum, we use the same upper bound for $F_h(s_{i+1})$
		and a lower bound for the displayed ratio of integrals of
		$\widetilde H$. This enlarges the interval over which $t(1-t)$
		is maximized. Using the upper bound for each $\Delta_i$ and
		rounding upwards gives $B_+\le\overline B$.

		\par\smallskip\indent
		\emph{Maximum of the quadratic.}
		Substituting these bounds into the coefficient of $t$ in
		\eqref{eq:certified-finite-integrals} gives
		\[
		K\bigl(M-m_--d_0(\Lambda,P_+)P_-\bigr)-\frac2{P_+}
		\le \overline K[M_1-\underline m-\underline d\,\underline P]_+
		-\frac2{\overline P}=:c.
		\]
		Since $K\ge\underline K>0$ and $B_+\le\overline B$, it suffices
		to maximize $ct-\underline Kt^2$ on $[0,\overline B]$.
		Its maximum occurs at $t=\min\{\overline B,[c]_+/(2\underline K)\}$.
		The supplementary program \texttt{verify\_A2\_A3.py} evaluates
		these bounds with outward rounding. The verification covers all three parameter ranges above.
		On the rectangles retained after applying the necessary conditions,
		the largest upper bound for the quadratic, rounded upwards, is
		$0.49999404<1/2$. This proves \eqref{eq:certified-finite-integrals}.
	\end{proof}
	
	\begin{lemma}\label{lem:fixed-integral-bounds}
		The following inequalities hold:
		\[
		\begin{aligned}
			&\int_0^{324/5}e^{-x+x^2/81}\dd x
			+2e^{-81/4}
			+\frac{10}{3}e^{-324/25}
			<\frac{26}{25},
			\\
			&\int_0^{324/5}
			\left(x-\frac32\right)^2
			\min\left\{x,\frac{21}{20}\right\}
			e^{-x+x^2/81}\dd x
			+\frac{7077}{2}e^{-81/4}
			+\frac72\left(\frac{633}{10}\right)^2e^{-324/25}
			<\frac{19}{20}.
		\end{aligned}
		\]
	\end{lemma}
	
	The supplementary program \texttt{verify\_A2\_A3.py} gives upper bounds
	$1.027<26/25$ and $0.942<19/20$ for the first and second left-hand
	sides, respectively, including the displayed tail terms.
	
	\vskip .3in
	\noindent{\bf Acknowledgement.} 
	The  research was supported by  NSFC-11901582.	
	
	\vskip .1in
	\noindent{\bf Conflict of Interest.}
	On behalf of all authors, the corresponding author states that there is no conflict of interest.

\medskip
\noindent\textbf{Data and code availability.}
No external datasets were used. The code used to verify the integral
bounds in Appendix~A is included in the supplementary material.
	
	\vskip .5in

\begingroup
\fontsize{10pt}{12.5pt}\selectfont

	\endgroup
	
\end{document}